\documentclass[10pt]{amsart}
\usepackage[T1]{fontenc}
\usepackage{lmodern}
\usepackage{amsmath,amssymb,amsthm,mathtools,booktabs}
\usepackage[margin=3.6cm]{geometry}
\usepackage{microtype}
\usepackage[hidelinks]{hyperref}
\usepackage{bookmark}
\newcommand{\R}{\mathbb R}
\newcommand{\C}{\mathbb C}
\DeclareMathOperator{\divergence}{div}
\DeclareMathOperator{\ord}{ord}
\newtheorem{maintheorem}{Theorem}
\renewcommand{\themaintheorem}{\Alph{maintheorem}}
\newtheorem{theorem}{Theorem}[section]
\newtheorem{lemma}[theorem]{Lemma}
\newtheorem{proposition}[theorem]{Proposition}
\newtheorem{corollary}[theorem]{Corollary}
\theoremstyle{definition}

\theoremstyle{remark}

\numberwithin{equation}{section}
\hypersetup{bookmarksdepth=3,pdfauthor={Chen Cao and Jaume Llibre},
  pdfsubject={Planar quadratic differential systems},
  pdfkeywords={algebraic limit cycle, hyperbolicity, cofactor, Poincare map},
  pdftitle={Algebraic Limit Cycles in Quadratic Systems: Hyperbolicity and Exclusion of Non-Algebraic Limit Cycles}}
\makeatletter
\newcommand{\resultbookmark}[2]{%
  \bookmark[level=#1,dest=\@currentHref]{#2}}
\makeatother
\begin{document}
\title[Algebraic limit cycles in quadratic systems]
{Algebraic Limit Cycles in Quadratic Systems:\\
Hyperbolicity and Exclusion of\\
Non-Algebraic Limit Cycles}
\author[C. Cao]
{Chen Cao${}^{*}$}
\thanks{${}^{*}$Corresponding author, Chen Cao (\href{mailto:aceaccce@sjtu.edu.cn}{\texttt{aceaccce@sjtu.edu.cn}}).}

\address{\textsc{Chen Cao}\newline
School of Mathematical Sciences, CMA-Shanghai, Shanghai Jiao Tong University,
Shanghai, 200240, P. R. China}
\email{aceaccce@sjtu.edu.cn}

\author[J. Llibre]
{Jaume Llibre}

\address{\textsc{Jaume Llibre}\newline
Departament de Matem\`{a}tiques, Universitat Aut\`{o}noma de Barcelona,
08193 Bellaterra, Barcelona, Catalonia, Spain\newline
Reial Acad\`emia de Ci\`encies i Arts de Barcelona, La Rambla 115,
08002 Barcelona, Catalonia, Spain}
\email{jaume.llibre@uab.cat}
\date{}
\begin{abstract}
Suppose a real planar quadratic system has an algebraic limit cycle.
We prove that every limit cycle is hyperbolic and lies on the same
irreducible algebraic curve. In particular, algebraic and non-algebraic
limit cycles cannot coexist. Both conclusions follow by showing that
the cofactor of the curve has nonzero integral along every limit cycle.
The branches at infinity guide the choice of a projection for
comparing the two parts of a Poincar\'e return. In this comparison,
a first variation shows that if the return map has derivative one
at a fixed point, its second derivative there is nonzero.
There is no restriction on the degree or genus of the curve. Together
with the single-curve theorem of Cao, Llibre and Tang, our result
gives uniqueness in the real plane.
\end{abstract}
\maketitle

\section{Introduction and main result}\label{sec:intro}

Consider the planar differential system
\begin{equation}\label{eq:field}
 \dot{x}=P(x,y),\qquad \dot{y}=Q(x,y),
\end{equation}
where $P,Q\in\R[x,y]$ have degree at most two. The associated
vector field is $\mathcal{X}=P\partial_x+Q\partial_y$.

A periodic orbit is understood to be nonconstant. It is
\emph{hyperbolic} if its transverse multiplier differs from one
and \emph{nonhyperbolic} if the multiplier is one. An isolated
periodic orbit is a \emph{limit cycle}. It is \emph{algebraic} if
a nonzero real polynomial vanishes on it.

Chen and Wang \cite{CW} and Shi \cite{Shi} gave examples of quadratic
systems with four limit cycles. For algebraic limit cycles two
recent results settle the conjecture recorded in
\cite[Open Problem~1]{LZ}. Cao and Llibre
\cite[Corollary~1.1, p.~2]{CCL} showed that at most one irreducible
real invariant algebraic curve can contain a limit cycle. Cao, Llibre
and Tang \cite[Theorem~A, p.~1]{CLT} showed that each such curve
contains at most one limit cycle. Hence a quadratic system has
\emph{at most one algebraic limit cycle}.

Suppose that an algebraic limit cycle exists. Can its transverse
multiplier be one? Can the system also have a non-algebraic limit
cycle? Both questions arise in Gasull's comparison of quadratic and
piecewise linear systems \cite[Problem~17, p.~18 of the preprint]{Gasull}.
We give a common proof that both answers are negative.

\begin{maintheorem}\label{thm:main}
\resultbookmark{1}{Theorem \themaintheorem. Hyperbolicity and a common curve}
Let $\Gamma$ be an algebraic limit cycle of \eqref{eq:field}.
Let $F\in\R[x,y]$ have least degree among the nonzero polynomials
vanishing on $\Gamma$. Then every limit cycle of \eqref{eq:field}
is contained in $\{F=0\}$ and is hyperbolic.
\end{maintheorem}

\begin{corollary}\label{cor:mixed}
\resultbookmark{1}{Corollary \thetheorem. Exclusion of coexistence}
For real planar quadratic systems the maximum number of
nonhyperbolic algebraic limit cycles is zero.
Algebraic and non-algebraic limit cycles cannot coexist.
\end{corollary}
\begin{proof}
Theorem~\ref{thm:main} gives hyperbolicity of $\Gamma$ and
algebraicity of every other limit cycle of the same system.
\end{proof}

Llibre and \'{S}wirszcz \cite[Conjecture in the Introduction]{LS}
conjectured that an algebraic limit cycle is the only limit cycle
of the system. Theorem~\ref{thm:main} and the bound for a single
curve give this conclusion together with hyperbolicity.

\begin{corollary}\label{cor:full}
\resultbookmark{1}{Corollary \thetheorem. Uniqueness in the plane}
If a quadratic system has an algebraic limit cycle, then that cycle
is hyperbolic and is the only limit cycle in the real plane.
\end{corollary}
\begin{proof}
By Theorem~\ref{thm:main} all limit cycles are hyperbolic and lie
on $F=0$. As shown in Section~\ref{sec:prelim}, $P,Q$ are coprime
and $F$ is a reduced irreducible real equation of this invariant
curve. The single-curve theorem of Cao, Llibre and Tang
\cite[Theorem~A, p.~1]{CLT} gives at most one limit cycle on it.
\end{proof}

\subsection*{Earlier results}
\emph{Degree and hyperbolicity.}
The degree of an algebraic limit cycle is the least degree of a
nonzero polynomial vanishing on it. Chavarriga, Giacomini and Llibre
\cite[Theorems~1 and~3, pp.~87--90]{CGL} proved that a limit cycle
of degree at most four is the only limit cycle of the system.
Christopher, Llibre and \'{S}wirszcz \cite{ChLS} constructed examples
of degrees five and six. Giacomini and Grau \cite[\S3 of the preprint]{GGr}
proved hyperbolicity for the families then known. Gasull and Giacomini
\cite[Theorem~1.2 and \S4, Cases~1--8]{GG} proved uniqueness among
all limit cycles for eight families.

\emph{Equilibria at infinity.}
Llibre and Valls proved uniqueness among algebraic limit cycles
when there are at most two pairs of antipodal equilibria at infinity
\cite[Theorem~1]{LV17}. For three pairs they assumed that at each such
equilibrium both eigenvalues are nonzero and their ratio is not a
positive rational number \cite[Theorem~1.1, p.~2476]{LV18}.
Here positive rational ratios play a role in the separation of branches
at infinity.

\emph{One curve and two curves.}
For limit cycles on distinct irreducible curves, Chavarriga, Garc\'ia and
Sorolla \cite[Theorem~1, p.~515]{CGS} excluded disjoint interiors
(see also \cite[Theorem~5.2]{Sorolla}), and Cao and Llibre
\cite[Theorem~A, p.~2]{CCL} excluded nesting. Barreira and Valls
\cite[Theorems~1.5 and~1.6]{BV} gave another proof in the nested
case and excluded nonnested limit cycles on a single irreducible
curve. Thus only nested ovals of the same curve remained possible
\cite[Corollary~1.7]{BV}. The single-curve theorem
\cite[Theorem~A]{CLT} excludes this case as well.

\emph{Cofactors.}
For an invariant algebraic curve $G=0$, the polynomial $K_G$
in $\mathcal{X}G=K_G\,G$ is its \emph{cofactor}. For quadratic fields $K_G$
is affine. Llibre and \'{S}wirszcz \cite[Theorems~1--5]{LS} showed
that $K_G=0$ meets every limit cycle. If $\deg G>1$ and this line
is an isocline, every limit cycle lies on $G=0$. They also studied
the case where the line passes through a finite equilibrium.

For polynomial fields of any degree, Barreira and Valls
\cite[Theorem~1.1]{BV} proved that if $k\ge1$ distinct absolutely
irreducible real invariant algebraic curves each contain a limit cycle,
their cofactors and the divergence are linearly independent over $\R$.
For $k=2$ in the quadratic case, Cao and Llibre
\cite[Proposition~2.3]{CCL} obtained this independence and deduced
hyperbolicity of every periodic orbit on either curve. Barreira and
Valls \cite[Corollary~1.4]{BV} deduced the same hyperbolicity from
independence alone, even if only one curve contains a periodic orbit.

For $k=1$ the cofactor and the divergence are independent affine
functions. Their time averages are their values at the mean position
of the orbit. Independence alone does not exclude a common zero there.
Theorem~\ref{thm:main} requires no second curve or orbit. Its proof
uses neither \cite[Corollary~1.1]{CCL} nor \cite[Theorem~A]{CLT}.
The latter enters only in Corollary~\ref{cor:full}.

\subsection*{The cofactor criterion}
For $\Gamma,F$ as in Theorem~\ref{thm:main}, let $K$ be the cofactor
of $F=0$ (Section~\ref{sec:prelim}). Since $\mathcal{X}F=KF$, an
orbit meeting the curve stays on it. Off the curve, integrating
$\mathcal{X}\log|F|=K$ over a period gives zero. On the curve,
the integral of $K$ equals the logarithm of the transverse multiplier,
hence the integral of $\divergence\mathcal{X}=P_x+Q_y$.
The theorem is therefore equivalent to
\[
                  \int_\Lambda K\,dt\ne0
                  \qquad\text{for every limit cycle $\Lambda$.}
\]
Suppose a limit cycle $\gamma$ violates this condition.

\emph{Case A.} The cycle $\gamma$ misses $F=0$. We retain the
original algebraic limit cycle $\Gamma$.

\emph{Case B.} The cycle $\gamma$ lies on $F=0$ and is
nonhyperbolic. We take $\Gamma=\gamma$.

Write $T=\divergence\mathcal{X}-K$. In both cases we have
\begin{equation}\label{eq:means}
                 \int_\gamma K\,dt=0,\qquad
                 \int_\Gamma T\,dt=0 .
\end{equation}
The two integrals may thus refer to different orbits. We call the
closed disk bounded by a periodic orbit a \emph{periodic disk}.
By Lemmas~\ref{lem:convex} and~\ref{lem:area}, the normal velocity
on $K=0$ has a zero inside each periodic disk. Disjoint disks
require two distinct zeros. In nested disks one zero may serve both.

After excluding disjoint disks we adapt the pencil of lines and the return
comparison of Cao, Llibre and Tang \cite[\S\S2.4 and 4.1--4.2]{CLT}.
Their proof starts with two ovals of the same curve. Here $\gamma$
lies off that curve in Case~A, and there may be only one periodic
orbit in Case~B. The two identities in \eqref{eq:means} give the
same tests in both cases.

For $\rho<1$ the integral of $\divergence\mathcal{X}-\rho K$ on a
periodic orbit has the sign of its characteristic exponent. A common
strict sign is impossible by the dynamics in the annulus in Case~A
and by \eqref{eq:means} in Case~B. We treat the endpoints $K,T$ by
perturbing the test function. In the comparison of
Proposition~\ref{prop:compare}, a first variation along open arcs
shows that if the return map has derivative one at a fixed point,
its second derivative there is nonzero. For the intersection bounds,
a line through the enclosed equilibrium meets $\Gamma$ twice even
when there is no second oval.

\subsection*{Organization of the proof}
Sections~\ref{sec:prelim} and~\ref{sec:disjoint} give the preliminary
reductions and exclude disjoint disks. Section~\ref{sec:pencil}
bounds the intersection length of the equilibrium scheme with
each test line. We then count poles of the time differential on
the normalization. Under additional simplicity assumptions,
the divisor of $P/F_y$ relates separation at infinity to the smooth
equilibria on the curve.

For the comparison in Section~\ref{sec:compare}, we choose a projection
according to the directions at infinity. Sections~\ref{sec:base}
and~\ref{sec:remaining} leave three simple real directions and no
base point at infinity. We distinguish two or more positive residues
(Section~\ref{sec:two}) from a single positive residue
(Sections~\ref{sec:one} and~\ref{sec:last}). Only the degree reduction
in Lemma~\ref{one:descent} requires a minimal counterexample.

\section{Periodic disks and one invariant curve}\label{sec:prelim}

Let $F$ be as in Theorem~\ref{thm:main} and $n=\deg F$. By analyticity
on the connected orbit $\Gamma$, some complex irreducible factor of
$F$ vanishes identically there. It shares infinitely many zeros with
its conjugate, so the two are associates. After rescaling, the factor
is real and hence equals $F$ up to a constant by minimality. Thus $F$
is absolutely irreducible. The same intersection argument gives
uniqueness up to a scalar and $F\mid\mathcal{X}F$, since
$\mathcal{X}F$ vanishes on $\Gamma$. We call $F=0$ the
\emph{carrier} of $\Gamma$. Its cofactor $K$ is affine by degree
comparison, so the same holds for $T$.
Locally $F$ composed with the flow is $F$ times a nonvanishing
factor. Thus the flow preserves both the curve and its finite set
of affine singularities. The latter are equilibria, so $dF\ne0$
everywhere on $\Gamma$.
Being compact and open in the regular real locus, $\Gamma$ is an oval.
In particular $n\ge2$.

The field has degree two and its components are coprime. For an
affine field, the time average of a periodic solution is an
equilibrium. Dilations about this point give nearby periodic
orbits, contradicting isolation. A common factor of $P,Q$ would
be nonzero in a neighborhood of $\Gamma$, so removing it would
give an affine field with the same orbits there. A generic linear
change of coordinates makes both components quadratic.

\emph{Choice of a counterexample.}
Suppose Theorem~\ref{thm:main} fails. Choose $n$ minimal over all
systems and both cases of Section~\ref{sec:intro}. In Case~B we may
take $\Gamma=\gamma$, since the intersection argument above gives
the same minimal equation for both cycles. We impose no condition
on other periodic orbits.

\begin{lemma}\label{lem:convex}
\resultbookmark{1}{Lemma \thetheorem. Convexity and the interior equilibrium}
Every periodic disk is strictly convex. Each line through its
interior cuts the boundary transversely in two points with opposite
normal velocities. The disk contains exactly one equilibrium, whose
eigenvalues are nonreal.
\end{lemma}
\begin{proof}
We recall the chord argument of \cite[Lemma~3.1, p.~6]{CCL}.
For the equilibrium see also \cite[\S1.3, p.~115]{Bamon}.
If the disk were nonconvex, some secant would contain two interior
points separated by an exterior point. A small perturbation would
give at least four transverse intersections with the boundary.
At consecutive intersections the normal component of $\mathcal{X}$ has
opposite signs. It would therefore have at least three zeros on
the line, although its degree is at most two. A boundary segment
would make its line invariant. This proves strict convexity.
The assertion about chords follows since the tangents are
supporting lines.

The boundary index gives an equilibrium. On any line through it
the normal component has a simple zero there, since the signs at
the ends are opposite. It cannot have a second interior zero.
This proves uniqueness. A real eigendirection would make the
derivative of the normal component along the corresponding line
vanish at the equilibrium, contradicting simplicity.
\end{proof}

A subscript on a polynomial such as $P_2$ denotes its homogeneous
part of the indicated degree. We use the same convention for vector
fields, so $\mathcal{X}_2=P_2\partial_x+Q_2\partial_y$ and
$(\divergence\mathcal{X})_1=\divergence\mathcal{X}_2$.

\subsection{Local branches and integrals}
At an equilibrium that is a smooth point of the curve, $K$ and $T$
are the normal and tangential eigenvalues, respectively. This follows
by taking $F$ as a local coordinate. At an ordinary double point
the two transverse branches give $K=\divergence\mathcal{X}$ at that point.
For the relation between
cofactor values, eigenvalues and tangent multiplicities see
Chavarriga, Giacomini and Grau
\cite[Theorems~13--15 and Lemma~16, pp.~111--115]{CGG}.

\emph{Separation of local branches.}
For the formal description of invariant branches at a resonant
node see Walcher \cite[Theorem~2.3(b,c), pp.~58--59]{Walcher}.
We give the separation argument at both real and complex points.
At an equilibrium each tangent line of the curve is invariant
under the linearized flow, since that flow preserves the finite
set of tangent lines. Put one tangent along the $x$-axis and the
equilibrium at the origin. Write the linear part as
$(\lambda_x x+b y,\lambda_y y)$, allowing a Jordan block.
If two Puiseux graphs with this tangent first differ by
$c x^\nu$, $\nu>1$, subtracting $P\,dy/dx=Q$ gives
\begin{equation}\label{eq:finiteslope}
                    \nu\lambda_x=\lambda_y.
\end{equation}
Indeed, $P=\lambda_x x+o(x)$ on either graph, the derivative of
either graph is $o(1)$, the difference in $P$ is $O(x^\nu)$
and the difference in $Q$ is
$\lambda_y c x^\nu+o(x^\nu)$. The same calculation applies to
distinct sheets of one branch.

Equation \eqref{eq:finiteslope} with $\nu>1$ is impossible at a real
hyperbolic saddle, at an equilibrium with exactly one zero eigenvalue
or at the equilibrium of a periodic disk. Each tangent thus carries at
most one sheet, giving a smooth branch. In the last case, if the
equilibrium lies on the curve, both conjugate branches occur. Their
product has definite quadratic initial form, so $|F|$ is comparable
to the squared distance from the equilibrium.

\emph{Integrals along a periodic orbit.}
Off the carrier, integrating $K=\mathcal{X}\log|F|$ over a period
gives zero. On the carrier, using $F$ as a local transverse
coordinate gives the multiplier $\exp\int_\Lambda K\,dt$ of a
periodic orbit $\Lambda$. The variational determinant gives
$\exp\int_\Lambda\divergence\mathcal{X}\,dt$ for the same multiplier.
Thus, if $\epsilon_\Lambda$ is one on carrier orbits and zero otherwise,
\begin{equation}\label{eq:Kperiod}
 \int_\Lambda K\,dt=\epsilon_\Lambda\int_\Lambda\divergence\mathcal{X}\,dt .
\end{equation}
For the identity on the carrier and the variational formula see
\cite[Theorems~2 and~3, p.~5 of the preprint]{GGr}.
This proves \eqref{eq:means}. For the affine functions
$L_\rho=\divergence\mathcal{X}-\rho K$ we obtain
\begin{equation}\label{eq:pint}
 \int_\Lambda L_\rho\,dt
   =(1-\rho\epsilon_\Lambda)\int_\Lambda\divergence\mathcal{X}\,dt .
\end{equation}

\emph{Integrals along a return arc.}
In Case~B we also need the first nonzero terms of these integrals
on nearby return arcs. Choose the flux coordinate $s$ on an
analytic transversal by setting $ds=P\,dy-Q\,dx$ and $s=0$ on
$\Gamma$. Write $R$ for the first return map and $\phi(s)=s u(s)$
for the restriction of $F$, where $u(0)\ne0$ by transversality.
Since $R'(0)=1$ and the fixed point is isolated, analyticity gives
$R(s)=s+cs^d+O(s^{d+1})$ for some $d\ge2$ and $c\ne0$.
Along a return arc starting at $s\ne0$ we have
\begin{equation}\label{eq:jet}
 \begin{aligned}
 \int\divergence\mathcal{X}\,dt&=\log R'(s)=dc s^{d-1}+O(s^d),\\
 \int K\,dt&=\log|\phi(R(s))/\phi(s)|=c s^{d-1}+O(s^d).
 \end{aligned}
\end{equation}
In the flow determinant, the derivative of the return time
contributes a vector parallel to the final field, so it drops out.
The cofactor expansion uses $\log|u(R(s))/u(s)|=O(s^d)$.
More generally, the integral of $\mathcal{X}H$ for any single-valued $C^1$
function $H$ near $\Gamma$ is $O(s^d)$, since it is the difference
of the endpoint values of $H$.

We now locate the zero lines of $K$ and $L_\rho$.

\begin{lemma}\label{lem:area}
\resultbookmark{2}{Lemma \thetheorem. The weighted area identity}
The functions $K$ and $L_\rho$ are nonconstant for $\rho\le1$.
The line $K=0$ and all the lines $L_\rho=0$ with $\rho<1$ meet
the interior of every periodic disk $B$. For $\rho<1$,
\begin{equation}\label{eq:area}
             \int_B |F|^{-\rho} L_\rho\,dx\,dy=0 .
\end{equation}
If $\divergence\mathcal{X}=\rho K+c$ for some real constants $\rho,c$, then
$\rho>1$ and $c\ne0$.
\end{lemma}
\begin{proof}
If $K$ were constant, \eqref{eq:means} would give $K=0$ and the
regular first integral $F$ would preclude isolation of $\Gamma$.
If the boundary of $B$ lies on the carrier, then $|F|$ attains a
positive maximum in the interior, where $K=0$. Otherwise $K$ has
mean zero on the boundary and must change sign there, since a line
cannot contain a periodic orbit.

Identity \eqref{eq:area} is the specialization of Barreira and Valls
\cite[Lemma~4.22, (4.14)]{BV} to $f=F$, $g=1$, $a=1-\rho$ and
$b=1$. They use this choice in \cite[(5.8), p.~39]{BV}.
We give the argument for an arbitrary periodic disk $B$.
The weight is integrable. At a regular zero use $F$ as a local
coordinate. At the only possible singular zero use the quadratic
estimate above. In the integral of the weight over the invariant
disk, change variables by the time-$s$ flow. Off $F=0$, the weight
and the Jacobian together contribute the factor
$\exp(\int_0^s L_\rho\,dt)$. The exponent has bounded time
derivative on the disk, so differentiation at $s=0$ proves
\eqref{eq:area}.

We next rule out $\divergence\mathcal{X}=\rho K$ for any real $\rho$.
This is the
one-curve case of \cite[Theorem~1.1, cf.\ Lemmas~3.2 and~3.7]{BV}.
In Case~A the smooth positive density $|F|^{-\rho}$ near $\gamma$
would be invariant. The return map would preserve the induced
transverse flux, acting as a translation in the integrated flux
coordinate. Since it has a fixed point, it would be the identity,
contrary to isolation.

In Case~B, \eqref{eq:jet} forces $\rho=d$. Hence
$\mathcal{X}(F^d)=F^d\divergence\mathcal{X}$, so $F^d$ is
a polynomial inverse integrating factor. Its order
along $\Gamma$ agrees with the return multiplicity, as in
\cite[Theorem~3 of the preprint]{GGG}. Such a factor precludes
limit cycles by \cite[Theorem~3, p.~886]{CFL}, and also by
\cite[Theorem~1.3]{BV} since $F$ is absolutely irreducible.
For a direct proof, consider the one-form $\Omega=(P\,dy-Q\,dx)/F^d$
on $\C^2\setminus\{F=0\}$. It is closed because
\[
 \mathrm d\Omega=\frac{\divergence\mathcal{X}-d\,K}{F^d}\,dx\wedge dy=0 .
\]

We claim that the integral of $\Omega$ around any piecewise smooth
loop in $\R^2\setminus\{F=0\}$ is zero. Smooth its corners within
this real complement and extend it to a smooth map of the disk
into $\C^2$. Keeping the boundary fixed, perturb the map to miss
the finite singular set and meet the smooth part of the complex
curve transversely. Removing small disks in the domain about the
intersections expresses the period as a signed sum of periods on
positively oriented normal circles by Stokes' theorem. The smooth
affine locus is connected, since it is the normalization of the
irreducible projective curve with finitely many points removed.
Moving a small oriented normal circle along a path in this locus
shows that all the periods agree. To compute the sum of the signs,
integrate $dF/F$ around the same loop. Each circle contributes
$2\pi\mathrm i$, whereas $F$ is real and nonzero on the loop. Thus the
sum of the signs is zero, proving the claim.

Now close a nearby return arc by the
short segment of the transversal on the same side of $\Gamma$.
The arc contributes zero to the period of $\Omega$, and on the
segment $\Omega=ds/\phi(s)^d$ has strict constant sign. Hence
$R(s)=s$, a contradiction.

For $\rho<1$, $L_\rho\not\equiv0$, so \eqref{eq:area} forces both
signs in $B$. For $\rho=1$, \eqref{eq:means} excludes a nonzero
constant $L_1=T$. Thus $\divergence\mathcal{X}=\rho K+c$ forces
$\rho>1$ since $L_\rho=c$, and we have already excluded $c=0$.
\end{proof}

\subsection{Low degrees}
We prove $n\ge5$, using periodic integrating factors in degrees
two and four.

\emph{Conics.} Suppose $n=2$. An affine change of coordinates and
a rescaling of $F$ give $F=x^2+y^2-1$.
Then $K(0)=0$. Rotate so that $K=2p x$, $p\ne0$. Since
$x(P-pF)+yQ=0$, we have
\[
             (P,Q)=(pF,0)+(ax+by+c)(-y,x).
\]
Here $\divergence\mathcal{X}=K-ay+bx$, so $a\ne0$ by Lemma~\ref{lem:area}.
In both cases $\int_\gamma x\,dt=0$, so
$\mu(t)=\exp(-b\int_0^t x(s)\,ds)$ is positive and periodic.
It follows that $\int_\gamma\mu x\,dt=0$, by integrating
$\mu'=-b\mu x$ if $b\ne0$ and directly if $b=0$.
Integrating $(\mu y)'=\mu(ax^2+cx)$ now gives
$a\int_\gamma\mu x^2\,dt=0$, a contradiction.

\emph{Cubics and quartics.} Degree three is impossible by
\cite[Theorem~1(b)]{CGL}. For quartic limit cycles we use the
classification of Chavarriga, Llibre and Sorolla \cite{CLS} in the
form of \cite[Theorem~7, pp.~8--9 of
the preprint]{GGr}.
Up to an affine change of coordinates and a constant rescaling of
time, the field is one of the systems (10), (12), (14), (16) there.
Write $G$ for the corresponding polynomial (11), (13), (15), (17),
respectively, and let $K_G$ be its cofactor. To identify the carrier of $\Gamma$,
we first show that $K_G$ has nonzero integral on \emph{every}
periodic orbit of the corresponding system.

We use the polynomials of Gasull and Giacomini
\cite[\S4, Cases~2--5]{GG}. In the notation of \cite{GGr},
put $h=a+b$, $v=ab$ in the first row and $r=7+3a$,
$\theta=r/(3(10+3a))$ in the third. Direct substitution gives
\[
             \mathcal{X}g-\nu K_G g=\lambda L^2,
\]
with the following choices of $g,\nu,\lambda,L$.
\[
\begin{array}{c|c|c|c|c}
 G &g &\nu &\lambda & L\\ \hline
 (11)&\begin{gathered}
  2c(a-3b)(3a-b)(y+cx^2)\\[-2pt]
  {}-v(h-4x)^2
 \end{gathered}&1/2&-c&2vh+(8v-3h^2)x\\
 (13)&2y+(3+5a)x^2&1/2&-1&3(1+a)x-4y\\
 (15)&r(3x-5y)-5&\theta&2\theta&5+9x+(5+6a)y\\
 (17)&-5+3ax/2+y&-1/3&-4/3&2-3ax+2y
\end{array}
\]
In each parameter range $\lambda\ne0$ and $L$ is a nonzero affine
function. Indeed $c\ne0$ and $3h^2-8v=3(a-b)^2+4ab>0$ in the first row, and
$-1<a<0$ in the third. If $\int K_G\,dt=0$ on a periodic orbit,
then $\mu=\exp(-\nu\int_0^t K_G\,ds)$ is periodic there. Integrating
$(\mu g)'=\lambda\mu L^2$ would put the orbit in a line.

On the other hand, any periodic orbit disjoint from $G=0$ has
zero integral of $K_G$. Hence $\Gamma\subset\{G=0\}$, so $F$
divides $G$. Both have degree four, giving $G=\mathrm{const}\cdot F$.
Thus $K_G=K$, contrary to $\int_\gamma K\,dt=0$ in either case.
This proves $n\ge5$.

\subsection{Real invariant lines}
For earlier work on uniqueness in the presence of a real invariant
line see Coppel \cite{Coppel} and Coll and Llibre \cite{CollLlibre}.
Zegeling and Kooij \cite[Theorem~3.2, p.~12]{ZK} state both uniqueness
and hyperbolicity. We use Zhou and Wang's uniqueness theorem in
Case~A and prove hyperbolicity directly in Case~B.

Suppose such a line exists. It misses the closed disk of $\Gamma$
by invariance. Put the interior equilibrium at the origin and
write the line as $1+y=0$. Then $\dot y=(1+y)(c x+e y)$ with
$c\ne0$ by the nonreal spectrum. Taking $c x+e y$ as first
coordinate gives linear part $(a x+h y,x)$ with $h<0$. Divide
the first coordinate by $\sqrt{-h}$ and multiply time by the
same factor. We obtain
\[
 \dot{x}=-y+\delta x+l x^2+bxy+q y^2,\qquad
 \dot{y}=x(1+y).
\]
The divergence is $\delta+(2l+1)x+by$.
By \cite[system~(1.1), p.~370, and Theorem~1, p.~371]{ZW}
there is at most one limit cycle, excluding Case~A.

\emph{A nonhyperbolic limit cycle.}
In Case~B write $\langle\cdot\rangle$ for the time average on
$\Gamma$. Since $x=\mathcal{X}\log(1+y)$, we have $\langle x\rangle=0$,
and the integral of $x$ along a nearby return arc is $O(s^d)$.
By \eqref{eq:jet}, $K$ cannot be a multiple of $x$. Thus $K,x$
span the space of affine functions of mean zero. The multiplier is
one, so $\langle\divergence\mathcal{X}\rangle=0$. In the expansion
$\divergence\mathcal{X}=aK+c_1x$, comparison of the leading terms
in \eqref{eq:jet} gives $a=d\ge2$.
At the origin $K$ either vanishes or equals the divergence by the
local branch analysis. Hence $\delta=0$ and $K=A x+(b/d)y$,
with $b\ne0$ by independence. Averaging $K$ and then $\dot y$ gives
$\langle y\rangle=\langle xy\rangle=0$. Averaging $\dot x$
now gives $l\langle x^2\rangle+q\langle y^2\rangle=0$.
If $q=0$ then $l=0$ and $\mathcal{X}\log|1-bx|=by$ near the cycle since
the second invariant line also misses it. This would make $K$ a
flow derivative, contrary to \eqref{eq:jet}.

\emph{The second equilibrium on $x=0$.}
At $S=(0,1/q)$ we have $K(S)=b/(dq)\ne0$, so $F(S)=0$.
We claim that $S$ is smooth on the curve. Indeed,
$(\divergence\mathcal{X})(S)/K(S)=d>1$.
At a multiple point with equal eigenvalues this ratio
would be $2/\operatorname{mult}_S F$ by the lowest homogeneous
equation. With distinct eigenvalues we have either an ordinary
double point or two sheets tangent to one eigenline. In the latter
case \eqref{eq:finiteslope} gives eigenvalues $\lambda,\nu\lambda$
with $\nu>1$, and the tangent cone gives at least two contributions
of $\nu\lambda$ to $K(S)$, all others being nonnegative multiples
of $\lambda$. Again the ratio is at most one. This proves the claim.
The two eigenvalues at $S$ are therefore $K(S)$ and $T(S)=(d-1)K(S)$.
Computing the determinant of the Jacobian in both ways gives
\[
 -(1+1/q)=\det\mathrm{D}\mathcal{X}(S)
           =\frac{(d-1)b^2}{d^2q^2}>0 .
\]
Write $t=-q$. Then $0<t<1$ and $l>0$.

\emph{Restriction to the invariant line.}
The polynomial $R_0(x)=F(x,-1)\not\equiv0$ satisfies
\[
 (l x^2-bx+1-t)R_0'=(A x-b/d)R_0 .
\]
Since $b\ne0$, $k=\deg R_0\ge1$ and the leading terms give $A=lk$.
Every root of $R_0$ is a root of the quadratic on the left. Write
$r_1,r_2$ for the latter roots and $k_1,k_2$ for their multiplicities
in $R_0$, splitting $k$ arbitrarily for a double root. The partial
fractions of $R_0'/R_0$ give $k_1r_2+k_2r_1=(r_1+r_2)/d$.
Nonreal roots would give $k_1=k_2=1/d$ since $b\ne0$.
Real roots have the same strict sign, so one multiplicity is zero.
Relabel to get $r_2=(kd-1)r_1$. The sum and product of the
roots and the determinant at $S$ give
\[
 l=\frac{t(kd-1)}{k^2(d-1)}\le t<1 .
\]
The inequality follows from
$k^2(d-1)-(kd-1)=(k-1)((d-1)k-1)\ge0$.

\emph{The leading form.}
If $y^M$ exactly divides $F_n$, cancel it in $\mathcal{X}_2 F_n=K_1F_n$
and set $y=0$. Then $lk=l(n-M)+M$. Since $k\le n$ and $l<1$,
we must have $M=0$ and $k=n$. As $n\ge5$, the bound above is
strict, so $l<t$.

Each linear factor of $F_n$ is now proportional to $x-u_i y$,
where $u_1,u_2$ are the roots of $(1-l)u^2-bu+t=0$.
The cofactors for $\mathcal{X}_2$ are $lx+bz_i y$ with
$z_i=1-(1-l)u_i/b$. We have $z_1+z_2=1$ and
\[
 z_1z_2=\frac{(1-l)t}{b^2}
       =\frac{(1-l)(d-1)}{(1-t)d^2}>\frac{d-1}{d^2}.
\]
Thus if the $z_i$ are real, both exceed $1/d$. If they are
nonreal, both have real part $1/2$. In either case no sum of
$n$ such numbers, counted with multiplicity, can equal the value
$1/d$ required by the coefficient of $y$ in $K_1$.
This excludes real invariant lines.

\subsection{Directions at infinity}\label{sub:directions}
A \emph{direction} is a point $[x:y]$ on the complex projective line
satisfying $xQ_2-yP_2=0$. A \emph{base point} is a common zero of the
degree-two homogenizations $P^h,Q^h$ in the complex projective plane.
If $\mathcal{X}_2$ is radial, then $(P_2,Q_2)=(x,y)\ell(x,y)$
with $\ell$ linear. This gives $(\divergence\mathcal{X})_1=3\ell$
and $K_1=n\ell$, contrary to Lemma~\ref{lem:area}.

Choose axes so that all directions and all points of the carrier
at infinity have finite slope $s=y/x$. Write $F_n=x^nH(s)$ and set
\[
 p(s)=P_2(1,s),\qquad h(s)=Q_2(1,s)-sp(s).
\]
The highest degree terms in $\mathcal{X}F=KF$ and the divergence
formula give
\begin{equation}\label{eq:top}
 \begin{aligned}
 K_1(1,s)&=np(s)+h(s)H'(s)/H(s),\\
 (\divergence\mathcal{X})_1(1,s)&=3p(s)+h'(s).
 \end{aligned}
\end{equation}
The first identity forces every zero of $H$ to be a zero of $h$.
For each direction $s_i$ let $M_i=\ord_{s_i}H$ be the intersection
multiplicity of the carrier with the line at infinity there, with
$M_i=0$ if the carrier misses $s_i$. At a simple zero $s_i$ of $h$
define the residue $\sigma_i=-p(s_i)/h'(s_i)$. When all three zeros
are simple, expansion of $-p/h$ in partial fractions gives
$\sum_i\sigma_i=1$.

The residues are intrinsic. In $(s,w)$ with $w=1/x$, the linearization
of $w\mathcal{X}$ at $(s_i,0)$ has eigenvalues $h'(s_i)$ along $w=0$ and
$-p(s_i)$ normal to it. A change of chart multiplies both by the
same nonzero factor.

We distinguish sheets from branches. A sheet is one determination
of a Puiseux expansion $s(w)$ for $w\ne0$ near zero. All the sheets
obtained from it by continuation around zero form one branch.
Thus a branch on which $w$ has order $e$ contributes $e$ sheets
to $M_i$. We adapt the calculation of \cite[Lemma~2.2, p.~5]{CLT}
to include nonreal and repeated directions.
\begin{lemma}\label{lem:sheets}
\resultbookmark{2}{Lemma \thetheorem. Separation of sheets at infinity}
A simple direction which is a base point, or a multiple direction
which is not a base point, has $M_i\le1$. At a simple direction
with $M_i\ge2$ all pairs of distinct Puiseux sheets first differ
at the same positive rational exponent
$\alpha_i=1/\sigma_i$. Write $\alpha_i=i_0/e$ in lowest terms.
The sheets consist of groups of $e$ and possibly one additional
single-valued sheet. In particular $e\mid M_i$ or $e\mid M_i-1$.
\end{lemma}
\begin{proof}
In $w=1/x$ the equation for $s(w)$ is
\[
 wP^h(1,s,w)\frac{ds}{dw}=sP^h(1,s,w)-Q^h(1,s,w).
\]
Suppose two sheets first differ by a term of order $\alpha>0$.
Subtract their equations. If $p(s_i)=0$ and $h'(s_i)\ne0$, the
left side has no term of order $\alpha$, since $ws'(w)=o(1)$.
On the right the coefficient at this order is $-h'(s_i)$ times
the nonzero leading coefficient of the difference, a contradiction.
If $p(s_i)\ne0$, comparison at order $\alpha$ gives
$\alpha p(s_i)=-h'(s_i)$. Thus in this case the direction is
simple and all pairs have the same separation exponent
$\alpha=1/\sigma_i$. We make no assertion about a multiple
direction that is also a base point.

For the simple direction with $M_i\ge2$, all earlier terms
are common to the sheets, hence have integer
powers by continuation around $w=0$. At the first separating
exponent the coefficients are pairwise distinct. Continuation
permutes the nonzero coefficients in cycles of length $e$, and
a zero coefficient can occur only once. Returning to a coefficient
returns to the same sheet. This also covers $e=1$.
\end{proof}

A real direction of negative residue therefore contributes at most
one intersection. Each group of $e$ sheets gives one point of the
normalization at which $w$ has order $e$. For a vertical direction
we use the chart $(x/y,1/y)$ with $w=1/y$.

\section{Disjoint periodic disks}\label{sec:disjoint}

Barreira and Valls \cite[\S5]{BV} use the lines associated with
\eqref{eq:area} for two disjoint disks bounded by ovals of the
same curve. In Case~A we also need the identity on the disk
bounded by $\gamma$, whose boundary misses $F=0$.

In Case~A, disjoint disks would force the normal velocity on each
line $K=0$ and $L_\rho=0$, $\rho\le1$, to have two distinct zeros.
No such line is invariant, so there is no room for a third zero.
We use this restriction in Proposition~\ref{prop:disjoint} after
two lemmas on residue signs and reflection symmetry. Lemma~\ref{lem:reflection}
uses only $\Gamma$ and will apply to both cases in
Section~\ref{sec:remaining}.

\begin{lemma}\label{lem:twozeros}
\resultbookmark{1}{Lemma \thetheorem. Signs of the residues}
Suppose that two distinct real equilibria have positive Jacobian
determinant, that there is neither a real hyperbolic saddle nor
a real invariant line, and that no real direction is a base point.
In suitable affine coordinates and with a suitable orientation of time,
$P=y(ax+by)$ with $a>0$ and $b\ne0$, and $Q(x,0)$ is a quadratic
with negative leading coefficient and positive constant term.
The vertical direction does not occur. If all three directions
are real and simple, exactly one residue is positive. If two
directions are nonreal, the residue at the real direction is negative.
\end{lemma}
\begin{proof}
Place the two equilibria on $y=0$. On this line both components
are constant multiples of the same quadratic, whose roots are the
two abscissae. The common direction of the nonzero vectors is
transverse to the line, since otherwise the line would be invariant.
Shear $x$ so that $P(x,0)=0$. Since $-P_yQ_x>0$ at both roots,
$P_y(x,0)$ changes sign between them. Translate its zero to the
origin and orient time to give the asserted signs.

If $b=0$, the line $x=0$ is invariant. Thus $b\ne0$, which also
excludes the vertical direction. The leading coefficient of
$Q(x,-ax/b)$ is nonzero by the base point assumption. It must
be positive. Otherwise the two roots have opposite signs, and
at either root the determinant is
$ax\,\frac{d}{dx}Q(x,-ax/b)<0$.

Set $A=a+bs$ and $h_*(A)=-b^2h(s)$. This cubic is monic and
$h_*(0)<0<h_*(a)$ by the preceding calculation. At a simple root
$A_i$ the corresponding residue is $A_i(A_i-a)/h_*'(A_i)$.
If $h_*$ has just one real root, it lies in $(0,a)$ and gives a
negative residue when simple. If the three roots are real and
simple, let $N(t)$ count those less than $t$. Then
$(N(0),N(a))$ is one of $(0,1)$, $(0,3)$ or $(2,3)$. In each
case the alternating signs of $h_*'$ at the roots give the assertion.
\end{proof}

\begin{lemma}\label{lem:reflection}
\resultbookmark{1}{Lemma \thetheorem. Reflection symmetry}
Suppose the curve meets the line at infinity only at two conjugate
points, each with intersection multiplicity $m=n/2$, and the
separation exponent of Lemma~\ref{lem:sheets} at these points satisfies
\[
                  2-\frac1{m-1}<\alpha<2 .
\]
Then $\Gamma$ is not isolated.
\end{lemma}
\begin{proof}
We first use the orders at the two points to find a reflection
preserving the curve. Since $m\ge3$, the denominator $e$ of
$2-\alpha$ satisfies $e\le m$ by Lemma~\ref{lem:sheets}. Thus
$1/e\le 2-\alpha<1/(m-1)$, forcing $e=m$ and $2-\alpha=1/m$.
There is one group of $m$ sheets at each point. Choose conjugate
linear coordinates $z,\zeta$ vanishing
in the respective directions.
At the first point $z$ is a multiple of $(s-s_i)/w$.
Only the constant term can precede its term of order $\alpha-1$ in
$w$. Subtract that constant and its conjugate in the other coordinate.
On the normalization the pair $(\ord z,\ord\zeta)$ is now
$(m-1,-m)$ at the first point and $(-m,m-1)$ at the second.
Each coordinate has total pole order $m$. Counting a generic fiber
shows that the irreducible equation has degree $m$ in each variable.

At the first point $z^i\zeta^j$ has order $(m-1)i-mj$.
For $0\le i,j\le m$ this order can repeat only for pairs of indices
differing by $(m,m-1)$ up to sign. The only repeated orders are
$0$ and $-m$. A term of order below $-m$ would therefore give
a unique lowest term, which could not cancel. Interchanging $i,j$
gives the corresponding bound at the second point. If $i>j$,
the order there is $-m(i-j)-j$, forcing $i=1$ and $j=0$.
By symmetry the only possible off-diagonal terms are $z,\zeta$.
Consequently the equation is $H(z\zeta)+c z+\bar c\zeta=0$,
with $c\ne0$ by irreducibility. Writing $z=x+\mathrm i y$,
$\zeta=x-\mathrm i y$ and rotating so that $c$ becomes real, we obtain $x=f(x^2+y^2)$
for a real polynomial $f$.

Let $S(x,y)=(x,-y)$. The orbit meets the axis of $S$ at both
extremes of $r=x^2+y^2$. Indeed, $r$ is nonconstant and is a local
parameter wherever $y\ne0$, by the parametrization
$(f(r),\pm\sqrt{r-f(r)^2})$.

Since $S$ preserves the curve, $\mathcal{X}$ and $S_*\mathcal{X}$
are tangent to it on $\Gamma$. Hence $\det(\mathcal{X},S_*\mathcal{X})$
vanishes identically, having degree at most four and $n\ge5$.
Coprimality and the degree of $\mathcal{X}$ give
$S_*\mathcal{X}=c_0\mathcal{X}$ for a constant $c_0$, with $c_0^2=1$
since $S^2$ is the identity. The sign $+1$ makes the axis invariant.
With sign $-1$ both
crossings are transverse. The arc between them persists for nearby
initial points on the axis, and reflection with time reversal
completes each arc to a periodic orbit.
\end{proof}

\begin{proposition}\label{prop:disjoint}
\resultbookmark{1}{Proposition \thetheorem. Exclusion of disjoint disks}
The two closed disks bounded by $\Gamma$ and $\gamma$ cannot be disjoint.
\end{proposition}
\begin{proof}
Assume the disks are disjoint. For $\ell=K$ or $L_\rho$, $\rho<1$,
the restriction of $\mathcal{X}\ell$ to $\ell=0$ has a zero in the interior
of each disk by Lemmas~\ref{lem:convex} and~\ref{lem:area}.
For $\ell=T$ we get a zero in each closed disk by compactness
as $\rho\uparrow1$. None of these lines is invariant, so each
restriction has degree exactly two and has no further zero.

A real hyperbolic saddle $E$ would lie outside both disks.
If $K(E)=0$, it would give a third zero on that line. Thus
$K(E)\ne0$ and $F(E)=0$. Set $\rho=(\divergence\mathcal{X})(E)/K(E)$.
At an ordinary double point $\rho=1$. At a smooth point
$\rho<1$ since the eigenvalues have opposite signs.
These exhaust the possibilities by \eqref{eq:finiteslope}.
Thus $L_\rho=0$ gives a third zero. The same degree restriction
implies that for every real direction $v$,
\begin{equation}\label{eq:disineq}
   K_1(v)\ne0,\qquad \frac{(\divergence\mathcal{X})_1(v)}{K_1(v)}>1 .
\end{equation}
Indeed, a line of the family parallel to $v$ would have normal
component of degree at most one. A repeated real root of $h$
is impossible by \eqref{eq:top} since at such a root the quotient
above would equal $3/n$.
All roots are therefore simple. Combining \eqref{eq:top} and
\eqref{eq:disineq} at a real direction gives
\[
      (M_i-n\sigma_i)(M_i-1-(n-3)\sigma_i)<0 .
\]
For $M_i>0$ this gives $\sigma_i>0$, and for $M_i=0$ it gives
$-1/(n-3)<\sigma_i<0$. In particular no real direction is a
base point. Apply Lemma~\ref{lem:twozeros} to the two interior
equilibria.

\emph{Three real directions.}
Only one residue is positive. Thus $F_n$ is a power of one
linear form, which we take as $x$.
Then $P_2=x(ux+vy)$ and $K_1=n(ux+vy)$ with $v\ne0$ by
\eqref{eq:disineq}. A shear in $y$ and a translation give
$P=vxy+d$, $K=nvy+k$. Here $d\ne0$, so no periodic disk meets
$x=0$, where the normal velocity has fixed nonzero sign.
The function $F/x^n$ has cofactor $k-nd/x$. Its absolute value
attains a positive interior maximum in the disk of $\Gamma$, so
the cofactor vanishes there. On $\gamma$ the cofactor has zero
integral, since $F/x^n$ never vanishes there. Hence $k\ne0$
and $x=nd/k$ cuts both disks. The normal velocity on this line
is linear in $y$, so it cannot have the two required zeros.

\emph{Two nonreal directions.}
The real direction has negative residue $\sigma_*$ and is absent
from the curve. The other directions each have $m=n/2$
intersections and hence positive rational residues, equal by
conjugation. Their common exponent is $2/(1-\sigma_*)$. The bound
on $\sigma_*$ places this exponent in the interval of
Lemma~\ref{lem:reflection}, again a contradiction.
\end{proof}

\section{Test lines and the singularities of the curve}\label{sec:pencil}

Let $\mathcal B$ be the larger of the nested disks in Case~A and
the disk of $\Gamma=\gamma$ in Case~B. By Lemma~\ref{lem:convex}
its unique equilibrium $O$ lies inside $\Gamma$ and $\gamma$. Put $I=1$ if
$F(O)=0$ and $I=0$ otherwise. For $I=1$, $O$ is an ordinary double
point by Section~\ref{sec:prelim}. For $I=0$, $\mathcal{X}F=KF$
gives $K(O)=0$. Thus
\begin{equation}\label{eq:kfocus}
                   K(O)=I\,(\divergence\mathcal{X})(O).
\end{equation}
By \eqref{eq:means} and \eqref{eq:kfocus}, if $I=0$ then $K$
vanishes at $O$ and has zero integral on $\gamma$. If $I=1$ then
$T$ vanishes at $O$ and has zero integral on $\Gamma$.

For $\rho<1$, the integrals of $L_\rho$ over periodic orbits in
$\mathcal B$ cannot all have the same strict sign. In Case~B the
integral on $\Gamma$ vanishes. In Case~A a common strict sign
would, by \eqref{eq:pint}, make all periodic orbits in the closed
annulus between the two cycles hyperbolic with the same stability.
Orient time so that they repel. A nonperiodic trajectory starting
near a boundary cycle inside this annulus remains there. Since the
annulus contains no equilibrium, the Poincar\'e--Bendixson theorem
forces it to approach a periodic orbit, a contradiction.

We count common zeros of $P^h,Q^h$ on a projective line with
multiplicity, including zeros at infinity. The count is the degree
of the greatest common divisor of the two restricted binary quadrics.

\begin{lemma}\label{lem:pencil}
\resultbookmark{1}{Lemma \thetheorem. Intersections of test lines with the base scheme}
Each of the lines $K=0$ and $L_\rho=0$, $\rho\le1$, meets the
base scheme $Z=\{P^h=Q^h=0\}$ in length at most one over $\C$.
\end{lemma}
\begin{proof}
By B\'ezout, $Z$ has length four. Suppose one of the test lines
meets $Z$ in length at least two. Then the restricted quadrics
are linearly dependent over $\R$, since either one vanishes
identically or they have a common divisor of degree two.
Take the corresponding affine function as $y$. Linear dependence
gives a nonconstant affine function $x$ for which $y$ divides $\mathcal{X}x$.
If the gradients of $x$ and $y$ were proportional, the line
$y=0$ would be invariant. Thus $x,y$ are affine coordinates,
and we can write
\[
                   \mathcal{X}x=y(ax+by+c).
\]
This is the isocline argument of
\cite[proof of Theorem~2]{LS}, applied here to the pencil.
For two distinct projective base points on $K=0$ see
\cite[Theorem~2, pp.~89--90]{CGL}.

If $a=c=0$, then $x$ is monotone along every orbit. It would
be constant on a periodic orbit, placing that orbit in a line.
Otherwise put $H=ax+c$. For $ab\ne0$ we have
\[
             \frac{d}{dt}\left(H e^{-a\int_0^t y\,dt}\right)
                 =ab y^2 e^{-a\int_0^t y\,dt}.
\]
If $H$ vanished on a periodic orbit, integrating from such a zero
over one period would give a contradiction. Hence $H$ has a strict
sign on $\partial\mathcal B$ and, by affinity, on $\mathcal B$.
This also holds if $a=0$ and $c\ne0$.
For $b\ne0$, integrating $(\mathcal{X}x)/H$ over a period now gives
$\int y\,dt=-b\int y^2/H\,dt$. Hence all these integrals of $y$
have the same strict sign, contrary to \eqref{eq:means} for $K$
or $T$ and to the sign condition above for $L_\rho$ with $\rho<1$.

If $b=0$ and $a\ne0$, the line $H=0$ is invariant.
It remains to consider $a=b=0$ and $c\ne0$, when $y=\mathcal{X}(x/c)$.
For $y=K$, $Fe^{-x/c}$ is a regular first integral near $\Gamma$.
For $y=L_\rho$ in Case~A, $e^{-x/c}|F|^{-\rho}$ is a smooth
positive invariant density near $\gamma$. Both contradict isolation.
For $y=L_\rho$ in Case~B, the integral of $\mathcal{X}(x/c)$ along
an open return arc is $O(s^d)$, being the change of a smooth function
between $s$ and $R(s)$. Yet by \eqref{eq:jet} the integral of
$L_\rho$ has a nonzero term of order $d-1$, since $d\ge2$ and
$\rho\le1$.
\end{proof}

At least one of the lines $K=0$ and $T=0$ contains $O$, so
Lemma~\ref{lem:pencil} precludes any other base point common to both.
At a base point at infinity of slope $s_i$, \eqref{eq:top} gives
$K_1(1,s_i)=M_i h'(s_i)$ and
$(\divergence\mathcal{X})_1(1,s_i)=h'(s_i)$. Thus $h'(s_i)\ne0$,
since otherwise the point would lie on both lines. By Lemma~\ref{lem:sheets},
$M_i=0$ or $1$. The point lies on $K=0$ in the first case and
on $T=0$ in the second. Hence at most one base point lies at
infinity. If it exists, it is real by conjugation, its direction
is simple, $(\divergence\mathcal{X})(O)\ne0$ and $M_i=1-I$. Each
of the two lines then meets $Z$ in length one.

\begin{lemma}\label{lem:local}
\resultbookmark{1}{Lemma \thetheorem. Affine singularities of the curve}
Every nonreal affine equilibrium is a smooth point of $F=0$.
At an ordinary double point $E$ of the affine curve,
$K(E)=(\divergence\mathcal{X})(E)$.
At every other affine singularity $E$ of the curve, the vector
field has a nondegenerate real node. At such a node the slow and
fast eigenvalues satisfy $\lambda_f/\lambda_s=\sigma>1$ with
$\sigma$ rational. If $h_E$ and $f$ denote the numbers of sheets
tangent to the slow and fast directions, respectively, then
$h_E\ge2$ and $f\in\{0,1\}$. The curve has multiplicity $h_E+f$
at $E$, and
\begin{equation}\label{eq:weighted}
 \begin{gathered}
  K(E)=h_E\lambda_f+f\lambda_s,\\
  \sigma h_E\in\mathbb Z\quad\text{or}\quad
  \sigma(h_E-1)\in\mathbb Z .
 \end{gathered}
\end{equation}
In particular $0<(\divergence\mathcal{X})(E)/K(E)<1$ in this case.
\end{lemma}
\begin{proof}
At an ordinary double point the cofactor equals the divergence by
Section~\ref{sec:prelim}.
At any other singularity $E$ of multiplicity $m$ the lowest
homogeneous part of $F$ at $E$ is an eigenvector of
the linearized field acting on forms of degree $m$, with eigenvalue
$K(E)$. If both eigenvalues of the field vanish, this action is
nilpotent, so $(\divergence\mathcal{X})(E)=K(E)=0$.
By Lemma~\ref{lem:pencil} this forces $E=O$, where the eigenvalues
are nonreal. If both eigenvalues equal $\lambda\ne0$, then
$K(E)=m\lambda$ and $(\divergence\mathcal{X})(E)/K(E)=2/m$.
A nonscalar Jordan block has only one eigenline, and two sheets
tangent to that line would contradict \eqref{eq:finiteslope}.

Suppose now that the eigenvalues are distinct. Since $E$ is not
an ordinary double point, at least two sheets are tangent to the
same eigenline. Indeed, a branch of multiplicity $d$ gives $d$
sheets over its tangent coordinate. By \eqref{eq:finiteslope}
the ratio of the transverse to the tangential eigenvalue is a
rational number $\sigma>1$. Call the tangent direction slow and
the other direction fast. The reciprocal ratio excludes two sheets
in the fast direction. All pairs of slow sheets first differ at
exponent $\sigma$. As in Lemma~\ref{lem:sheets}, continuation around
the origin shows that the denominator of $\sigma$ divides $h_E$
or $h_E-1$. Taking the slow and fast eigenlines as the $x$- and
$y$-axes, respectively, we see that the initial form is a nonzero
multiple of $x^f y^{h_E}$. This proves \eqref{eq:weighted} and
the strict ratio bound.

A nonreal singularity and its conjugate would thus lie on the same
test line, either $L_\rho=0$ for some real $\rho\le1$ or $K=0$.
The latter line would also contain any conjugate pair of equilibria
off the curve. Both possibilities contradict Lemma~\ref{lem:pencil}.

At a real singularity choose a real direction at infinity, which exists
since the direction equation is cubic. On the line through the
singularity in that direction, the normal component has degree
at most one. A scalar linear part would make it vanish to order
at least two at the singularity, giving an invariant line. Thus at
a singularity other than an ordinary double point the eigenvalues
are distinct. Their ratio forces them to be real and of the same
sign, as asserted.
\end{proof}

\subsection{Two counts on the normalization}
In this subsection we assume that there is no base point at infinity.
Let $\widetilde C$ be the normalization of the complex projective
closure of $F=0$, with genus $g$. By a real point of
$\widetilde C$ we mean a point fixed by the lifted conjugation.
Write $r_\infty$ for the number of points over the line at infinity
and $r_E$ for the number of branches at an affine singularity $E$
of the curve.

The first count involves the length $\ell=\dim_\C\C[x,y]/(P,Q,F)$.
To see why $\ell\ge3$, let $\mathcal A=\C[x,y]/(P,Q)$, of dimension
four. Since $FK=0$ in $\mathcal A$, multiplication by $F$ factors
through $\mathcal A/(K)$, of dimension at most one by
Lemma~\ref{lem:pencil}. Its image therefore has dimension at most
one, so its cokernel has dimension $\ell\ge3$.

\begin{proposition}\label{prop:count}
\resultbookmark{2}{Proposition \thetheorem. Two divisor identities}
With this notation,
\begin{equation}\label{eq:timecount}
 n-r_\infty=2g-2+\ell+\sum_E(r_E-1),
\end{equation}
where $E$ runs through the affine singularities of the curve.
If $\widetilde C$ has a real point outside the lift of $\Gamma$,
then $g\ge1$. For the next identity alone, assume that all equilibria
are simple and that all affine singularities of the curve are ordinary
double points. If $c_*$ is the number of equilibria at smooth points
of the curve, then
\begin{equation}\label{eq:disc}
 \sum_{M_i\ge2}M_i(M_i-1)\alpha_i=n(n-3)+c_* .
\end{equation}
\end{proposition}
\begin{proof}
\emph{The time differential.}
We give the details of the count in \cite[\S2.2, pp.~5--6]{CLT}.
Choose a generic linear coordinate $x$ nonzero on each direction
$p$ at infinity. Since $\mathcal{X}_2(p)$ is a nonzero multiple
of $p$, $P=\mathcal{X}x$ has pole order $2e$ at every pole of $x$
of order $e$. Thus the time differential $\omega=dx/P=dy/Q$ on $\widetilde C$
has order $e-1$ there. These orders sum to $n-r_\infty$.

At a smooth finite point take a regular parametrization $\chi(t)$
and write $\mathcal{X}(\chi(t))=\chi'(t)V(t)$. One component of
$\chi'$ is a unit, so the images of $P,Q$ modulo $F$ generate
$(V)$ locally. Thus the local length of $(P,Q,F)$ is $\ord V$,
the pole order of $\omega=dt/V(t)$, taken as zero at a regular
point of the field.
At a singular point of the curve with invertible linear part of
the field the local length is one and each branch contributes
a simple pole. Indeed, center a branch parametrization
$\chi(t)=a t^m+O(t^{m+1})$ at the point, and let $B$ be the
linear part. In $\mathcal{X}(\chi(t))=\chi'(t)V(t)$ the left side has
order $m$ since $Ba\ne0$. Comparing orders and then leading
coefficients gives $V(t)=(\lambda/m)t+O(t^2)$ and $Ba=\lambda a$,
with $\lambda\ne0$.

By Lemma~\ref{lem:local}, the remaining singularities are ordinary
double points with degenerate linear part.
At such a point take $F=uv$ up to a unit and write the field as
$(uA,vB)$. At least one of $A,B$ is a unit, since otherwise
the divergence and the cofactor would both vanish at the point,
forcing it to be $O$, where the linear part is invertible.
Say $A$ is a unit.
The local ideal $(uA,vB,uv)$ is $(u,vB(0,v))$, and coprimality
excludes $B(0,v)\equiv0$. The local length is the pole
order of $dv/(vB(0,v))$ on $u=0$, while $du/(uA(u,0))$ on $v=0$
adds one simple pole. Thus even at a multiple base point the total
pole order exceeds the local length by $r_E-1$.
Summing and using the degree $2g-2$ of the canonical divisor gives
\eqref{eq:timecount}.

\emph{The divisor of $P/F_y$.}
For \eqref{eq:disc} use the meromorphic function $P/F_y$ on
$\widetilde C$. Since $\mathcal{X}F=KF$, it can also be written
as $-Q/F_x$. Choose a generic chart in which all directions at infinity
and all tangents at finite equilibria on the curve have finite slope.
At a smooth finite point use the expression whose denominator
is a unit. The numerator is a unit unless the point is an equilibrium,
where the invertible linearization gives a simple zero of the quotient.
At an ordinary double point both $P$
and $F_y$ have simple zeros on each branch, since the leading
velocity is a nonzero multiple of the tangent vector and the other
branch intersects it transversely. Thus the finite orders sum
to $c_*$.

At direction $i$ write $\widehat F(s,w)=w^nF(1/w,s/w)$.
By Weierstrass preparation, on each sheet $\widehat F_s$ is a unit
times the product of the
differences between that sheet and the other $M_i-1$ sheets there.
By Lemma~\ref{lem:sheets} each difference has order $\alpha_i$
in $w$. Thus on a branch with $\ord w=e$, the identity
$F_y=w^{1-n}\widehat F_s$ gives
\[
      \ord(P/F_y)=e\big(n-3-(M_i-1)\alpha_i\big),
\]
where the last term is zero for $M_i=1$. The sum of the orders
$e$ at this direction is $M_i$. Since the divisor of $P/F_y$ has
degree zero, summing over all directions and adding $c_*$ gives
\eqref{eq:disc}.

Finally, $\Gamma$ lifts to an entire connected component of the
real locus of $\widetilde C$. A further real point would give
another component, impossible in genus zero. In particular, when
$I=1$ the two points over $O$ do not supply such a point, since
conjugation interchanges them.
\end{proof}

\section{Comparison of the two parts of a return}\label{sec:compare}

Cao, Llibre and Tang \cite[Lemma~4.2, Proposition~4.3 and
Corollary~4.4, pp.~17--19]{CLT} compare two excursions of a return,
including periodic orbits with multiplier one both on and off the
curve. Here we keep the two excursion integrals unnormalized.
When the multiplier is one, the derivatives of the two masses
agree. An explicit formula then gives the strict sign of the first
variation even for a single oval.

Suppose that an analytic change of coordinates on a neighborhood
of $\mathcal B$ brings the system to the form
\begin{equation}\label{eq:lienard}
                 \dot U=v,\qquad \dot v=f(U)v-g(U).
\end{equation}
Here $O$ is the origin, $g(0)=0$, $g'(0)>0$, and $Ug(U)>0$ for
$U\ne0$. Suppose also that multiplying $F$ by a nonvanishing
analytic function gives a function $\Psi$ satisfying
$\mathcal{X}\Psi=k(U)\Psi$ in these coordinates. All functions
in these equations are analytic.

The change of coordinates preserves the trace at $O$
and the multipliers of periodic orbits. Multiplying $F$ by a unit
adds to the cofactor the derivative along the flow of the logarithm
of the absolute value of the unit. Since the divergence in the
new coordinates is $f(U)$, we have $k(0)=I f(0)$. The identities
\eqref{eq:means} and \eqref{eq:pint} hold with $f$ and $k$ in
place of the original divergence and cofactor, respectively.
Let $x=x(U)$ be smooth with $dx/dU>0$ on this neighborhood.
Write $w=x(0)$ and denote the closed $x$-projection of
$\mathcal B$ by $\mathcal I$.

\begin{proposition}\label{prop:compare}
\resultbookmark{1}{Proposition \thetheorem. Comparison of return arcs}
Take $\xi=f-\rho k$ for some $\rho<1$, or take $\xi=k$ or $\xi=f-k$.
Suppose that, for $x\in\mathcal I\setminus\{w\}$,
\begin{equation}\label{eq:kernel}
 \frac{\xi}{g}=\mathcal W(x)\frac{a x+b_1}{x-w},
\end{equation}
where $a,b_1$ are real constants, not both zero. Assume that
$\mathcal W$ is smooth and positive on $\mathcal I$ and that
$\mathcal W'$ has a strict constant sign there. At $w$ we read
the formula after multiplying by $g$, since $g/(x-w)$ extends
smoothly with a positive value. Then neither Case~A nor Case~B
is possible.
\end{proposition}

\begin{proof}
First take $\xi=f-\rho k$ with $\rho<1$, and write $J=\xi/g$.
By the sign condition in Section~\ref{sec:pencil}, the integrals
of $\xi$ on periodic orbits in $\mathcal B$ cannot all have the
same strict sign. This already forces $a\ne0$, since $g/(x-w)$
is strictly positive, including its limiting value at $w$.

Reflecting $U,v,x$ simultaneously replaces $J(x)$ by $-J(-x)$
and $\mathcal W(x)$ by $\mathcal W(-x)$, so we may take
$\mathcal W$ decreasing. Reversing time and $v$ changes the signs
of $f,k$ and preserves $g$, so we may then take $a>0$. The
condition on the signs of the integrals is unchanged by either
operation. We use this orientation for all returns below.

We first locate the zero $\zeta=-b_1/a$. Since
$\dot v=f(U)\dot U-g(U)$, the integral of $g$ on a periodic orbit
is zero. If $\zeta\ge w$, then $J>a{\mathcal W}(w)$ to the left
of $w$ and $J<a{\mathcal W}(w)$ to the right. Since $g$ changes
sign at $w$, this gives
$\int\xi\,dt=\int(J-a{\mathcal W}(w))g\,dt<0$ on every periodic
orbit, a contradiction. Hence $\zeta<w$. At $U=0$, where $x=w$,
we therefore have $\xi(0)=(1-\rho I)f(0)>0$, so $O$ is a repelling focus.

\emph{The two excursions.}
Every periodic orbit in the disk surrounds $O$. Its winding
number and the orientation of the crossings imply that it crosses
each half of $U=0$ exactly once. There is just one turn on each
side, since at $v=0$ the sign of $\dot v=-g(U)$ is fixed on that
side. Near each periodic orbit start at $(0,z)$, $z>0$, and write
$s(z)<0$ for the ordinate at the end of the right excursion and
$\Pi(z)>0$ for the return ordinate. By transversality the crossing
and turning times depend analytically on $z$. Use the flux coordinate
$q=z^2/2$ and set $R(q)=\Pi(z)^2/2$. The normal velocities at
the crossings are $z,s,\Pi$. Write $E_R(q)=\exp\int_{\mathrm{right}} f\,dt$
for the flow determinant on the right excursion. The determinant
formula gives $ds/dq=E_R(q)/s$ on that excursion. Applied to the
entire return arc, it gives
\[
  R'(q)=\frac{\Pi(z)\Pi'(z)}{z}=\exp\int f\,dt .
\]
On each excursion the integral of $f(U)\dot U$ vanishes because
both endpoints lie on $U=0$. Thus integrating
$\dot v=f(U)\dot U-g(U)$ gives the respective masses of $|g|\,dt$,
\[
                 M_R=z-s,\qquad M_L=\Pi-s .
\]

\emph{The multiplier and the return integral.}
Write $\mathcal E(q)=\int\xi\,dt$ along the return arc and set
$\phi(q)=\Psi(0,z)$. For $\phi(q)\ne0$ we have
\begin{equation}\label{eq:open}
  \mathcal E(q)=\log R'(q)-\rho\log|\phi(R(q))/\phi(q)|.
\end{equation}
At a fixed point $q_*$ corresponding to a periodic orbit $\Lambda$,
we obtain
\begin{equation}\label{eq:neutral}
 \begin{aligned}
  \mathcal E(q_*)&=(1-\rho\epsilon_\Lambda)\log R'(q_*),\\
  \mathcal E'(q_*)&=(1-\rho\epsilon_\Lambda/2)R''(q_*)
                                &&\text{if } R'(q_*)=1 .
 \end{aligned}
\end{equation}
Compare \cite[(4.4)--(4.6), p.~18]{CLT} with $\lambda=1$ and
$\nu=-\rho$. We allow $R''(q_*)=0$ at this stage.
Indeed, transversality and regularity on any carrier orbit give
$\phi(q)=(q-q_*)^{\epsilon_\Lambda} u(q)$ with $u(q_*)\ne0$. Substituting
this factorization in \eqref{eq:open} and taking the limit gives
the first identity. If $R'(q_*)=1$, the logarithm of the unit ratio
has derivative $(u'/u)(q_*)(R'(q_*)-1)=0$, while the divided
difference $(R(q)-q_*)/(q-q_*)$ extends with value one and
derivative $R''(q_*)/2$. This gives the second identity, since
$\mathcal E$ is smooth as a time integral. Both coefficients in
\eqref{eq:neutral} are positive.

\emph{Comparison of closed orbits.}
By the sign condition, choose a periodic orbit with
$\mathcal E(q_*)\ge0$. Write $z_*=\sqrt{2q_*}$, $s_*=s(z_*)$
and $M_*=z_*-s_*$.

For any closed return with $\mathcal E\le0$, let $x_R,x_L$ denote
the two turning abscissae. The sign of $\xi$ forces $x_L<\zeta$.
On each excursion $h=R,L$, put $j_h=J(x_h)$ and
$B_h=\xi-j_h g$. This makes $B_h$ vanish at
the turn. Now $J=a{\mathcal W}(x)(x-\zeta)/(x-w)$ decreases
strictly on each of $x<\zeta$ and $x>w$ and is nonpositive on
$[\zeta,w)$. Since $B_h=(J-j_h)g$ away from $U=0$, it is positive
from $U=0$ up to the turn on its side and negative beyond the
turn. Thus the common mass $M=M_R=M_L$ satisfies
\[
             0<\sum_h\int_h B_h\,dt=\mathcal E+(j_L-j_R)M.
\]
Since $\mathcal E\le0$ and $M>0$, it follows that $j_L>j_R$.

Suppose this orbit lay inside the starred one. At each $U$ between
the inner turns, both velocities $v_-<0<v_+$ have larger absolute
values on the outer orbit. Thus the time density
$(1/v_++1/|v_-|)\,dU$ is larger on the inner orbit. Its inverse
square root singularities are integrable since $\ddot U=-g(U)\ne0$
at the turns. On the additional intervals traversed by the outer
orbit, $B_h<0$. Comparing the integrals of the same $B_h$ gives
\[
  \mathcal E(q)-\mathcal E(q_*)>(j_L-j_R)(M_*-M)>0
\]
since $z<z_*$ and $s>s_*$. This contradicts
$\mathcal E(q)\le0\le\mathcal E(q_*)$. By \eqref{eq:neutral},
every inner periodic orbit is therefore hyperbolic and repelling.

We still need the stability of the starred orbit from inside.
When $R'(q_*)=1$, the linear term in the return map does not
determine this stability. We therefore compare the starred orbit
with nearby open returns, which need not have equal left and
right masses.

\emph{First variation when the multiplier is one.}
Suppose $\mathcal E(q_*)=0$. The preceding calculation of
$j_L>j_R$ applies to the starred orbit itself. We evaluate
$j_h=J(x_h)$ at its turns and keep $j_h,B_h$ fixed as $q$
varies. No derivatives of the turning points are needed.
Since $d\Pi/dq=R'/\Pi$ and $R'(q_*)=1$, the two masses satisfy
\[
      M_R'(q_*)=M_L'(q_*)=\frac{1}{z_*}-\frac{E_R(q_*)}{s_*}>0.
\]

Let $U_q$ denote the partial derivative at fixed time along the
starred solution. Since $U_q(0)=0$ and $\dot U_q(0)=1/z_*$,
the variational determinant $E=v\dot U_q-\dot v\,U_q$ starts
at one. Both the velocity and the variation solve the variational
equation, so $\dot E=f(U)E$ and $E>0$. On each excursion, away
from the turn, we have
\[
 \frac{d}{dt}\left(\frac{B_h U_q}{v}\right)
   =B_h'(U)U_q+\frac{B_h E}{v^2}.
\]
At a turn $v$ has a simple zero, whereas $B_h(U(t))$ vanishes
to order at least two because $B_h$ vanishes at the turn and
$\dot U=v$. Thus $B_h U_q/v$ extends analytically through the turn
with value zero, and $B_h E/v^2$ remains bounded. At each moving
endpoint $t_i(q)$, differentiating $U(t_i(q),q)=0$ gives
$U_q/v=-t_i'(q_*)$. Integrating the derivative contributes
$[B_h U_q/v]$ at the endpoints of the excursion.
Adding the term $[B_h t_i']$ from the moving
limits gives zero, with brackets denoting final minus initial
values. Hence
\[
 \left.\frac{d}{dq}\int_{h(q)} B_h\,dt\right|_{q_*}
      =-\int_{h(q_*)}\frac{B_h E}{v^2}\,dt .
\]
Since $\int_{\rm right}g\,dt=M_R$ and $\int_{\rm left}g\,dt=-M_L$,
summing the two variations gives
\[
 -\mathcal E'(q_*)=(j_L-j_R)M_R'(q_*)+
   \sum_h\int_{h(q_*)}\frac{B_h E}{v^2}\,dt>0 .
\]
The mass term is positive since $j_L>j_R$, and each integral is
positive since $B_h,E>0$ away from the turn. By \eqref{eq:neutral},
$\mathcal E'(q_*)=(1-\rho\epsilon_\Lambda/2)R''(q_*)$ for the
starred orbit $\Lambda$. Hence $R''(q_*)<0$.
In particular, $R(q)<q$ just below $q_*$. Contact of order at
least three would give $R''(q_*)=0$, contradicting the strict
inequality even if the starred orbit were the only periodic orbit.

If $\mathcal E(q_*)>0$, then $R'(q_*)>1$ by \eqref{eq:neutral}.
Thus in either case the chosen orbit repels on its inner side.
A nonperiodic trajectory starting just inside cannot accumulate at
$O$. Indeed, in coordinates putting the linear part in real normal
form, the field points out of all sufficiently small circles about
the repelling focus. By the Poincar\'e--Bendixson theorem the
trajectory must approach a periodic orbit. Neither the chosen orbit
nor any inner orbit can be approached this way.

\emph{The endpoint tests.}
For $\xi=k$ or $\xi=f-k$, \eqref{eq:means} gives zero integral
on $\gamma$ or $\Gamma$, respectively. Since $g/(x-w)>0$ with
the removable value understood, $a\ne0$ and $\zeta=-b_1/a$ is
a simple zero of $\xi$ in the interior of $\mathcal I$.
We perturb only the test function. For $\delta>0$ put
\[
 A_\delta(x)=(x-w)(\xi+\delta f)/g .
\]
As $\delta\downarrow0$, $A_\delta$ converges in $C^2$ to
$a {\mathcal W}(x)(x-\zeta)$. For small $\delta$ it has a
unique zero $\zeta_\delta$. The identity
\[
 \frac{A_\delta(x)}{a(x-\zeta_\delta)}
   =\frac1a\int_0^1 A_\delta'(\zeta_\delta+t(x-\zeta_\delta))\,dt
\]
shows that the quotient converges in $C^1(\mathcal I)$ to $\mathcal W$.
Hence the new weight is positive and its derivative retains the
strict sign of $\mathcal W'$. The perturbed tests are respectively
$\delta(f+k/\delta)$ and $(1+\delta)(f-k/(1+\delta))$.
Dividing by the positive factors $\delta$ and $1+\delta$ gives
tests of the form $f-\rho k$ with $\rho<1$, already excluded.
\end{proof}

In the following construction of \eqref{eq:lienard} for
Proposition~\ref{prop:compare}, $U$ cancels the quadratic velocity
term and the factor multiplying $F$ makes the cofactor depend on
$U$ alone.

\begin{lemma}\label{lem:projection}
\resultbookmark{1}{Lemma \thetheorem. Choice of projection coordinates}
Choose two distinct real directions as the vertical and horizontal
axes, neither of them a base point. Scale the coordinates so that
\[
   P=A(x)+b(x)y,\qquad Q=y(Cx+y+z)+l x+q,
\]
where $A(x)=x^2+ux+p$ and $b(x)=Bx+b_0$. With $Y=-A/b$, define
\[
       H=b^2Q(x,Y)=A^2-b(Cx+z)A+b^2(lx+q).
\]
The coefficient of $x^4$ in $H$ is $1-BC$, and the roots of $H$
are the abscissae of the finite equilibria, counted with their
local lengths. At each root $r$,
$H'(r)=-b(r)\det\mathrm{D}\mathcal{X}(r,Y(r))$. On the closed
$x$-projection of $\mathcal B$, $b$ does not vanish and the only
root of $H$ is $w=x_O$.

On this projection choose an increasing coordinate $U=U(x)$
with $U(w)=0$ and $U'>0$ satisfying
\[
              \frac{U''}{U'}=-\frac{1+B}{b}.
\]
Putting $v=U'P$ gives \eqref{eq:lienard} with
\begin{equation}\label{eq:projection}
     f=(\divergence\mathcal{X})(x,Y),\qquad g=-U'H/b.
\end{equation}
Here the divergence is computed in the $(x,y)$ coordinates.
The function
\[
               \Psi=F\exp\left(-\int^x\frac{K_y}{b(s)}\,ds\right)
\]
has cofactor $k=K(x,Y)$.
\end{lemma}
\begin{proof}
The two nonzero radial coefficients permit the stated scaling.
The nonreal eigenvalues at $O$ give $b(w)\ne0$. At any zero of
$b$ we have $A\ne0$, since otherwise the corresponding vertical
line would be invariant. Hence at every root of $H$ the equation
$P=0$ eliminates $y$ with a unit coefficient, giving the
multiplicity assertion. Differentiation gives the determinant
formula.

At a real zero of $b$ the vertical line misses the disk, since
its normal velocity is constant and nonzero. On the vertical line
through any real equilibrium other than $O$, the normal velocity
has just one zero, at that equilibrium. By Lemma~\ref{lem:convex}
the line can neither cut the disk nor be tangent to its boundary.

The change to $(U,v)$ has Jacobian $(U')^2b$ and is one-to-one
on a strip containing $\mathcal B$, since $U$ determines $x$ and
$v$ then determines $y$. In differentiating $v$, the coefficient
of $P^2$ is $U''+U'(1+B)/b=0$, leaving the expressions for $f,g$
in \eqref{eq:projection}. We have $g'(0)=\det\mathrm{D}\mathcal{X}(O)>0$,
and $g$ has no other zero in the projection. Finally, the logarithmic
derivative along the flow of the positive factor in $\Psi$ subtracts
$K_y(y-Y)$ from $K$, leaving $K(x,Y)$.
\end{proof}

\section{A base point at infinity}\label{sec:base}

Suppose there is a base point at infinity. By Section~\ref{sec:pencil}
it is a simple real direction with intersection number $j=1-I$.
Take this direction to be vertical. Then $P_2$ and $Q_2$ share
the factor $x$, and simplicity forces the coefficient of $xy$ in
$P_2$ to be nonzero. A shear in $y$, followed by translation and
scaling, gives
\begin{equation}\label{eq:base}
 P=xy+1,\qquad Q=q x^2+dxy+A x+B y+C .
\end{equation}
The constant in $P$ before scaling cannot vanish, since there is
no invariant line. The other directions have slopes $R,S$ with
$R+S=d$ and $RS=-q\ne0$, the inequality following from uniqueness
of the base point at infinity. A repeated slope could carry at
most one sheet, whereas $n-j\ge4$ sheets remain. Denote the
intersection numbers at $R,S$ by $k,m$. With $c_0=kS+mR$ we have
\begin{equation}\label{eq:baseK}
 K=jy+c_0x+(n-j)B,\qquad \divergence\mathcal{X}=y+dx+B .
\end{equation}
Indeed, the leading form $x^j(y-Rx)^k(y-Sx)^m$ gives $K_1$.
To find the constant term of $K$ when $j=0$, compare coefficients
of $y^n$ in $\mathcal{X}F=KF$ at $x=0$. When $j=1$, the equation
in $y^n$ forces the coefficient of $y^{n-1}$ in $F$ to be $x$.
Writing $a_{n-2}(x)$ for the coefficient of $y^{n-2}$ and comparing
coefficients of $y^{n-1}$ gives
\[
 1+xa_{n-2}'+(n-1)x(dx+B)=a_{n-2}+x(c_0x+K(0,0)),
\]
whose linear terms give $K(0,0)=(n-1)B$.

If $R,S$ form a nonreal conjugate pair, then $k=m\ge2$ and the separation
exponent $1-S/R$ is real and positive. Thus $S=-R$, so $d=c_0=0$,
making $K$ or $T$ constant in contradiction to Lemma~\ref{lem:area}.
Hence $R,S$ are real. Since $P(0,y)=1$, the disk $\mathcal B$
misses $x=0$. If $B=0$, then $K$ for $j=0$ or $T$ for $j=1$
is a nonzero multiple of $x$, contrary to \eqref{eq:means}.

The abscissae of the finite equilibria are the roots of the cubic
\[
             H(x)=xQ(x,-1/x)=q x^3+A x^2+(C-d)x-B .
\]
At a root $r$ the Jacobian determinant is
$J(r)=\det\mathrm{D}\mathcal{X}(r,-1/r)=-H'(r)$.
Evaluate $K,T$ at the same point. Apart from $w=x_O$, all roots satisfy
$KT\ne0$, since both test lines already meet $Z$. The corresponding
equilibria lie on the curve. By Lemma~\ref{lem:local} they are
either nondegenerate nodes or smooth points with eigenvalues $K,T$.
Hence all roots are simple.

\emph{Three real roots.}
The signs of $J$ alternate. Since $J(w)>0$, we may label the
exterior roots $r,s$ so that $(r,-1/r)$ is a saddle.
The curve is smooth there. At this saddle take
$\rho=1+T/K<1$, so $L_\rho(r,-1/r)=0$.
As in Lemma~\ref{lem:projection}, neither exterior abscissa belongs
to the closed projection of $\mathcal B$. Use the coordinates
\[
 U=\log|x/w|,\qquad v=y+1/x .
\]
The inverse is $x=we^U$, $y=v-1/x$. Differentiation gives
\eqref{eq:lienard} with
\[
 f(U)=(\divergence\mathcal{X})(x,-1/x),\qquad g(U)=-H(x)/x .
\]
Here the divergence is taken in the original $(x,y)$ coordinates.
We have $g'(0)=-H'(w)>0$, so $Ug(U)>0$ away from zero on the
projection. The function $\Psi=F|x|^{-j}$ satisfies
$\mathcal{X}\Psi=K(x,-1/x)\Psi$. Thus the test function
$\xi=L_\rho(x,-1/x)$ gives
\[
 \frac{\xi}{g}=-\frac{xL_\rho(x,-1/x)}{H(x)} .
\]
The numerator is a nonzero polynomial of degree at most two,
since no nonconstant affine function vanishes identically on
$xy=-1$. Cancelling $x-r$ gives \eqref{eq:kernel} with weight
$1/|x-s|$ up to a constant. If $x<0$, use $-x$ as the increasing
parameter. Proposition~\ref{prop:compare} gives a contradiction.

\emph{Two conjugate roots.}
Both give smooth points, so $KT/J=1$ at each, while $KT=0$ at
$w$. Thus $\sum KT/J=2$ over the three equilibria. The residues
at zero and infinity of $K(x,-1/x)T(x,-1/x)\,dx/H(x)$ give
\[
 2=\begin{cases}n& j=0,\\ 2-n& j=1\end{cases}
           \ -\frac{c_0(d-c_0)}{q}.
\]
Indeed, the other residues are $-KT/J$. Since $J(w)>0$, we have
$q<0$. Order the slopes so that $t=S/R\in(0,1)$.
The exponent $1-1/t$ at $S$ is negative, hence $m\le1$.
The subtracted fraction equals $(kt+m)((k-1)t+m-1)/t$.
For $j=1,m=0$ the identity gives $k(k-1)t=-1$, and for $j=m=1$
the positive fraction would have to equal $-n$.
For $j=0,m=1$ it gives $(kt+1)(k-1)=k-1$, again impossible.

Only $j=m=0$ remains, with $t=2/k$. The exponent $1-2/k$ has
denominator $e=k/\gcd(k,2)>1$ dividing $k$, so there is no
exceptional sheet. Over the unique point at infinity of the
projective curve, each group of $e$ sheets gives a pole of order
$et$ of $y-Rx$. Its total pole order is therefore $kt=2$.
Yet $j=0$ gives $I=1$. The line of slope $R$ through $O$ meets
$\Gamma$ twice and has intersection multiplicity at least two at
$O$. Thus one fiber of $y-Rx$ has degree at least four, a
contradiction.

\section{Nonreal or repeated directions}\label{sec:remaining}

Suppose two directions are nonreal. A linear change of coordinates
puts them at $x^2+y^2=0$. Rotate the real direction to $x=0$ and
scale time so that $xQ_2-yP_2=x(x^2+y^2)$. Subtracting $x(-y,x)$
from $(P_2,Q_2)$ leaves a radial field. Thus, after multiplying
$F$ by a constant, we have
\begin{equation}\label{eq:circular}
 (P_2,Q_2)=(ux+by)(x,y)+x(-y,x),\qquad
 F_n=x^k(x^2+y^2)^m,
\end{equation}
where $k+2m=n$.

We first exclude $m\ge2$. For $m\le1$ the separation exponent at
the real direction determines the argument. Above one, it leads
to a projection of degree two. Below one, it leads to the same
quartic as a repeated direction. Lemma~\ref{two:integer} excludes
exponent one.

\subsection{Several sheets at a nonreal direction}
Suppose $m\ge2$. By Lemma~\ref{lem:sheets} the separation
exponent $-2\mathrm i/(u+(b-1)\mathrm i)$ at slope $\mathrm i$
is positive and rational. Hence $u=0$, $b<1$, and the exponent
is $2/(1-b)$. Now
$K_1=(nb-k)y$ and $(\divergence\mathcal{X})_1=(3b-1)y$.
By Lemma~\ref{lem:area},
\[
                     (3b-1)/(nb-k)>1 .
\]
For $k=0$ this gives $-1/(n-3)<b<0$, placing $2/(1-b)$ in the
interval of Lemma~\ref{lem:reflection} and contradicting isolation
of $\Gamma$. For $k=1$ the inequality gives $0<b<1/n$.
For $k\ge2$ the vertical exponent $1/b$ must be positive.
Thus $0<b<1$ in all remaining cases.

Translate both coordinates to obtain
\[
 P=(b-1)xy+c,\qquad Q=x^2+by^2+A x+B y+C .
\]
Here $c\ne0$, since otherwise $x=0$ would be invariant.
Put $O=(x_0,y_0)$ and let $\langle\cdot\rangle$ denote the
time average on $\gamma$ if $I=0$ and on $\Gamma$ if $I=1$.
By \eqref{eq:means} and \eqref{eq:kfocus},
$\langle y\rangle=y_0$, since $K$ in the first case and $T$ in
the second are nonconstant affine functions of $y$.
The disk misses $x=0$ because $P=c\ne0$ on this line.
Averaging $\mathcal{X}\log|x|$ and using $P(O)=0$ now gives
$\langle x_0/x\rangle=1$. Strict convexity of the reciprocal on
the positive axis then gives $\langle x/x_0\rangle>1$.
But $P_y(O)Q_x(O)<0$ implies $x_0Q_x(O)>0$, so
\[
 0=\langle Q\rangle-Q(O)=Q_x(O)(\langle x\rangle-x_0)
       +\langle(x-x_0)^2+b(y-y_0)^2\rangle>0 .
\]

\subsection{Projections of degree two}
When $\deg x=2$, the two sheets satisfy a quadratic equation over
$\C(x)$. Here and in Lemma~\ref{one:double} we use coordinates with
\[
 P=p_0(x)+axy,\qquad Q=q_0(x)+q_1(x)y+by^2,
\]
where $a\ne0$. Write the sheets as $y_\pm=s(x)\pm\sqrt{h(x)}$
with rational functions $s,h$. At any finite $x$ where both are
regular, $(y-s)^2=h$ describes the entire affine fiber. Indeed,
$F$ is the product of $(y-s)^2-h$ and the coefficient of $y^2$
in $F$. This coefficient cannot vanish there, since $F$ would
then have a vertical line as a factor.

The mean and product of $P(x,y_+)$ and $P(x,y_-)$ are
\[
 U=p_0+axs,\qquad V=U^2-a^2x^2h,
\]
respectively. Put $N=a^2x^2 q_0-ax p_0q_1+b p_0^2$.
Adding and subtracting the equations $P(x,y_\pm)y_\pm'=Q(x,y_\pm)$
gives the first two identities below. Eliminating $s'$ gives the third.
\begin{equation}\label{eq:twosheet}
 \begin{aligned}
 U h'/h&=2(q_1+2bs-ax s'),\\
 Q(x,s)+bh&=Us'+ax h'/2,\\
 V(2b-ax h'/h)&=2N.
 \end{aligned}
\end{equation}
When $p_0(0)\ne0$, the line
$x=0$ misses the disk, so the projection of $\Gamma$ lies on one
open half-axis. Suppose $s,h$ are regular at an endpoint $x_0$.
There $P=0$ and $Q\ne0$, so $\mathcal{X}F=KF$ gives $F_y=0$. Hence $y=s(x_0)$
and $h(x_0)=0$. At this point $F_x$ is $-h'(x_0)$ times the
coefficient of $y^2$. Regularity gives $F_x\ne0$, so the zero
of $h$ is simple.
In the interior, wherever $s,h$ are regular, the chord property
gives $h>0$.

In two applications Rolle's theorem gives two zeros of an auxiliary
polynomial $B$ defined below.
The next lemma turns this information into a constraint on $U$.

\begin{lemma}\label{lem:rolle}
\resultbookmark{2}{Lemma \thetheorem. A nonzero polynomial coefficient}
Let $L,U,V$ be nonzero polynomials in $v$, with $L(0)\ne0$.
Let $H$ be the monic product of the distinct linear factors of
$L$ over $\C$ and set $B=H(l-vL'/L)$, where $l=\deg L$.
Suppose $H$ divides both $U$ and $V$ and $4\le d=\deg U<l$.
Assume that
\[
 \deg V=d+2,\qquad \deg((V/H)B)\le4 .
\]
Suppose also that $B$ has at least two distinct zeros, one of
which is a zero of $V/H$, and that every multiple zero of $L$
is a zero of $V/H$. Then the coefficient of $v^{d-1}$ in $U$
is nonzero.
\end{lemma}
\begin{proof}
At a root $t$ of $L$ of multiplicity $m_t$ one has
$B(t)=-tm_t H'(t)\ne0$. Since $\deg H\le d$, we have
$\deg(V/H)\ge2$. Also $\deg B\ge2$, so the bound on the product
forces $\deg B=\deg(V/H)=2$ and $\deg H=d$. Thus $U$ is
proportional to $H$. A zero of $V/H$ shared with $B$ cannot be a
root of $L$. This leaves room for at most one multiple root of
$L$, and $l>d$ guarantees at least one. Denoting it by $t$, we
obtain $L=\mathrm{const}\,(v-t)^{l-d}H$. If the coefficient of
$v^{d-1}$ vanished in $U$, it would also vanish in $H$. The same
coefficient in $B=lH-vH'-(l-d)vH/(v-t)$ would then be
$-(l-d)t\ne0$, contrary to $\deg B=2$ and $d\ge4$.
\end{proof}

\subsection{Contact with a real direction}

We combine the local argument for integral separation exponents
in \cite[Lemma~2.5, p.~11]{CLT} with two bounds obtained by
intersecting the curve with parallel lines.
\begin{lemma}\label{two:integer}
\resultbookmark{2}{Lemma \thetheorem. Restrictions on the separation exponent}
At a real direction with intersection number $M\ge2$, the
separation exponent $\alpha$ differs from $1,2,3$. Moreover
\[
 M\min(\alpha,2)\le n,\qquad
 n-M\min(\alpha,1)\ge 2+2I .
\]
\end{lemma}
\begin{proof}
Take the direction horizontal and normalize the coefficient of
$x^2$ in $P$ to one. Then the coefficient of $xy$ in $Q$ is
$1-\alpha$. If $\alpha=1$, the sheets are single-valued with
$y=c+O(1/x)$. With $O$ at the origin, boundedness of $P\,dy/dx=Q$
forces the linear $x$-term in $Q$ to vanish, contrary to the
nonreal spectrum.

Otherwise a translation in $y$ puts the system in the form
\[
 P=x^2+Bxy+u x+R(y),\qquad Q=(1-\alpha)xy+q y^2+d y+h ,
\]
where $h\ne0$ by the exclusion of invariant lines.
In $s=y/x$, $w=1/x$ the sheet equation reads
$w\,ds/dw=\alpha s+O(s^2,ws,w^2)$. Thus $s$ has order at
least $\min(\alpha,2)$ on each sheet. Summing these orders gives
the contribution at this direction to the intersection with $y=0$,
which is at most $n$. For the parallel line through $O$, the order
of $s-y_Ow$ on each sheet is at least $\min(\alpha,1)$. There are
at least $2+2I$ further intersections on $\Gamma$ and at $O$.
This proves both bounds.

For $\alpha=2,3$ the expansion $y=a_1/x+a_2/x^2+\cdots$ gives
$(\alpha-2)a_1=h$, excluding $\alpha=2$. For $\alpha=3$ the
next coefficient gives $(u+d)h=0$. Thus $\divergence\mathcal{X}=(B+2q)y$, contrary to
Lemma~\ref{lem:area} since the normal velocity on $y=0$ is the
nonzero constant $h$.
\end{proof}

The next lemma links the finite equilibria to the distribution
of sheets at infinity. We will apply it both here and in
Section~\ref{sec:two}.

\begin{lemma}\label{two:multiple}
\resultbookmark{2}{Lemma \thetheorem. Directions with several sheets}
Suppose the finite equilibria are $O$, a saddle $S$ and a nonreal
conjugate pair. Then at least two directions have intersection
number at least two.
\end{lemma}
\begin{proof}
All four equilibria are simple. By Lemma~\ref{lem:local} the nonreal
pair are smooth points, and by \eqref{eq:finiteslope} the only possible
singularities at $O,S$ are ordinary double points. Thus \eqref{eq:disc}
holds with $c_*=2$ or $3$, the latter when $S$ is smooth on the curve.

Since $n\ge5$, at least one direction carries several sheets.
If it is unique, conjugation forces it to be real. We then have
$M=n-j$ for $j=0,1,2$, and \eqref{eq:disc} gives
\[
 \alpha=\frac{n(n-3)+c_*}{M(M-1)} .
\]
For $j=1$ we get $\alpha\ge1$, so $n-M\min(\alpha,1)=1$,
contrary to Lemma~\ref{two:integer}. For $j=2$ we get
$\alpha\ge1+2/(M-1)$, whence $M\min(\alpha,2)>M+2=n$ since
$M\ge3$, again contradicting that lemma.

For $j=0$, $\alpha=1-(2n-c_*)/[n(n-1)]$. By Lemma~\ref{lem:sheets}
either $n$ or $n-1$ divides $2n-c_*$. Thus $c_*=2$,
$\alpha=1-2/n$ and there is no exceptional sheet, since the
denominator $n/\gcd(n,2)>1$ divides $n$.

Take this direction to be vertical. Since its exponent differs
from one, the coefficient of $xy$ in $P$ is nonzero. A shear in
$y$, translations and a scaling give
\[
 P=1+xy,\qquad Q=f y^2+q_1(x)y+q_0(x),
\]
where $f=1/(1-\alpha)=n/2$.
The constant in $P$ is nonzero before scaling since a real invariant
line is excluded. On every sheet $x/y$ has order $\alpha$ in $1/y$.
Thus $x$ has poles at all points over infinity, of total order
$n(1-\alpha)=2$, and both values of $y$ grow as nonzero multiples
of $x^f$.

Apply \eqref{eq:twosheet} with $p_0=a=1$, $b=f$. Neither sheet has
a pole over finite $x$, so $s,h$ are polynomials. At infinity we obtain
$\deg U\le\lfloor f\rfloor+1$ and $\deg V=2f+2$. Let $H$ be the
monic product of the distinct linear factors of $h$. The first
identity gives $H\mid U$, hence $h(0)\ne0$ since $U(0)=1$. Thus
$H\mid V$. Rolle's theorem for $h/|x|^{2f}$ between the projection
endpoints gives a zero of $H(2f-xh'/h)$. This polynomial is nonzero
since $N=x^2Q(x,-1/x)\not\equiv0$ by coprimality. Its degree is
at least one, so the last identity gives
\[
 4\ge\deg(2N)\ge 2f+2-(\lfloor f\rfloor+1)+1
                =\lceil f\rceil+2,
\]
contrary to $f=n/2$ and $n\ge5$.
\end{proof}

\subsection{Bounded projection at the real direction}
Return to \eqref{eq:circular} with $m\le1$. Then $k\ge3$ and the
vertical exponent $1/b$ is positive and differs from one by
Lemma~\ref{two:integer}. Suppose $0<b<1$. Since $x/y$ has order at
least one in $1/y$, $x$ is bounded at the real direction. It must
have poles elsewhere, so $m=1$. The two conjugate points are
simple poles, giving the degree-two projection for \eqref{eq:twosheet}.

Translate $x$ so that $P=p_0+axy$ with $a=b-1<0$, $p_0(0)\ne0$.
A pole of $y$ over finite $x$ must lie over $x=0$. Indeed,
if $\ord y=-d$, $\ord(x-x_*)=l>0$ and $x_*\ne0$, then
$P\,dy/dx$ has order $-2d-l$ while $Q$ has order at least $-2d$.
Thus $s,h$ in \eqref{eq:twosheet}
are Laurent polynomials, with $s=O(1)$ and $h\sim-x^2$ at infinity
by the two slopes.

If $U\equiv0$, set $z=y-s(x)$ on the half-plane containing
$\Gamma$. Equations \eqref{eq:twosheet} give
\[
             \dot x=axz,\qquad \dot z=bz^2+axh'/2-bh .
\]
Thus $(z^2-h)|x|^{-2b/a}$ is a first integral, regular on $\Gamma$
since $h$ has simple zeros at the two turns and $z\ne0$ elsewhere
on the oval. This contradicts isolation.

Assume $U\not\equiv0$. The first identity in \eqref{eq:twosheet}
forces each nonzero root of $h$ to be a root of $U$. If $s$ has
at most a simple pole at zero, $U$ is a polynomial of degree at
most two. The two projection endpoints $x_1,x_2$ then account
for all nonzero roots of $h$. Since they are simple and
$h\sim-x^2$ at infinity, $h=-(x-x_1)(x-x_2)$. Multiplying
$(y-s)^2=h$ by $x^2$ gives an equation of degree at most four,
contrary to $n\ge5$.

Write $s\sim c_0x^{-j}$ with $j\ge2$ and $h\sim d_0x^\nu$ at zero.
The coefficient of $x^{-j}$ in the first equation of
\eqref{eq:twosheet} gives $a\nu=4b+2aj$. If $\nu>-2j$, the second
equation at order $-2j$ gives $b+aj=0$. If $\nu<-2j$, at order
$\nu$ it gives $b-a\nu/2=0$. Either relation would force
$\nu=-2j$. Hence $\nu=-2j$ and $b=-aj=j/(j+1)$.

We count points over $x=0$ on the normalization. The vertical
separation exponent is $1+1/j$. For each group of $j$ sheets
over $1/y$, write $1/y=\tau^j$. The linear term of $x/y$ in $1/y$
vanishes since $x$ tends to zero. Thus $x/y$ has order $j+1$ in
$\tau$, and each group gives one simple zero of $x$.
At least one such group occurs. An exceptional sheet has a
simple pole of $y$ and must also contribute a simple zero of
$x$, since the fiber $x=0$ has degree two. Hence that fiber
consists of one group and an affine point, one group and the
exceptional point, or two groups, giving $k=j,j+1,2j$, respectively.

Put $v=1/x$ and $M=j+1$. The polynomials
\[
 \widehat U=v^2U(1/v),\qquad L=v^2h(1/v)
\]
have degrees $M$ and $2M$, respectively, with $L(0)=-1$.
Their combination $\widehat V=\widehat U^2-a^2 L$ equals $v^4V(1/v)$.
Let $H$ and $B=H(2M-vL'/L)$ be as in Lemma~\ref{lem:rolle}.
Since $xh'/h=2-vL'/L$, \eqref{eq:twosheet} gives
$H\mid\widehat U$ and hence $H\mid\widehat V$. It also gives
\begin{equation}\label{eq:reverse}
 \frac{\widehat V}{H}B=-\frac{2}{a}v^4N(1/v) .
\end{equation}
The right side is a polynomial of degree at most four.
Rolle's theorem applied to $L/v^{2M}$ gives a zero of $B$ between
the two projection endpoints in the $v$-coordinate.

Suppose first that $k=j$ or $j+1$. Of the two sheets over $x$,
only one has $y\sim Cx^{-j}$ at zero. The other is bounded or has
a simple pole with coefficient $-p_0(0)/(a+b)$ by $P\,dy/dx=Q$.
On this second sheet $P$ has a nonzero limit, so
$\deg\widehat V=j+3=M+2$.

To apply Lemma~\ref{lem:rolle}, note that the unique pole of order
$j$ is real, so $L$ has positive leading coefficient. Since $L(0)<0$,
the two simple endpoint roots enclosing a positive interval force
at least three distinct roots on that half-axis and one on the other.
Thus $M\ge4$ by $H\mid\widehat U$. Rolle's theorem between consecutive
roots on the first half-axis gives two distinct zeros of $B$ off
$H=0$. By \eqref{eq:reverse} these give two distinct equilibria,
since $N=a^2x^2Q(x,-p_0/(ax))$. If both were off the curve,
$K$ would vanish at both, contrary to Lemma~\ref{lem:pencil}.
At an equilibrium on the curve, one of the factors $P(x,y_\pm)$
vanishes, so $\widehat V/H=0$ there. Each multiple root of
$L$ also annuls $\widehat V/H$ since $H\mid\widehat U$ and
$\widehat V=\widehat U^2-a^2L$.

On the sheet with the pole of order $j$, polynomial division gives
\[
 y'+jy/x=\frac{q_1ax-bp_0}{a^2x^2}+
             \frac{N}{a^2x^2P}=O(x^{-2})+O(x^{j-3}).
\]
Hence $s$ has no intermediate powers between $x^{-j}$ and
$x^{-1}$. The only possible powers in $\widehat U$ are
$0,1,2,M$, so the coefficient of $v^{M-1}$ vanishes, contrary
to Lemma~\ref{lem:rolle}.

For $k=2j$ both sheets over $x$ give poles of $P$ of order $j-1$,
so $\deg\widehat V=2M$. Since $\deg H\le M$ and $\deg B\ge1$,
the left side of \eqref{eq:reverse} has degree at least $M+1$.
Thus $M=3$ and equality holds in both degree bounds. In particular
$j=2$, $n=6$, $\deg H=3$ and $\deg B=1$.
The two simple endpoint roots $r,s_0$ of $L$ leave a single
real root $t$ of multiplicity four. The coefficient of $v^2$
in $B$ gives $r+s_0+4t=0$. By a real scaling of the coordinates
and time preserving the quadratic part we can set $t=-1$.
Then $r+s_0=4$ and $p=rs_0\in(0,4)$, so
\[
 h=-\frac{(1+x)^4(1-4x+px^2)}{px^4},\qquad
 U=\mu(1+x)(1-4x+px^2)/x ,
\]
where the second formula follows from $H\mid\widehat U$.
Translate $y$ to remove the constant term of $s$. The first equation
of \eqref{eq:twosheet} gives
$s=\mu(6/x-3/x^2)$ and $q_1=\mu(px-p-2)$.
The coefficient of $x^{-2}$ in
\[
       q_0=Us'-q_1s-\tfrac23s^2-xh'/6-\tfrac23h
\]
is $(3p-36)\mu^2+(p-10)/(3p)<0$, whereas $q_0$ is a polynomial.

\subsection{Reduction to a quartic for the finite equilibria}
In \eqref{eq:circular} we are left with $m=0,1$ and $b>1$.
The same argument will also handle a repeated direction.
By Lemma~\ref{lem:sheets} a repeated direction carries at most
one sheet. Since $n\ge5$, it must be double, with a second,
simple direction carrying all remaining sheets. Take this simple
direction to be vertical. Its exponent must be less than one.
Otherwise $x$ would be bounded there, with at most one simple pole
elsewhere, whereas the oval requires $\deg x\ge2$.

In both situations the vertical exponent is in $(0,1)$.
Shearing $y$, translating and scaling as in \eqref{eq:base} gives
\begin{equation}\label{eq:quarticform}
 P=1+xy,\qquad Q=qx^2+dxy+fy^2+Ax+By+C,
\end{equation}
where $f>1$, $q>0$ and $d^2\le4q(f-1)$.
Indeed the coefficient of $xy$ in $P_2$ before scaling is nonzero
since the exponent is different from one. Afterwards the exponent
is $1-1/f$, and the other slopes solve $(f-1)s^2+ds+q=0$.
The absence of a base point at infinity gives $q\ne0$.
Let $j$ be the total intersection number outside the vertical
direction and $k=n-j$. For conjugate slopes $j\in\{0,2\}$,
and for a double slope $j\in\{0,1\}$. Thus
\[
 K_1=\tfrac{j}{2}dx+(k+jf)y,\qquad
 (\divergence\mathcal{X})_1=dx+(1+2f)y.
\]
For $j=1$ the linear factor $y-sx$ has homogeneous cofactor
$fy+dx/2$, which explains the half coefficient.

By Lemma~\ref{two:integer} at the vertical direction,
\[
                    j+k/f\ge2+2I .
\]
To locate the equilibria, eliminate $y$ using $P=0$. Put
$W=x^2Q(x,-1/x)=qx^4+Ax^3+(C-d)x^2-Bx+f$.
At a root of $W$ the determinant is $J=-W'/x$. By the vertical
chord argument, $x_O$ is the only root in the closed projection
of $\mathcal B$.

\subsubsection{Two nonreal roots}\label{sec:two-nonreal}
The two real roots are simple and have the same sign since their
product is positive. As $W'$ has opposite signs at these roots,
so does $J=-W'/x$. The exterior real equilibrium is therefore a
saddle. Yet only the vertical direction carries several sheets,
contrary to Lemma~\ref{two:multiple}.

\subsubsection{Four real roots counted with multiplicity}
By reflecting both coordinates and reversing time if necessary,
take $e=x_O>0$. We first use the nonreal spectrum at $O$ to
locate $e$ among the four roots. Denote the other roots by
$r_1,r_2,r_3$ and put $t_i=e/r_i$. By Vieta's formulas,
\[
 e(\divergence\mathcal{X})(O)=de^2+f\sum_i t_i-f-1,\qquad
 e^2J(O)=f\prod_i(1-t_i).
\]
Since $d^2\le4q(f-1)$ and $qe^4=f\prod_i t_i$, we also have
$|d|e^2\le2\sqrt{f(f-1)\prod_i t_i}$.
For $0<c<1$, Cauchy--Schwarz gives
\[
 R(c)=\sqrt f-\sqrt{1-c^2}-c\sqrt{f-1}\ge0 .
\]

If two roots are negative, $W'(e)<0$ gives
$(t_1,t_2,t_3)=(-a,-b,c^2)$ with $a,b>0$ and $0<c<1$.
Using $2\sqrt{ab}\le a+b$ and
$2\sqrt{(1+a)(1+b)}\le2+a+b$ gives
\[
 -e(\divergence\mathcal{X})(O)-2e\sqrt{J(O)}
 \ge\big(\sqrt{f(1-c^2)}-1\big)^2+(a+b)\sqrt f\,R(c).
\]

If all roots are positive and $e$ is third in increasing order,
$t_1,t_2>1$ and $t_3=c^2\in(0,1)$. Applying the same estimates
to $t_1,t_2$ and $t_1-1,t_2-1$ gives
\[
 e(\divergence\mathcal{X})(O)-2e\sqrt{J(O)}\ge
    (\sqrt f\,c-\sqrt{f-1})^2+(t_1+t_2-2)\sqrt f\,R(c)\ge0 .
\]
Both bounds contradict $|(\divergence\mathcal{X})(O)|<2\sqrt{J(O)}$.
Since $W'(e)<0$,
only $0<e<r_1\le r_2\le r_3$ remains.

Take $(L,\Lambda)=(K,\gamma)$ if $I=0$ and $(T,\Gamma)$ if $I=1$.
Then $L(O)=0$ and $\int_\Lambda L\,dt=0$. We use the first equality
to cancel the only zero of $W$ on the projection and show that the
integral has a strict sign.

On the projected interval in $(0,r_1)$ let $z=xy+1=\dot x$.
Write $\Delta_z=z_+-z_-$ for the difference between the positive
and negative velocities at a given interior $x$ on the chosen
orbit. Subtracting the equations for $dz/dx$ at $x\ne e$ gives
\[
             \frac1{z_+}-\frac1{z_-}
             =\frac{x\Delta_z'-(f+1)\Delta_z}{W}.
\]
Write $L=d_1x+l y+\mathrm{const}$. In its integral
we can replace $y$ by $-1/x$ since $y+1/x=\mathcal{X}\log x$.
Thus $L(x,-1/x)=(x-e)(d_1+l/(xe))$. For the cubic $W_3=W/(x-e)$,
put
\[
 G=xW_3'/W_3,\qquad \alpha_0=(f+1-G)/(f+2-G).
\]
Multiplying by $L(x,-1/x)$ cancels $x-e$ before integration,
so the integrand is regular at $e$. Integration by parts gives
\[
 \oint L\,dt=-\int
    \frac{\Delta_z(f+2-G)}{xW_3}\big(d_1x+l\alpha_0/e\big)\,dx
\]
over the projection in increasing order. The endpoint terms vanish
because $\Delta_z$ vanishes at both turns. The turns are quadratic,
so the inverse square root singularities of $\Delta_z'$ are
integrable. Since $-G\ge x/(r_2-x)>0$, we have
$\alpha_0>x/r_2\ge x/\sqrt{r_2r_3}$. Consequently
\[
 |d|ex\le2\sqrt{f(f-1)}\sqrt{e/r_1}\,x/\sqrt{r_2r_3}
                 <(2f-1)\alpha_0 .
\]
It remains to check the sign of $d_1x+l\alpha_0/e$. The
coefficient pairs $(d_1,l)$ are
\[
 \begin{array}{c|cc}
 j&K&T\\ \hline
 0&(0,k)&(d,1+2f-k)\\
 1&(d/2,k+f)&(d/2,1+f-k)\\
 2&(d,k+2f)&(0,1-k).
\end{array}
\]
For $I=1$ and $j=0,1$, the vertical contact bound gives
$k\ge f(4-j)$ and $l\le1-2f$. For $I=0,j=1$ it gives $k\ge f$.
Thus in every selected pair the term $l\alpha_0/e$ strictly
dominates $d_1x$ in absolute value. The integral has a strict
sign, contrary to \eqref{eq:means}. This excludes nonreal and
repeated directions.

\section{At least two positive residues}\label{sec:two}

The three directions are now real and simple, with nonzero residues
summing to one. We rule out three positive residues by projection.
For two positive residues we first force a nonreal pair of equilibria
and then use the distribution of sheets at infinity.

\begin{lemma}\label{lem:signs}
\resultbookmark{1}{Lemma \thetheorem. The index sum}
The sum of the indices of the real finite equilibria is
$1-\sum_{i=1}^3\operatorname{sign}\sigma_i$.
\end{lemma}

\begin{proof}
Identify the plane with $\C$. On a sufficiently large circle the
index is the winding number of $\mathcal{X}_2(v)$, $v=\exp(\mathrm i\theta)$.
Divide by $v$. The imaginary part of $\mathcal{X}_2(v)/v$ has six simple
zeros, two for each direction. In a slope chart $s$ write
$p=P_2(1,s)$, $h=Q_2(1,s)-sp$. Differentiating the angle of
$\mathcal{X}_2(v)$ relative to $v$ gives the crossing sign of
$h'/p=-1/\sigma_i$. Antipodal points give opposite quotients,
so each direction contributes $-\operatorname{sign}\sigma_i$
on the positive real ray. Restoring the factor $v$ adds one.
\end{proof}

\subsection{The real roots of the projection polynomial}

Suppose at least two residues are positive. Choose any two
corresponding directions as the vertical and horizontal axes and
use the coordinates of Lemma~\ref{lem:projection}. Then
\[
 (P_2,Q_2)=\big(x(x+By),y(Cx+y)\big).
\]
Put $\alpha=1-B$ and $\beta=1-C$. The two residues $1/\alpha$ and
$1/\beta$ are positive. Recall that $P=A(x)+b(x)y$, with $b'=B$.
For $Y=-A/b$, the polynomial $H=b^2Q(x,Y)$ has leading term
$\Delta x^4$, where $\Delta=1-BC$. Write $w=x_O$.
For a real root $r\ne w$ of $H$, the line $x=r$ misses
$\mathcal B$.

Following \cite[Proposition~4.5, pp.~20--21]{CLT}, we cancel a
factor of $H$ by choosing a test function $L$ that vanishes at
the corresponding equilibrium $E=(r,Y(r))$.

At a simple saddle take $L=K$ off the curve and $L=T$ at an
ordinary double point. If the saddle is smooth on the curve,
$K(E)$ and $T(E)$ are eigenvalues of opposite signs, so take
$L=L_\rho$ with $\rho=1+T(E)/K(E)<1$. At a multiple root use
the same choices off the curve and at ordinary double points.
At a smooth point take whichever of $K,T$ vanishes, since
$K(E)T(E)=\det\mathrm{D}\mathcal{X}(E)=0$. Lemma~\ref{lem:local} excludes other
curve singularities there. In every case $L(O)\ne0$ by
Lemma~\ref{lem:pencil}, since the line $L=0$ already contains $E$.

Take $\xi=L(x,Y)$ in Proposition~\ref{prop:compare}. In
\[
 \frac{\xi}{g}=-\frac{b(x)L(x,Y)}{U'(x)H(x)}
\]
the numerator is a polynomial of degree at most two, nonzero at
$w$. After cancellation of $x-r$, suppose that the two remaining
exterior roots $r_1,r_2$ are real. With
$\mathcal W=1/(U'|x-r_1|\,|x-r_2|)$, we have
\begin{equation}\label{two:weight}
 \frac{{\mathcal W}'}{{\mathcal W}}=\frac{1+B}{b(x)}-\frac1{x-r_1}-\frac1{x-r_2}.
\end{equation}
We absorb all constant factors and signs into the affine numerator
over $x-w$. By Proposition~\ref{prop:compare} it now suffices to
show that ${\mathcal W}'$ has a strict sign on the closed projection.

\begin{proposition}\label{two:real}
\resultbookmark{2}{Proposition \thetheorem. Positive residues and nonreal equilibria}
There cannot be three positive residues. If there are two positive
residues, the finite equilibria include a nonreal pair.
\end{proposition}

\begin{proof}
With three positive residues, each is less than one. Thus $B,C<0$
and $\Delta=\alpha\beta(1/\alpha+1/\beta-1)<0$.
Reverse both axes and time if necessary to have $b(w)>0$.
The zero $\theta$ of $b$ lies to the right of the disk.
Since $H'(w)=-b(w)\det\mathrm{D}\mathcal{X}(O)<0$, $H(\theta)=A(\theta)^2>0$
and $H(\pm\infty)=-\infty$, there is one simple root in each of
\[
 (-\infty,w),\qquad (w,\theta),\qquad (\theta,\infty).
\]
At the leftmost root $H'$ and $b$ are positive, so this is a saddle.
Cancel its factor. In~\eqref{two:weight}, $x<r_1<\theta<r_2$ on
the projection, and
\[
 \frac{{\mathcal W}'}{\mathcal W}>\frac{1+B}{b(x)}+\frac1{\theta-x}
           =\frac1{b(x)}>0.
\]
This gives the first assertion.

With exactly two positive residues, $\Delta>0$. Suppose all four
roots are real, counted with multiplicity. We can choose the
factor to cancel so as to retain a copy of any prescribed
exterior root in~\eqref{two:weight}. Indeed, if all roots are
simple, there are two saddles by Lemma~\ref{lem:signs}. If a
multiple root occurs, we cancel just one copy of it. The exterior
multiplicities are then $2+1$ or $3$ before cancellation, so
the prescribed root is still present.

If $w$ is the smallest root then $H'(w)<0$, hence $b>0$ on the
projection, and $r_1,r_2$ both lie to its right. For $B\ge-1$
equation~\eqref{two:weight} gives ${\mathcal W}'>0$. Otherwise
the zero $\theta$ of $b$ lies to the right and $H(\theta)>0$.
Retain a root in $(w,\theta)$ and use the preceding estimate.
This excludes $w$ as the smallest root. Reversing both axes and
time excludes $w$ as the largest. Interchanging the axes gives
the same exclusions for the second coordinate of $O$.

Orient the axes so that $P_y(O)>0>Q_x(O)$. The two quartics have
leading coefficient $\Delta>0$ and derivatives of opposite signs,
negative at $x_O$ and positive at $y_O$. With the extreme positions
excluded, $x_O$ ranks third and $y_O$ second, counting multiplicities.

For an equilibrium to the left of $O$, write its difference from $O$
as $v=(v_x,v_y)$ and put $s=v_y/v_x$. The form $\det(v,\mathrm{D}\mathcal{X}(O)v)$
has no nontrivial zero by the nonreal spectrum and is negative on
the vertical axis. Since $\mathrm{D}\mathcal{X}(O)v=-\mathcal{X}_2(v)$,
\[
 0<\det(v,\mathcal{X}_2(v))=v_x^3s(\alpha s-\beta).
\]
Since $v_x<0$, we have $0<s<\beta/\alpha$. Thus every
equilibrium to the left of $O$ also lies below it. Both
projections count each equilibrium with its local length by
Lemma~\ref{lem:projection}. The two roots to the left therefore
give two roots below $O$, contrary to the rank of $y_O$.
\end{proof}

\subsection{Directions carrying several sheets}

Suppose henceforth in this section that two residues are positive.
The equilibria are $O$, a nonreal pair by Proposition~\ref{two:real}
and a simple saddle $S$ by Lemma~\ref{lem:signs}. The direction
with negative residue carries at most one sheet. By
Lemma~\ref{two:multiple} each direction with positive residue
therefore carries at least two. As in that proof, \eqref{eq:disc} becomes
\begin{equation}\label{two:balance}
 \sum_i M_i(M_i-1)\alpha_i=n(n-3)+c_*,
\end{equation}
where $c_*=3$ if $S$ is a smooth point of the curve and $c_*=2$
otherwise. Here $M_i$ is the intersection multiplicity with the line
at infinity and $\alpha_i=1/\sigma_i$. When $M_i\ge2$,
$\alpha_i>0$ and its reduced denominator divides $M_i$ or $M_i-1$.

\subsection{Coordinates and an identity at the smooth equilibria}

Let $M,N\ge2$ be the intersection multiplicities in the vertical
and horizontal directions, respectively, and write $h\in\{0,1\}$
for the remaining multiplicity. Thus $n=M+N+h$.
By Lemma~\ref{two:integer}, $BC\ne0$. Translating $x,y$ gives
\begin{equation}\label{two:form}
 P=x(x+By+u)+p,\qquad Q=y(Cx+y+z)+q .
\end{equation}
We have $pq\ne0$, and the axes miss the closed disk. After
rescaling $F$ by a constant we have $F_n=x^M y^N(\alpha y-\beta x)^h$.
The corresponding gradients are
\begin{equation}\label{two:grad}
 \nabla K=(M+NC+h,MB+N+h),\qquad
 \nabla(\divergence\mathcal{X})=(2+C,2+B).
\end{equation}
By Lemma~\ref{two:integer},
\begin{equation}\label{two:contact}
 N\min(\beta,2)\le n,\qquad
 \text{and, if }\beta>1,\quad M+h\ge 2+2I .
\end{equation}
The same bounds hold after interchanging the axes.

The two quartics for the coordinates in~\eqref{two:form} have
leading coefficient $\Delta>0$ and constant terms $p^2,q^2$.
Since the nonreal roots form a conjugate pair, $x_O,x_S$ have
the same sign, as do $y_O,y_S$. In each pair the larger root
has positive derivative and the smaller one negative derivative.
The signs of the derivatives at $x_O,y_O$ are those of
$-Bx_O,-Cy_O$, respectively. The lines $x=x_S$ and $y=y_S$
miss the closed disk by Lemma~\ref{lem:projection}.

When $I=0$ and the three exterior equilibria are smooth on the
curve, interpolation avoids a separate analysis of low degrees.
Let $L_{ij}$ denote the entries of $\mathrm{D}\mathcal{X}(O)$.

\begin{lemma}\label{two:interpolation}
\resultbookmark{2}{Lemma \thetheorem. Interpolation at the equilibria}
If $I=0$ and $S$ is a smooth point of the curve, then
\begin{equation}\label{two:spectrum}
 \begin{aligned}
 (K_x-1)((K_x-C)L_{11}+L_{22})+(K_y-2)(K_y-B)L_{21}&=0,\\
 (K_y-1)(L_{11}+(K_y-B)L_{22})+(K_x-2)(K_x-C)L_{12}&=0 .
 \end{aligned}
\end{equation}
\end{lemma}

\begin{proof}
Temporarily put the origin at $O$, so $K=K_x x+K_y y$.
At the other three equilibria $K$ is an eigenvalue. Thus
\[
 K^2-K(\divergence\mathcal{X})+\det\mathrm{D}\mathcal{X}-
 \det\begin{pmatrix}L_{11}+x+By&L_{12}\\ L_{21}&L_{22}+Cx+y\end{pmatrix}
\]
vanishes at all four equilibria. At $O$ the determinants agree,
and at each other equilibrium the displayed matrix annihilates
$(x,y)^{\mathsf T}$. No three equilibria are collinear, since
restriction to their line would force $P,Q$ to share a factor.
The four points impose independent conditions on quadratics,
since a product of two lines can separate any one point from the
others. Thus $P,Q$ span the two-dimensional space of quadratics
vanishing at all four points. Comparing first the
pure quadratic and then the linear coefficients gives
\eqref{two:spectrum}.
\end{proof}

We now divide the proof according to the separation exponents.
We cannot have $\alpha,\beta<1$. Even for $h=0$, the right side
of~\eqref{two:balance} exceeds $M(M-1)+N(N-1)$ by at least
$2(M-1)(N-1)$. Since neither exponent equals one, there are two
remaining cases up to interchange of the axes.

\subsection{Both separation exponents exceed one}

Here $B,C<0$, so $BCx_Oy_O<0$ allows the choice $x_O>0>y_O$
after a simultaneous reversal of axes and time. The root order
above gives
\[
 0<x_S<x_O,\qquad y_O<y_S<0 .
\]
The entire disk lies in $x>x_S,\ y<y_S$. Subtracting the
values of $P/x$ and $Q/y$ at $O$ and $S$ gives
\[
 1-\frac{p}{x_Ox_S}=-B\frac{y_O-y_S}{x_O-x_S}<0,\qquad
 1-\frac{q}{y_Oy_S}=-C\frac{x_O-x_S}{y_O-y_S}<0.
\]
In particular $p,q>0$.

We use the first few terms of the Laurent expansion to constrain
$p,q$ and the separation exponents. Following
\cite[\S6.1.1, p.~37]{CLT}, write $G=F/(x^M y^N)$, choosing the
constant factor so that the leading term is $1$ for $h=0$ and
$y-kx$ for $h=1$, where $k=\beta/\alpha$. With
$\lambda=K(0,0)-Mu-Nz$, the equation for $G$ is
\begin{equation}\label{two:laurent}
 \big(\mathcal{X}-h(x+y)\big)G=(\lambda-Mp/x-Nq/y)G .
\end{equation}
Write $G_j$ for the term of degree $h-j$ and put $G_{-1}=0$.
With $\mathcal{X}_1=ux\partial_x+zy\partial_y$, comparison of terms of degree
$h-j+1$ for $j\ge1$ gives
\[
 \big(\mathcal{X}_2-h(x+y)\big)G_j
 =(\lambda-\mathcal{X}_1)G_{j-1}
 -\left(p\partial_x+q\partial_y+\frac{Mp}{x}+\frac{Nq}{y}\right)G_{j-2}.
\]
Suppose that $G_j$ has a pole of order $i>0$ along $x=0$.
Its term in $x^{-i}y^{h-j+i}$ contributes to $x^{-i}y^{h-j+i+1}$
with multiplier $i\alpha-j$. The only other possible contributor
on the left would have a pole of order $i+1$, excluded by the
choice of $i$. For a pole of order $i>0$ along $y=0$,
the analogous multiplier is $i\beta-j$. Thus a pole of higher
order than any on the right requires the corresponding multiplier
to vanish.

\subsubsection{The third direction is unoccupied}

Suppose $h=0$. At the first step of the
recurrence for \eqref{two:laurent} neither multiplier can vanish.
Thus $G_1$ has no poles and its degree gives $G_1=0$, so $\lambda=0$.
At the second step only simple poles are possible, so
$G_2=c/(xy)$ and
\begin{equation}\label{two:pq}
 Mp=(2-\alpha)c,\qquad Nq=(2-\beta)c .
\end{equation}
Since $p,q>0$, the factors $2-\alpha$ and $2-\beta$ have the
same sign. As $1/\alpha+1/\beta>1$, both exponents must lie
strictly between one and two. Unless one of them is $3/2$, the
equation $\mathcal{X}_2G_3=(u+z)c/(xy)$ allows at most simple poles in
both variables. Degree $-3$ then forces $G_3=0$, hence $u+z=0$.

Suppose $u+z=0$. Adapting the auxiliary hyperbola of
\cite[Lemma~5.1, pp.~31--32]{CLT}, set $\mathcal{H}=xy+c/N$. By \eqref{two:pq},
\[
 \mathcal{X}\mathcal{H}=((1+C)x+(1+B)y)\mathcal{H}-(M-N)py/N .
\]
The hyperbola $\mathcal{H}=0$ misses every periodic orbit in our quadrant.
For $M=N$ it is invariant and contains no closed orbit. Otherwise
all crossings would be transverse and in the same direction.
Thus $x\mathcal{H}\ne0$ on $\gamma$ and $\Gamma$ since $x>0>y$ on
$\mathcal B$.
Using $\lambda=0$ we obtain, wherever $x\mathcal{H}\ne0$,
\[
 K-\mathcal{X}\log|x^{M-N}\mathcal{H}^N|
 =-(M-N)p\left(\frac1x-\frac y{\mathcal{H}}\right)
 =-\frac{c(M-N)p}{N x \mathcal{H}}.
\]
For $M=N$ this makes $F/\mathcal{H}^N$ a regular first integral near
$\Gamma$, contrary to isolation. For $M\ne N$ the right side has
a strict sign on $\gamma$, whereas the left side integrates to
zero by \eqref{eq:means}.

Thus at least one exponent equals $3/2$. Interchanging the axes
and restoring the orientation if necessary, take $\alpha=3/2$,
$\beta=1+d$, $0<d<1$. By~\eqref{two:contact}, $dN\le M\le2N$,
and~\eqref{two:balance} reads
\begin{equation}\label{two:small}
 2MN-\tfrac12 M(M-1)-dN(N-1)-2M-2N=-c_* .
\end{equation}
We adapt the bounds in \cite[\S6.2, p.~39]{CLT} to include
small multiplicities. If $N\ge M$, using $dN\le M$ gives
\[
 -c_*\ge (M-2)N-M(M+1)/2\ge M(M-5)/2 .
\]
If $N\le M\le2N$, replacing $d$ by one strictly decreases
the left side of \eqref{two:small}.
The resulting concave quadratic in $M$ has endpoint values
$N(N-5)/2$ and $N(N-4)$. Hence $\min(M,N)\le3$ in both cases,
since equality in the first bound at $M=N=4$ would require $d=1$.
Thus $I=0$ by \eqref{two:contact}. We distinguish the two
possible values of $c_*$.

If $c_*=2$, the saddle cannot lie off the curve. Otherwise
$K(O)=K(S)=0$, contrary to Lemma~\ref{lem:pencil}. Thus $S$
is an ordinary double point with $T(S)=0$. But
\eqref{two:grad} and \eqref{two:small} give
\[
 NT_x+MT_y=2,\qquad T_y=(M-2N+3)/2.
\]
The two derivatives cannot both be positive. Indeed,
$T_y\ge1/2$ would then force $M\le3$. For $M=2$ we have $N\ge3$
and $T_y<0$, while for $M=3$ a positive $T_y$ is at least one,
contrary to $NT_x+MT_y=2$. Thus one derivative is positive and
the other nonpositive. Since $x>x_S$ and $y<y_S$ on the disk,
$T$ has a strict sign there, contradicting \eqref{eq:means}.

For $c_*=3$ the first bound forces $M=2$ when $N\ge M$,
since equality at $M=N=3$ would require $d=1$. When $N\le M$
the second bound forces $N=2$, and \eqref{two:small} gives
$M=4$, $d=1/2$. Interchanging the axes and restoring the
orientation in this last case, we are left with $M=2$, $d=2/N$,
$N\ge3$.

Here $S$ is smooth on the curve, so we can use
\eqref{two:spectrum}. By a common positive scaling of the
coordinates with the corresponding time scaling, take $O=(1,-R)$.
Then $0=K(O)=-Mp+Nq/R$, so~\eqref{two:pq} gives $R=2-2d$. Now
\[
 \nabla K=(0,N-1),\qquad
 \mathrm{D}\mathcal{X}(O)=\begin{pmatrix}1-p&-1/2\\dR&-R+dp\end{pmatrix}.
\]
The first equation of~\eqref{two:spectrum} gives
$R-d+(N-3)(N-1/2)dR=0$. Its left side is positive for $N\ge4$.
For $N=3$ the second equation gives $2p/3=0$, again impossible.

\subsubsection{One sheet in the third direction}

Suppose $h=1$. After interchanging the axes and restoring the
orientation if necessary, take $\alpha\le\beta$. By~\eqref{two:balance},
\[
 (M-1)(n-M\alpha)+(N-1)(n-N\beta)=-c_* .
\]
If $\beta\le2$, both terms on the left would be nonnegative
by~\eqref{two:contact}. Thus $\beta>2$, and $\alpha<2$ since
$1/\alpha+1/\beta>1$. We adapt the third-direction calculation
of \cite[\S6.1.2, pp.~37--38]{CLT} to obtain a bound incompatible
with the nonreal spectrum at $O$. Put
\[
 \ell_*=y-kx+\frac{k(z-u)}{1+k},\qquad \kappa=\frac{z+ku}{1+k}.
\]
Then $\mathcal{X}\ell_*=(x+y+\kappa)\ell_*+r$, with $r$ a nonzero constant
by the exclusion of invariant lines. In coordinates $(x,\ell_*)$
the product of the off-diagonal entries at $O$ is
$B(1+k)x_O\ell_*(O)<0$, so $\ell_*(O)>0$.
Since $x_O>0>y_O$, the constant term of $\ell_*$ is positive.
A common scaling of the coordinates with the corresponding
rescaling of time makes this term one. Then $r=q-kp-\kappa$.

The pole bounds for the recurrence following \eqref{two:laurent}
show that $G_1$ is constant. Comparing coefficients of $x,y$
gives $G_1=1$, $\lambda=\kappa$. Again $G_2$ has at most simple
poles. Write $G_2=A_1/x-kE_1/y$. Comparing the coefficients of
$y/x$ and $x/y$ gives
\[
 (2-\alpha)A_1=Mp,\qquad (2-\beta)E_1=Nq .
\]
Put $\delta=1+k-\beta>0$ and $V=2\delta+\beta$. Comparing constant
terms now gives
\[
 r=2A_1-2kE_1+kMp-Nq=V(A_1-E_1).
\]
In particular, $A_1>0>E_1$, so $r>0$.

To compare these identities with the linearization at $O$, put
$\tilde p=p/x_O$ and $\tilde q=q/|y_O|$, both positive.
The equilibrium equations give
\[
 \tilde p=\frac{\ell_*(O)+\delta |y_O|}{k}-\kappa,\qquad
 \tilde q=\ell_*(O)+\delta x_O+\kappa .
\]
Equating the two expressions for $r$ gives
\begin{equation}\label{two:thirdbound}
 \left(\frac{VM}{2-\alpha}+k\right)x_O+
 \left(\frac{VN}{\beta-2}-1\right)\frac{\tilde q}{\tilde p}|y_O|
 =-\frac{\kappa}{\tilde p}<1 .
\end{equation}
The coefficients on the left are positive, so $\kappa<0$.
To bound the coefficient of $|y_O|$ from below, we first estimate
$\tilde q/\tilde p$. If $I=0$, evaluating $K$ and $\mathcal{X}\ell_*$
at $O$ gives $M\tilde p-N\tilde q=-r/\ell_*(O)$.
If $I=1$, using $T(O)=0$ gives
$(M-1)\tilde p-(N-1)\tilde q=\kappa$.
Hence $\tilde q/\tilde p>M/N$ if $I=0$, and
$\tilde q/\tilde p>(M-1)/(N-1)$ if $I=1$.

The denominator condition gives $\alpha-1\ge1/M$. Since
$(\alpha-1)(\beta-1)<1$, we obtain $\beta-2<M-1$, hence
$V/(\beta-2)>1+2/(M-1)$.
The coefficient of $|y_O|$ in~\eqref{two:thirdbound} therefore
exceeds $M(1-1/N)+2M/(M-1)$ for $I=0$, and
$M-1+2N/(N-1)$ for $I=1$, both greater than three.
The coefficient of $x_O$ exceeds $\beta+2$.
Multiplying~\eqref{two:thirdbound} by $\alpha>1$ gives
\[
 (\beta+2)x_O+(\alpha+2)|y_O|<\alpha .
\]
Yet the nonreal spectrum at $O$ implies
\[
 \big|x_O+|y_O|-\tilde p-\tilde q\big|
 <2\sqrt{BC x_O|y_O|}<x_O+|y_O| .
\]
Substituting $\tilde p+\tilde q=1+1/k-\beta x_O-\alpha|y_O|$ gives
$(\beta+2)x_O+(\alpha+2)|y_O|>1+1/k>\alpha$, a contradiction.

\subsection{Separation exponents on opposite sides of one}

Interchange the axes if necessary so that $0<\alpha<1<\beta$.
Write $d=\beta-1=-C$, so $0<B=1-\alpha<1$. In this case
\eqref{two:balance} becomes
\begin{equation}\label{two:straddle}
 N(N-1)d=BM(M-1)+2(M-1)(N-1)+c_*-2+2h(M+N-1).
\end{equation}
Write the gradients as
\[
 \nabla K=(-a,b),\qquad \nabla T=(g,-e).
\]
By \eqref{two:grad} we have $a=Nd-M-h$ and $b=MB+N+h$, whence
$g=a+2-d$ and $e=b-2-B$. We show that all four quantities are
positive. Indeed $MB\ge1$ by the denominator
condition, so
$e=(M-1)B+N+h-2>0$. Moreover
\begin{equation}\label{two:ab}
 \begin{aligned}
 a&=M-2+h+\frac{BM(M-1)+c_*-2+2hM}{N-1},\\
 g&=M+h+\frac{(MB-2)(M-1)+c_*-2+2h(M-1)}N
       \ge M-\frac{M-1}{N}>1 .
 \end{aligned}
\end{equation}
Since $N\beta=n+a>n$, formula~\eqref{two:contact} gives
$\beta>2$ and $N\le M+h$.

Now $BC<0$, so we can take $x_O,y_O>0$. The signs of the quartic derivatives
at $O$ give $0<x_O<x_S,\ 0<y_S<y_O$. Throughout the closed
disk we have $x<x_S,\ y>y_S$. The gradient signs therefore give
$K>K(S),\ T<T(S)$. Averaging the first inequality on $\gamma$
and the second on $\Gamma$ yields
\begin{equation}\label{two:saddlesign}
 K(S)<0<T(S).
\end{equation}
If $S$ lay off the curve we would have $K(S)=0$, and at an
ordinary double point we would have $T(S)=0$. Thus $S$ is smooth
on the curve, with eigenvalues $K(S),T(S)$, and $c_*=3$.

As in \cite[\S6.2, pp.~40--41]{CLT}, we distinguish the two
signs of $p$. For $p<0$ we use the line through the conjugate
pair. For $p>0$ we use the logarithmic derivatives $P/x$ and
$Q/y$ to bound a diagonal entry of the linearization at $O$.

\subsubsection{Negative \texorpdfstring{$p$}{p}}

We use the chord identity of \cite[\S5.1, (5.4)--(5.5), p.~23]{CLT}.
Denote the coordinates of \eqref{two:form} by $\tilde x,\tilde y$,
set $l=-p/x_S>0$ and take
\[
 x=\tilde x/x_S,\qquad y=(\tilde x+B\tilde y+u)/l .
\]
Multiply the field by $1/l$, retaining the notation $\mathcal{X},K,T$
in the new coordinates and time. The system becomes
\[
 \dot x=xy-1,\qquad
 \dot y=c y^2+\beta_0 xy+R(x)+\lambda y .
\]
Here $c=1/B$, $\beta_0=(x_S/l)(1-d-2/B)<0$ and
$\deg R\le2$. We have $S=(1,1)$ and $O=(1/w,w)$, $w>1$.
Let $U=K$ if $I=0$ and $U=T$ if $I=1$. Then $U(O)=0$.
Since $K_y=M+(N+h)c>1+2c=\partial_y(\divergence\mathcal{X})$, the signs in
\eqref{two:saddlesign} give $U(S)/U_y<0$ in either case.
Restricting $U$ to the hyperbola $xy=1$ therefore gives
\[
 U(1/y,y)=U_y(y-w)(y-m)/y
\]
with $m<1$. Write $\langle\cdot\rangle$ for the time average on $\gamma$
if $I=0$ and on $\Gamma$ otherwise. Averaging $U$ and
$\mathcal{X}\log x=y-1/x$ gives
$\langle y\rangle-w=-wm(\langle x\rangle-1/w)$.
Strict convexity of $1/x$ then gives
\[
 (w\langle x\rangle-1)(1-m\langle x\rangle)
 =\langle x\rangle\langle 1/x\rangle-1>0 .
\]
Since $0<x<1$ on $\mathcal B$ and $m<1$, this gives
$\langle x\rangle>1/w$.

Let $r,s$ be the ordinates of the nonreal equilibria.
Their joining line is $\ell=0$, where $\ell=y+rsx-r-s$.
The second component $Q$ in the new coordinates satisfies
$y^2Q(1/y,y)=c(y-w)(y-1)(y-r)(y-s)$.
Comparing coefficients yields
\[
 \mathcal{X}\ell=c[y-w+w(x-1/w)]\ell+C_\ell\dot x,
\]
where $C_\ell=\beta_0-(c-1)rs-cw<0$.
Indeed the quartic determines $Q$ modulo a multiple of $xy-1$,
and the $xy$ coefficient fixes this multiple.
On $\ell=0$, $\dot x=-(rx-1)(sx-1)<0$, so $\mathcal{X}\ell>0$
and the line misses the closed disk. The chosen orbit is
clockwise, since at its rightmost point $\ddot x=x\dot y<0$.
Let $\tau$ be its period and $\Omega$ its enclosed disk.
With this orientation, Green's formula gives
$\oint dx/\ell=-\iint_\Omega\ell^{-2}\,dx\,dy$.
Integrating $\mathcal{X}\log|\ell|$ therefore gives
\[
 c\tau w(1-m)(\langle x\rangle-1/w)=
 C_\ell\iint_\Omega \ell^{-2}\,dx\,dy .
\]
The left side is positive, whereas the right side is negative.

\subsubsection{Positive \texorpdfstring{$p$}{p}}

We compare the bound at $O$ with the eigenvalues at $S$ for $I=1$
and with \eqref{two:spectrum} for $I=0$. Return to
\eqref{two:form} and scale the coordinates and time so that
\[
 O=(1,\theta),\qquad S=(1+\eta,\theta-t\eta),
\]
where $\eta>0$ and $\theta>t\eta>0$.
Dividing $P$ by $x$ and $Q$ by $y$ and subtracting the values
at the two equilibria gives
\[
 p=(1+\eta)(1-Bt),\qquad q=\theta(\theta-t\eta)(1+d/t)>0 .
\]
The diagonal entries of $\mathrm{D}\mathcal{X}(O)$ are
$L_{11}=1-p$ and $L_{22}=\theta-q/\theta$.
Choose the sign of $U$ so that $U_y>0$. Take $U=K$ for $I=0$
and $U=-T$ for $I=1$, writing $\nabla U=(-a',b')$ with
$(a',b')=(a,b)$ or $(g,e)$, respectively. We average on $\gamma$
in the first case and on $\Gamma$ in the second, so
$\langle U\rangle=0$. We claim that
\begin{equation}\label{two:negativeentry}
 L_{11}<-a'B/b' .
\end{equation}

First we verify that $b'd-a'>0$. For $I=0$ this follows from
$bd-a=M(1+Bd)+h(1+d)$. For $I=1$ we have
\[
 ed-g=(M-1)(1+Bd)+(h-1)(1+d).
\]
Only $h=0,\ (M-1)B<1$ needs attention. In that case $M\ge4$
by~\eqref{two:contact}, and~\eqref{two:straddle} gives
\[
 d<\frac{M+1}{N(N-1)}+\frac{2(M-1)}N<2M.
\]
Since $B\ge1/M$, it follows that $ed-g\ge M-2-d/M>0$.

To prove the claim, put $R_1=P/x,\ R_2=Q/y$. Write
$\mathrm{d}U=s_1\,\mathrm{d}R_1+s_2\,\mathrm{d}R_2$ at $O$.
The derivative matrix of
$(R_1,R_2)$ has rows $(L_{11},B)$, $(-d,L_{22}/\theta)$ and determinant
$\det\mathrm{D}\mathcal{X}(O)/\theta>0$. By Cramer's rule, $s_1>0$ since
its numerator is $b'd-a'L_{22}/\theta>b'd-a'$.
All three functions vanish at $O$ and have zero average on the
chosen orbit, as $R_1=\mathcal{X}\log x,\ R_2=\mathcal{X}\log y$.
The constant and linear terms of $s_1R_1+s_2R_2-U$ vanish at
$O$. Averaging the remaining terms gives the exact identity
\[
 s_1p\left\langle\frac{(x-1)^2}x\right\rangle
 +\frac{s_2q}{\theta^2}
       \left\langle\frac{(y-\theta)^2}y\right\rangle=0 .
\]
Both averages are strictly positive. Since $p,q,s_1>0$, we have
$s_2<0$, so its numerator $a'B+b'L_{11}$ is negative. This proves
\eqref{two:negativeentry}.

If $I=1$, then $-L_{11}=\eta-Bt(1+\eta)>gB/e$, hence
$\eta e>gB>B$. At $S$ the diagonal entries of the linearization
are $\eta+Bt>0$ and $-t\eta-\theta d/t<0$. The product of its
off-diagonal entries is negative, so both real eigenvalues lie
strictly between the diagonal entries. Yet the positive
eigenvalue $T(S)=\eta(g+et)>\eta+Bt$ exceeds the larger entry.

Finally suppose $I=0$. We have $M+h\ge3$, since $N\le M+h$
and $n\ge5$. Using $MB\ge1$ and $c_*=3$ in~\eqref{two:ab}
gives
\[
 a\ge M-2+h+\frac{M(1+2h)}{N-1}>2,\qquad
 a-d=g-2\ge M-2+h-\frac{M-2}{N}>0 .
\]
Apply~\eqref{two:spectrum} with $\nabla K=(-a,b)$,
$L_{12}=B$ and $L_{21}=-d\theta$. The two relations give
\[
 \begin{aligned}
 L_{22}&=(a-d)L_{11}-\frac{(b-2)(b-B)d\theta}{a+1}<(a-d)L_{11},\\
 L_{11}+(b-B)L_{22}&=-\frac{(a+2)(a-d)B}{b-1}.
 \end{aligned}
\]
In view of~\eqref{two:negativeentry},
\[
 \frac{(a+2)(a-d)B}{b-1}>
 (1+(b-B)(a-d))\,\frac{aB}b .
\]
Dropping the constant term in the parentheses and dividing by
$a(a-d)B/(b-1)$ yields $1+2/a>(1-1/b)(b-B)$.
If $N=2$, then $a\ge4,\ b\ge3,\ b-B\ge5/2$, giving
$3/2\ge 1+2/a>5/3$. If $N\ge3$, then $b\ge4,\ b-B>3$,
so the right side exceeds $9/4$ while the left side is less
than two. These contradictions exclude the last case with two
positive residues.

\section{One positive residue}\label{sec:one}

The residues have signs $+,-,-$ and sum to one. A direction with
negative residue contributes at most one intersection at infinity.
If it contributes one, we call it a \emph{transverse direction}.
Let $j$ count these directions, $M=n-j$ the intersection number
at the direction of positive residue and $\alpha\in(0,1)$ the reciprocal of
that residue. We adapt the projection and chord arguments
of \cite[\S5, pp.~21--36]{CLT}. In both cases our intersection
counts require only the oval $\Gamma$ on $F=0$. The mean identities
may still involve two different orbits in Case~A.

The table organizes the proof by $j$ and the number of real
equilibria, counted with multiplicity. We treat $j=0,2$ first
because in the coordinates below $K$ depends only on $y$ for
$j=0$ and $T$ depends only on $y$ for $j=2$. For $j=1$ we use
Lemma~\ref{one:layers} in both root configurations.
\begin{center}
\begin{tabular}{@{}ccc@{}}
\toprule
$j$ & Four real equilibria & One nonreal pair\\
\midrule
$0$ & \S\ref{one:none} & \S\ref{one:none}\\
$2$ & \S\ref{one:both} & \S\ref{one:both}\\
$1$ & \S\ref{one:single} & \S\ref{sec:last}\\
\bottomrule
\end{tabular}
\end{center}

\subsection{Coordinates and intersection bounds}

Take the direction of positive residue to be vertical. Thus $x$
divides $P_2$ and $Q_{yy}\ne0$ since there is no base point.
We have $\alpha=1-2P_{xy}/Q_{yy}$, so $P_{xy}\ne0$. Translating
$x$ and adding an affine function of $x$ to $y$ reduces $P$ to
$P_{xy}xy+C$, where $C\ne0$ since there is no real invariant line.
Taking $(-x/C,P_{xy}y)$ as coordinates gives
\begin{equation}\label{one:form}
 P=xy-1,\qquad
 Q=cy^2+(\beta x+d_1)y+hx^2+j_1x+l_1,
\end{equation}
where $c=1/(1-\alpha)>1$.
We can arrange that $O=(1,1)$. Indeed, if $O$ has ordinate $w$,
the change $(x,y)\mapsto(wx,y/w)$ and multiplication of time by
$w$ preserve \eqref{one:form}. The disk $\mathcal B$ lies in $x>0$,
as $P=-1$ on $x=0$. The two remaining slopes $s_1,s_2$ solve
$(c-1)s^2+\beta s+h=0$. The residue at $s_1$ is
$-s_1/[(c-1)(s_1-s_2)]$, and similarly for $s_2$. Thus the slopes
have opposite signs and $h<0$.

Throughout Sections~\ref{sec:one} and~\ref{sec:last}, $t=1/x$
denotes a spatial coordinate. A dot still denotes differentiation
along the field. Parametrize $P=0$ by $(1/t,t)$ and put
\begin{equation}\label{one:quartic}
 W(t)=t^2Q(1/t,t)=ct^4+d_1t^3+(\beta+l_1)t^2+j_1t+h.
\end{equation}
A root $r$ of $W$ corresponds to the equilibrium $(1/r,r)$.
The determinant $J(r)$ of its linearization equals $W'(r)/r$,
and the multiplicity of the root is the local intersection number
of $P,Q$. In particular $W'(1)>0$.

Let $\mathcal I$ be the range of $t$ on $\mathcal B$. For each
$t\in\mathcal I$, $(1/t,t)$ lies in $\mathcal B$. Indeed, $P$
has opposite signs at the ends of each interior vertical chord
by Lemma~\ref{lem:convex} and vanishes at either vertical tangency.
Thus $1$ is the only root of $W$ in $\mathcal I$.

We write $K(t),T(t),L_\rho(t)$ for the values of $K,T,L_\rho$
at $(1/t,t)$. On the hyperbola we have
\[
 K(t)=At+K_x/t+K(0,0),\qquad
 (\divergence\mathcal{X})(1/t,t)=(1+2c)t+\beta/t+d_1,
\]
where $A=K_y=M+jc$ by the top degree equation. Each factor $y-s_1x$
of $F_n$ contributes $cy-(c-1)s_2x$ to $K_1$, and similarly with the
slopes interchanged. Thus $K_x=0$ for $j=0$ and $T_x=0$ for $j=2$.
For $j=1$, $K_x$ and $T_x$ have opposite signs.

To put the field in the form \eqref{eq:lienard}, set
\[
 U=t^c-1,\qquad V=-ct^c(y-t).
\]
The inverse change of coordinates is analytic near the disk,
since $t=(1+U)^{1/c}>0$, $x=1/t$ and $y=t-V/(ct^c)$.
Direct differentiation gives
\[
 \dot U=V,\qquad \dot V=(\divergence\mathcal{X})(1/t,t)V-g(t),
\]
where $g(t)=ct^{c-2}W(t)$ and the divergence is taken in the
$(x,y)$ coordinates. For $\Psi=x^{-A}F$ we similarly obtain
$\mathcal{X}\Psi=K(t)\Psi$. Since $U$ increases with $t$ and
$1$ is the only root of $W$ in $\mathcal I$, we have $Ug>0$
for $U\ne0$ and $dg/dU=W'(1)$ at $U=0$.

Write $\langle\cdot\rangle$ for the time average on a periodic
orbit in the disk. Since $y-t=\mathcal{X}\log|x|$, we have
$\langle y\rangle=\langle t\rangle$. Thus every affine function
and its restriction have the same time average. In particular,
\eqref{eq:means} gives
\begin{equation}\label{one:mean}
 \langle K(t)\rangle_\gamma=0,\qquad
 \langle T(t)\rangle_\Gamma=0 .
\end{equation}
The characteristic exponent per unit time is the mean of
$(\divergence\mathcal{X})(1/t,t)$. Since $V=\dot U$ and $t$ depends only
on $U$, the first term in $\dot V$ is a total derivative.
Averaging this equation therefore gives $\langle g\rangle=0$.
Strict convexity of $1/t$ gives $\langle t\rangle\langle 1/t\rangle>1$.

To compute the projection degree $m_x$, we count poles of $x$
on the normalization. Write $\alpha=i/e$ in lowest terms and put
$q=1/\alpha=c/(c-1)$. Over the vertical point
at infinity there are $k$ points at which the local coordinates
$(x/y,1/y)$ have orders $i,e$, respectively, and possibly one
unramified sheet, indicated by $\eta\in\{0,1\}$. Indeed, the
first nonzero separation coefficients form cycles of length $e$
and the preceding common terms have integral exponents. Thus
$x$ has a pole of order $e-i$ at each of the $k$ points and is
bounded on the exceptional sheet. Each transverse direction
contributes one simple pole. Hence $M=ke+\eta$. With $L=k(e-i)$,
we obtain
\begin{equation}\label{one:degree}
 M/c=L+\eta/c,\qquad m_x=L+j\ge 2+2I .
\end{equation}
Recall that $I=1$ if $F(O)=0$ and $I=0$ otherwise.
The fiber over $x=1$ contains
the two points of $\Gamma$ with this abscissa and, for $I=1$,
the two points over $O$.
At a real singularity $E$ of the affine curve outside the disk,
let $\tau$ be the multiplicity. The vertical line through $E$
and the line $OE$ give, respectively,
\begin{equation}\label{one:exterior}
 m_x\ge\tau,\qquad n\ge\tau+2+2I .
\end{equation}
For $j>0$ a transverse direction gives a real point on the
normalization outside the lift of $\Gamma$. Hence the genus is
at least one by Proposition~\ref{prop:count}. There are
$k+\eta+j$ points over infinity, so \eqref{eq:timecount} gives
\begin{equation}\label{one:time}
 k(e-1)=n-(k+\eta+j)\ge3+I.
\end{equation}
Indeed, $\ell=\dim_\C\C[x,y]/(P,Q,F)\ge3$, and an ordinary double
point at $O$ contributes one to the branch sum.

\subsection{Degree reduction and projections of degree two}

\begin{lemma}\label{one:descent}
\resultbookmark{2}{Lemma \thetheorem. Degree reduction}
If $j=0$, then $K=n(y-H)$ with $H=\langle t\rangle_\gamma$,
$i=1$ and $e\ge3$. In particular $1<c\le3/2$.
\end{lemma}
\begin{proof}
The form of $K$ follows from \eqref{one:mean}. Normalize $F_n=x^n$
and write $F_{n-1}=x^{n-1}\phi(y/x)$. Comparing terms of degree $n$
in $\mathcal{X}F=KF$ gives
\[
 ((c-1)s^2+\beta s+h)\phi'(s)-s\phi(s)=-nH .
\]
Since $H>0$, $\phi$ is nonconstant. Comparing leading terms gives
$(c-1)\deg\phi=1$. As $c-1=i/(e-i)$ and $i,e$ are coprime,
we obtain $i=1$.

Suppose $e=2$, so $c=2$. We adapt the inversion in
\cite[proof of Lemma~6.1, pp.~42--43]{CLT}, choosing its centre
on the curve to lower the degree. Since $W(0)<0$, $W$ has a
negative root. The corresponding equilibrium $E$ lies on the
curve because $K(E)\ne0$, and its vertical line misses the disk.
Translate $E$ to the origin and write the field as
\[
 P=xy+a_1x+a_2y,\qquad
 Q=2y^2+\beta xy+hx^2+a_3x+a_4y .
\]
The inversion $(x,y)\mapsto (U,Z)=(1/x,y/x^2)$ with inverse
$(1/U,Z/U^2)$ is an analytic diffeomorphism on the open half-plane
containing $\mathcal B$. Multiplying the transformed field by $U$ gives
\[
 U'=-Z-a_1 U^2-a_2UZ,\qquad
 Z'=hU+\beta Z+a_3U^2+(a_4-2a_1)UZ-2a_2Z^2.
\]
The terms from $2y^2$ and from differentiating $x^{-2}$ cancel.
Before translation the abscissa of $E$ was negative and the
disk lay in $x>0$. Thus $U>0$ throughout the translated disk.
The inversion analytically conjugates the first returns on
corresponding sections, preserving isolation and the transverse multiplier.

Write the translated $F$ as $\sum a_{rs}x^ry^s$ and put
$d_*=\max_{a_{rs}\ne0}(r+2s)$. For weights $1,2$ on $x,y$,
respectively, only $y(x\partial_x+2y\partial_y)$ raises weight
by two. The translated cofactor is $ny$ plus a constant. Thus
the top part $F_*$ of weight $d_*$ satisfies $d_*yF_*=nyF_*$,
so $d_*=n$. It follows that
\[
 G(U,Z)=U^{d_*}F(1/U,Z/U^2)
\]
is a polynomial of degree $d_*-\operatorname{mult}_E F<n$, since
the transformed monomials have distinct exponent pairs
$(d_*-r-2s,s)$. The minimal carrier of the image of $\Gamma$
divides $G$, so it has degree less than $n$. In Case~A the image
of $\gamma$ misses $G=0$ and hence this carrier. In Case~B the
image of $\Gamma$ is a nonhyperbolic limit cycle. Either conclusion
contradicts the minimality of $n$.
\end{proof}

\begin{lemma}\label{one:double}
\resultbookmark{2}{Lemma \thetheorem. Lower bounds for the projection degree}
For $j=1$ we have $L\ge2$ and $M/c\ge2+I$. If $i=1$ then
$M/c\ge3+I$.
\end{lemma}
\begin{proof}
For $i=1$ the last bound follows from $L=k(e-1)$ and
\eqref{one:time}. For the other bounds, \eqref{one:degree}
reduces the problem to excluding $m_x=2$. In that case
$k=e-i=1$, $c=e$ and $e\ge4$. Over $x=\infty$ the two branches
satisfy $y\sim Cx^e$ and $y\sim\kappa x$, respectively, with
$C,\kappa$ nonzero and real since conjugation fixes each branch.
There is at most one further pole of $y$, on the
exceptional sheet. There $w=1/y$ is a local coordinate,
$\dot w=-c+O(w)$ and $\dot x=x/w-1$. Write $x=x_0+x_1w+O(w^2)$
on this sheet. Comparing the pole and constant terms gives $x_0=0$
and $-cx_1=x_1-1$, so $x=w/(1+c)+O(w^2)$ and $xy$ is bounded.

Write the two values of $y$ as $y_\pm=s(x)\pm\sqrt{h_0(x)}$.
Their elementary symmetric functions are rational in $x$ with
poles only at zero and infinity, so $s,h_0$ are Laurent
polynomials. Set
\[
 U_*=xs-1,\qquad V_*=U_*^2-x^2h_0.
\]
These are polynomials of degrees $e+1$ and $e+3$, respectively,
since $V_*=(xy_+-1)(xy_--1)$. With $N_*=x^2Q(x,1/x)$, specializing
\eqref{eq:twosheet} to $p_0=-1$, $a=1$, $b=c=e$ yields
\begin{equation}\label{one:doubleeq}
 \begin{aligned}
 U_*\frac{h_0'}{h_0}&=2(\beta x+d_1+2cs-xs'),\\
 V_*\left(2e-x\frac{h_0'}{h_0}\right)&=2N_*.
 \end{aligned}
\end{equation}
Put $H_*=\prod_{\zeta\ne0,\ h_0(\zeta)=0}(x-\zeta)$, with each
distinct root counted once.
The first identity gives $H_*\mid U_*$, hence $H_*\mid V_*$.
Then $B_*=H_*(2e-xh_0'/h_0)$ is a polynomial and
$(V_*/H_*)B_*=2N_*$ has degree four.

We locate two zeros of $B_*$ using the projection of $\Gamma$.
Its endpoints are simple positive roots of $h_0$, since
$\ddot x=xQ\ne0$ at a vertical tangency and the curve is regular
there. Between them both sheets belong to
$\Gamma$, so $h_0>0$. Beyond the right endpoint $h_0$ is first
negative and eventually positive, giving a third positive root.
Rolle's theorem applied to $h_0/x^{2e}$ between consecutive roots
gives two distinct zeros of $B_*$ away from $H_*=0$. Since
$\deg H_*\le e+1$, the quotient $V_*/H_*$ has degree at least
two. The product has degree four, so both $B_*$ and $V_*/H_*$
have degree two and $\deg H_*=e+1$.

If $\eta=1$, the exceptional point has local parameter $x$,
and the other point over zero has finite $y$.
Thus $h_0(x)\sim 1/(4(1+c)^2x^2)$ as $x\to0$. Its positivity
near zero forces a fourth positive root and a third Rolle point,
a contradiction.

Thus $\eta=0$ and $s,h_0$ are polynomials. We have $h_0(0)\ne0$
by \eqref{one:doubleeq} and $U_*(0)=-1$. The two Rolle
points are roots of $N_*$ and give distinct equilibria. At least
one lies on $F=0$ by Lemma~\ref{lem:pencil} applied to $K$.
There $(1/x-s)^2=h_0$, so $V_*/H_*=0$. At each multiple root of
$h_0$, both terms of $V_*=U_*^2-x^2h_0$ vanish to order
at least two, so $V_*/H_*=0$ there as well.

Since $\deg h_0=2e$, Lemma~\ref{lem:rolle} with $L=h_0$,
$U=U_*$, $V=V_*$ and $d=e+1$ now gives a nonzero
coefficient of $x^e$ in $U_*$. On the branch $y\sim Cx^e$,
however, division of $Q$ by $P$ gives $y'-ey/x=O(1)$ as
$x\to\infty$. Integrating $(y/x^e)'=O(x^{-e})$ and using
$y\sim\kappa x$ on the other branch gives $s=s_e x^e+O(x)$.
Thus $U_*=xs-1$ has no term of degree $e$, a contradiction.
\end{proof}

\subsection{Separation of real roots}

For each $j$ we have $A=M+jc>1+2c$. For $j=0$ this follows
from Lemma~\ref{one:descent} and $n\ge5$, for $j=1$ from
Lemma~\ref{one:double}, and for $j=2$ from $M\ge3$.

We now use Proposition~\ref{prop:compare} to constrain the spacing
of the real roots. The admissible functions are the restrictions
of $L_\rho$ for $\rho<1$ and of the two endpoints $K,T$.
By Lemma~\ref{lem:area} these affine functions are nonconstant,
so none vanishes identically on the hyperbola. Dividing each
restriction by $g$ gives $t^{1-c}/W(t)$ times a nonzero polynomial
of degree at most two. We obtain the affine numerator required
in \eqref{eq:kernel} either by eliminating a coefficient or by
cancelling a factor of $W$.

\begin{lemma}\label{one:gaps}
\resultbookmark{2}{Lemma \thetheorem. Ordering and separation of the real roots}
If the roots of $W$ are real, they have the order
\begin{equation}\label{one:order}
 -a<0<1<u\le z,\qquad \mathcal I\subset(0,u).
\end{equation}
For $\max\mathcal I<v_*\le u$ and $v_*<z$ we have
\begin{equation}\label{one:spacing}
 (z-v_*)\left(\frac{c-1}{v_*}+\frac1{a+v_*}\right)<1 .
\end{equation}
In particular
\begin{equation}\label{one:bounds}
 z<\min(2,q)u,\qquad
 c\le2\ \Longrightarrow\ a<(c-1)u .
\end{equation}
\end{lemma}
\begin{proof}
Since $W'(1)>0$, $1$ ranks second or fourth. If fourth, take
$\rho=(1+2c)/A$ to eliminate the term proportional to $t$ in
$L_\rho(t)$. Dividing by $g$ gives an affine numerator over
$t-1$ times a positive weight proportional to $t^{1-c}/\prod_r(t-r)$.
All three exterior roots $r$ lie to the left of $\mathcal I$, so
the weight has strictly negative derivative on $\mathcal I$, contradicting
Proposition~\ref{prop:compare}. Thus $1$ is second. The product
of the roots is negative, giving \eqref{one:order}.

We next show that an admissible restriction vanishes at $u$.
If $u<z$, the equilibrium at $u$ is a saddle. At a smooth point
of the curve the ratio $(\divergence\mathcal{X})/K=1+T/K$ is less than one.
Off the curve $K$ vanishes, and at an ordinary double point $T$
vanishes. If $u=z$, then $J(u)=0$ and again $K(u)T(u)=0$.
Indeed, a smooth point would give $K(u)T(u)=J(u)$, and
Lemma~\ref{lem:local} excludes any singularity other than an
ordinary double point. Dividing the chosen restriction by $g$
and cancelling $t-u$ gives the weight
\[
 \mathcal W(t)=\frac{t^{1-c}}{(t+a)(z-t)},\qquad
 (\log\mathcal W)'=\frac1{z-t}-\frac{c-1}t-\frac1{t+a}.
\]
Even if $u=z$ we cancel only one factor, and $z-t>0$ on
$\mathcal I$. The logarithmic derivative is strictly increasing on $(0,z)$.
If \eqref{one:spacing} failed, it would be nonpositive at $v_*$
and hence strictly negative throughout $\mathcal I$, contrary to
Proposition~\ref{prop:compare}.

To bound $a$, we instead cancel the term in $1/t$. Use $K$ for
$j=0$, $T$ for $j=2$, and $T+\theta K$ with $\theta=-T_x/K_x>0$
for $j=1$. The weight becomes $t\mathcal W(t)/(u-t)$. Its logarithmic
derivative multiplied by $t$ is
\[
 1-c+\frac a{a+t}+\frac t{u-t}+\frac t{z-t}.
\]
If $s=c-1\le1$ and $a\ge su$, this exceeds
$-s+s/(s+r)+r=[s(1-s)+r^2]/(s+r)>0$ for $r=t/u$.
Proposition~\ref{prop:compare} again gives a contradiction,
proving the bound for $a$. Hence $c-1+u/(a+u)$ exceeds both
$c-1$ and $1$, since $c-1+1/c>1$ when $c\le2$. For $u<z$
the bound for $z$ now follows from \eqref{one:spacing} with
$v_*=u$. It is automatic for $u=z$.
\end{proof}

\subsection{Lines through exterior equilibria}

We use chords to turn a zero time average into bounds on
$K$ and $T$. For a real exterior root $w$ of $W$, let $r,s$
be the other two exterior roots, counted with multiplicity.
They may be complex conjugates. Define
\[
 \ell_w=y+rsx-r-s,\qquad C_w=\beta-(c-1)rs-cw .
\]
The index $w$ records the root omitted from the pair. The line
$\ell_w=0$ joins $(1/r,r)$ and $(1/s,s)$ on $xy=1$. When $r=s$
it is the tangent at that point. In either case it is a real line.
When all roots of $W$ are real, use the order \eqref{one:order}
and write the positive slope at infinity as $av$, $v>0$. Since $h=-cauz$,
the other slope is $-quz/v$, and $\beta=cuz/v-(c-1)av$.

\begin{lemma}\label{one:chords}
\resultbookmark{2}{Lemma \thetheorem. Sign constraints from chords}
Each $C_w$ is nonzero. If some periodic orbit in the disk satisfies
$\langle(t-1)(t-m)/t\rangle=0$, then
\begin{equation}\label{one:chordsgn}
 m\ne1,\qquad
 \operatorname{sgn} C_w=\operatorname{sgn}\big((w-m)(1-m)\big).
\end{equation}
If all four roots are real, the following additional statements hold.
The coefficients satisfy
\begin{equation}\label{one:coeffs}
 \begin{aligned}
 C_{-a}&=(c-(c-1)v)(a+uz/v),\\
 C_z&=(u-v)((c-1)a+cz/v),\\
 C_u&=(z-v)((c-1)a+cu/v).
 \end{aligned}
\end{equation}
If $C_{-a}<0<C_z$ then $q<v<u$ and $z<qv$.

For the bounds at $u$, put $\lambda=c(u-1)/u$. Take
$(p_w,h_w)=(\lambda(u+a),z-u)$ for $w=-a$ and
$(p_w,h_w)=(u+a,\lambda(z-u))$ for $w=z$. Then
\begin{equation}\label{one:spectral}
 \begin{aligned}
 C_w<0&\ \Longrightarrow\ \max(K(u),T(u))<p_w,\\
 C_w>0&\ \Longrightarrow\ \min(K(u),T(u))\ge-h_w .
 \end{aligned}
\end{equation}
\end{lemma}
\begin{proof}
Expand $W=c(t-1)(t-w)(t-r)(t-s)$ in \eqref{one:quartic}.
The coefficients give \eqref{one:coeffs} and
\[
 \mathcal{X}\ell_w=c[y-1+w(x-1)]\ell_w+C_w P .
\]
Since there is no invariant real line, $C_w\ne0$. Thus the
normal velocity on $\ell_w=0$ vanishes only at the two exterior
equilibria, counted with multiplicity. By Lemma~\ref{lem:convex},
the line can neither cross the disk nor touch its boundary.

At the rightmost point of any periodic orbit in the disk,
$\ddot x=xQ<0$, so the orbit is clockwise. Integrate
$\mathcal{X}\log|\ell_w|$ along the orbit and apply Green's formula to
$\oint dx/\ell_w$. With period $\mathcal P$ and enclosed region
$\Omega$ we obtain
\[
 c\mathcal P\big[\langle t\rangle-1+w(\langle1/t\rangle-1)\big]
 = C_w\iint_\Omega \frac{dx\,dy}{\ell_w^2}.
\]
If the mean in the statement vanishes, put $b_*=\langle1/t\rangle$.
Then $\langle t\rangle-1=-m(b_*-1)$, so
$(b_*-1)(1-mb_*)=b_*\langle t\rangle-1>0$. Hence $m\ne1$
and $b_*-1$ has the sign of $1-m$. Substitution in the integral
identity gives \eqref{one:chordsgn}.

When $C_{-a}<0<C_z$, \eqref{one:coeffs} gives $q<v<u$.
On the line of slope $av$ through the equilibrium at $-a$, the
normal velocity has degree at most one. Since the line is not
invariant, its only normal zero is that equilibrium. Thus the
line misses the disk, and its other
intersection with $xy=1$, at $t=v>1$, lies beyond $\mathcal I$.
Equation \eqref{one:spacing} with $v_*=v$ gives $z<qv$.

To prove \eqref{one:spectral}, use \eqref{one:quartic} to write
\[
 C_w/u=K(u)+T(u)-p_w+h_w,\qquad
 0\le-K(u)T(u)\le -J(u)=p_wh_w
\]
for the two stated choices of $w$. Indeed, the local alternatives
at $u$ in the proof of Lemma~\ref{one:gaps} give either
$K(u)T(u)=J(u)$ or $K(u)T(u)=0$.
For $C_w<0$, a value at least $p_w$ would force the other below
$-h_w$, contradicting the product bound. For $C_w>0$, a value
below $-h_w$ would force the other above $p_w$, again impossible.
The second inequality allows equality when $h_w=0$.
\end{proof}

\subsection{A pair of nonreal roots}

\begin{lemma}\label{one:node}
\resultbookmark{2}{Lemma \thetheorem. A singularity at the real node}
If $W$ has nonreal roots, its real roots are $1$ and $r<0$.
At $E=(1/r,r)$ the field has a nondegenerate node, and the curve
has a singularity other than an ordinary double point. Put
$\Delta=-K(r)T(r)/J(r)$. Then
\begin{equation}\label{one:delta}
 \Delta=
 \begin{cases}
 (n-1)(n/c-2),&j=0,\\
 M(M-1)/c,&j=1,\\
 (M-1)(M/c+2)+2,&j=2.
 \end{cases}
\end{equation}
Let $h_E,f$ be the sheet counts and $\sigma$ the ratio in
Lemma~\ref{lem:local}. Define
\begin{equation}\label{one:weights}
 u_E=h_E+f/\sigma,\qquad v_E=\sigma u_E .
\end{equation}
Then $1<u_E\le\tau=h_E+f$, the eigenvalues in order of increasing
modulus are $K(r)/v_E,K(r)/u_E$, and
$\Delta=u_Ev_E-u_E-v_E$. The characteristic polynomial $\chi_r$
of the linearization satisfies
\begin{equation}\label{one:char}
 \chi_r(r-t)>0\qquad (t\in\mathcal I).
\end{equation}
\end{lemma}
\begin{proof}
The product of the roots gives $r<0$, and all four roots are simple.
At each root the residue of $tK(t)T(t)/W(t)$ equals $KT/J$.
This ratio vanishes at $O$ and equals one at the two nonreal
equilibria, which are smooth points of the curve by
Lemmas~\ref{lem:pencil} and~\ref{lem:local}. Computing the sum
of the four residues from those at zero and infinity gives
\[
 2-\Delta=\frac{A(1+2c-A)}c-\frac{K_xT_x}{h}.
\]
The product $K_xT_x$ is $(c-1)h$ for $j=1$ and zero otherwise.
This proves \eqref{one:delta}. All three values are positive,
using Lemma~\ref{one:descent} for $j=0$. Hence $E$ lies on
the curve and is neither smooth nor an ordinary double point.
Lemma~\ref{lem:local} shows that $E$ is a node of the field,
and \eqref{eq:weighted} gives
$K(r)=u_E\lambda_f=v_E\lambda_s$.
The sum and product of the eigenvalues give the stated formula
for $\Delta$, which implies $u_E>1$.

To prove \eqref{one:char}, use the basis $(1,-r),(0,1)$ at
both $E$ and $O$. The Jacobian matrices have opposite first
columns, since the restriction of the field to the joining line
is quadratic with zeros at both ends. Their first rows are
$(r-1,1/r)$ and $(1-r,1)$. Thus
$\chi_r(r-1)=-\chi_1(1-r)/r>0$ by the nonreal spectrum of $O$.
If $\chi_r(r-t)=0$ for $t\in\mathcal I$, the line from $E$ to
$(1/t,t)$ would be an eigenline at $E$. Indeed, in the original
coordinates the first row of $\mathrm{D}\mathcal{X}(E)$ is $(r,1/r)$, so an
eigenvector for $r-t$ has slope $-rt$, the slope of this line.
Its normal velocity has a double zero at $E$ and, since the line
is not invariant, cannot vanish elsewhere. Yet the line meets
the closed disk at $(1/t,t)$, contradicting Lemma~\ref{lem:convex}.
\end{proof}

\subsection{No transverse direction}\label{one:none}

Suppose $j=0$, so $n=ke+\eta$. By Lemma~\ref{one:descent} we have
$c=e/(e-1)\le3/2$ and
\[
 K=n(y-H),\qquad H=\langle t\rangle_\gamma>0 .
\]
In this subsection put $\mu=n/c$ and $N=n-1-2c>0$. Then
$m_x=k(e-1)=\lfloor\mu\rfloor$. Since $H$ lies in the interior of $\mathcal I$,
$K$ is nonzero at every real exterior equilibrium.

\paragraph{Four real roots.}
Use the order \eqref{one:order}. If $I=0$, then $K(O)=0$ gives
$H=1$, and \eqref{one:chordsgn} on $\gamma$ with $m=0$ gives
$C_{-a}<0$. Applying \eqref{one:spectral} to $K(u)=n(u-1)$
and using \eqref{one:bounds}, we obtain
\[
            n< c(1+a/u)<c^2 ,
\]
which is impossible since $n\ge5$ and $c\le3/2$.

Let $I=1$. Then $m_x\ge4$, so $N/c=\mu-2-1/c\ge1+1/e$.
Since $T(O)=0$, we have $T(t)=-N(t-1)(t-m)/t$ with $m=-\beta/N$.
The mean of $T$ on $\Gamma$ vanishes, so Lemma~\ref{one:chords}
excludes $m=1$. If $m>1$, then
$C_{-a}=-Nm-(c-1)uz+ca>0$. By \eqref{one:bounds},
\[
        1<N/c<(c-1)u(1-z/c)\le(c-1)c/4<1 .
\]
If $m<1$, then $C_z>0$, so $v<u$ and the lower bound on $T(u)$
in \eqref{one:spectral} gives
\[
        (1+1/e)(u-m)\le (N/c)(u-m)\le z-u<u .
\]
This forces $0<u/(e+1)<m<1$. But
$\beta=cuz/v-(c-1)av=-Nm<0$ implies $a>quz/v^2>q=e$.
Hence $u>a/(c-1)>e(e-1)>e+1$, a contradiction.

\paragraph{Two nonreal roots.}
Write $W=c(t-1)(t+a)G(t)$ where $a>0$ and $G$ is a monic
quadratic with negative discriminant. For this root configuration
$u=u_E$ and $v=v_E$ denote the weights at the node $E$ of
Lemma~\ref{one:node}. We first prove that the multiplicity
$\tau$ at $E$ equals the degree $m_x$ of the projection onto $x$.
Here $\Delta=(n-1)(\mu-2)=uv-u-v$. Since $H\in\mathcal I$,
we can evaluate \eqref{one:char} at $t=H$. Substituting
$K(-a)=-n(a+H)$ gives
\[
 (1-n/u)(1-n/v)>0.
\]
Now $u\le\tau\le m_x<n$, so $v<n$.
Solving for $u$ gives
\[
 u=1+\frac{\Delta+1}{v-1}>\mu-1+\frac1{n-1}>m_x-1 .
\]
Since $\tau$ is an integer, \eqref{one:exterior} now gives
\begin{equation}\label{one:defect}
 \tau=m_x,\qquad k+\eta=n-m_x\ge2+2I .
\end{equation}

To relate the weights to the nonreal pair, set $Y=H+a$,
$d=n-c$ and write $G(t)=(t-H)^2+b(t-H)+G(H)$. The cubic identity
\begin{equation}\label{one:cubic}
 tK(t)T(t)=c(t-1)\big[(t+a)G'(t)-\Delta G(t)\big]
\end{equation}
follows by interpolation. Both sides vanish at $1$, equal $W'$
at the nonreal pair and equal $-\Delta W'$ at $-a$. Comparing
coefficients of $t^2$ with $d_1=-c(1-a+2H-b)$ gives the first
relation below. The second follows from $K(-a)^2=uvJ(-a)$.
\begin{align}
 c(n-2)Y&=n(n-2)+n(c-1)(H-1)-(n-1)d b,\label{one:linear}\\
 G(-a)&=\frac{n^2aY^2}{cuv(1+a)} .\label{one:val}
\end{align}

\emph{The case $H=1$.}
We first sharpen $v<n$ to $v<n-1$ and then use the integrality
conditions at the node. Since $G$ has negative discriminant,
completing the square and using \eqref{one:linear} gives
\[
 4G(-a)>(2Y-b)^2
 =\frac{n^2}{(n-1)^2}\left(Y+\frac{(n-2)a}{d}\right)^2 .
\]
Applying the arithmetic--geometric mean inequality to the sum
in parentheses and using \eqref{one:val}, we obtain
$uv<(n-1)^2(\mu-1)/(n-2)$.
Equivalently, $(n-1-u)(n-1-v)>0$ by the formula for $\Delta$.
Thus $v<n-1$, since $u\le m_x\le n-2$, and
\[
 u>1+\frac{\Delta+1}{n-2}=\frac{(n-1)(\mu-1)}{n-2}.
\]
For $\eta=1$ the last expression exceeds $m_x$ by
$(m_x-k)/(n-2)>0$, contrary to $u\le m_x$. Thus $\eta=0$,
$\mu=m_x$ and $m_x\ge2k$ with $k\ge2$.

If $f=1$ in \eqref{one:weights}, then $u=m_x-1+u/v$, giving
$\Delta=(m_x-2)v$ and hence $v=n-1$, a contradiction.
If $f=0$, then $u=m_x$ and $v=n-1-(k-1)/(m_x-1)$ is not an
integer. Since $v=\sigma m_x$, \eqref{eq:weighted} implies that
\[
 \sigma(m_x-1)=(m_x-1)v/m_x=n-2(n-1)/m_x
\]
is integral. This requires $m_x\mid 2(k-1)$, which is impossible.

\emph{The case $H\ne1$.}
Now $K(O)\ne0$ and hence $I=1$.
By \eqref{one:defect}, $k+\eta\ge4$, so $n\ge3e+1\ge10$.
Put $\xi=1-H\ne0$. At $t=H$ we have $K(H)=0$ and can cancel
$H-1$ in \eqref{one:cubic}, giving $G(H)=bY/\Delta$.
The negative discriminant then gives $0<b<4Y/\Delta$.

We derive incompatible bounds on $G(1)/\xi^2$. The nonreal
spectrum at $O$ gives the lower bound. For the upper bound we use
\[
            G(1)=\xi^2+b\xi+bY/\Delta .
\]
It thus suffices to show that $\xi>0$ and bound $Y/\xi$ from
above. We start with the weights at the node. Set
$\theta=1-c(n-2)/(nd)$. Since $u\le \mu\le n-1$,
\[
 v\ge1+\frac{\Delta+1}{\mu-1}=n\theta,\qquad
 n\theta-\mu=\frac{(n-\mu-1)(\mu-2)}{\mu-1}\ge0 .
\]
Also $(\mu-1)(uv-\mu n\theta)=(\mu-u)(v-\mu)\ge0$, whence
$cuv/n^2\ge\theta$. From \eqref{one:val},
\[
 \frac a{1+a}
 =\frac{cuv}{n^2}\left[1-(1-1/\Delta)b/Y\right].
\]
The bracket equals $G(-a)/Y^2>0$. Use $cuv/n^2\ge\theta$,
subtract from one and multiply by $Y$. Then \eqref{one:linear}
gives the second inequality below.
\[
 \frac Y{1+a}\le (1-\theta)Y+\theta(1-1/\Delta)b
 <\frac{n-2-(c-1)\xi}{d}.
\]
Indeed, the coefficient of $b$ after substitution is
$\theta(1-1/\Delta)-(n-1)/n<0$, since $n\ge e$ implies
$\theta\le(n-1)/n$.

Let $Z=1+a=Y+\xi$. The bound for $Y/Z$ and \eqref{one:linear}
give, respectively,
\[
 \xi\big[d/Z-(c-1)\big]>2-c,\qquad
 Z<\frac nc+\frac{(n-2c)\xi}{c(n-2)}<\frac{n+1}{c},
\]
where the upper bound for $Z$ uses $b>0$ and $\xi<1$.
The bracket in the first inequality exceeds
$(n+1-c-c^2)/(n+1)>0$, so $\xi>0$.
Since $n\ge3e+1$, $Z<(n+1)(e-1)/e<n-2$. Therefore, with
$z_*=cZ<n+1$,
\[
 \frac Y\xi=\frac Z\xi-1
 <\frac{n-2-(c-1)Z}{2-c}
 \le 2n-4-Z\le 2n-4-\frac{2z_*}3 .
\]
The middle inequality holds because the fraction increases
with $c$ for fixed $Z<n-2$ and $c\le3/2$.

At $O$, we have $(\divergence\mathcal{X})(O)=n\xi$ and $J(1)=z_*G(1)$.
Since $O$ has nonreal eigenvalues, $n^2\xi^2<4J(1)$. Thus
\[
 \frac{n^2}{4z_*}<\frac{G(1)}{\xi^2}
 <\left(1+\frac{2Y}{\Delta\xi}\right)^2
 <\left(\frac{n^2+2n-9-2z_*}{(n-1)(n-3)}\right)^2 ,
\]
where the middle inequality uses $0<b<4Y/\Delta$. For the last,
combine $Y/\xi<2n-4-2z_*/3$ with $\Delta\ge2(n-1)(n-3)/3$.
For $n\ge10$, $z(n^2+2n-9-2z)^2$ increases on $(0,n+1)$.
Multiplying by $z_*$ and using $z_*<n+1$ therefore gives
\[
 \frac{n^2}{4(n+1)}
 <\left(\frac{n^2-11}{(n-1)(n-3)}\right)^2.
\]
This fails at $n=10$ since $100>44(89/63)^2$.
Thereafter the left side increases and the right side decreases.
This completes the exclusion of $j=0$.

\subsection{Two transverse directions}\label{one:both}

For $j=2$ it is $T$ that depends only on $y$. We have
$M=n-2\ge3$ and $A=M+2c$. Put $N=M-1$ and $H_\Gamma=\langle t\rangle_\Gamma$.
Then \eqref{one:mean} gives
\[
 K=Ay+\beta x+d_1-NH_\Gamma,\qquad T=N(H_\Gamma-y).
\]
In particular $H_\Gamma$ lies in the interior of $\mathcal I$. We have
$M\ge e\ge q$. If $I=1$, then $T(O)=0$ gives $H_\Gamma=1$ and
\eqref{one:degree} gives $M\ge2c$. If $I=0$, then $K(O)=0$ and,
with $m=\beta/A$, we obtain
\begin{equation}\label{one:kappa2}
 K(t)=A(t-1)(t-m)/t .
\end{equation}

\paragraph{Two nonreal roots.}
At the negative root $r$ we have $T(r)=N(H_\Gamma-r)>0$ and hence
$K(r)<0$ by Lemma~\ref{one:node}. If $I=1$, set
\[
 \Theta=\Delta/N=M/c+2+2/N .
\]
Then $u_E\le\tau\le m_x\le M/c+2<\Theta$, and
$u_E\le n-4=M-2$ by \eqref{one:exterior}. Hence
$v_E=(N\Theta+u_E)/(u_E-1)>\Theta$. The identity
\[
 N(r-1)=-T(r)=\frac{K(r)}{v_E}\frac{N\Theta}{u_E}
\]
puts $r-1$ strictly between the two eigenvalues $K(r)/u_E$
and $K(r)/v_E$, since $u_E<\Theta<v_E$. This contradicts
\eqref{one:char} at $t=1$.

Let $I=0$. Since $K(r)<0$ we have $m>r$. Write
$W=c(t-1)(t-r)G(t)$ with $G(t)=t^2-St+G(0)$ irreducible
over $\R$. At the zeros of $G$, substitute
\eqref{one:kappa2} into $KT=J$ and cancel $(t-1)/t$ to obtain
\[
 NA(t-m)(t-H_\Gamma)+c(t-r)(2t-S)=(NA+2c)G(t).
\]
Indeed, the left side vanishes at those two zeros and its
leading coefficient is $NA+2c$. Comparing the linear terms gives
\[
 (NA+c)S=NA(m+H_\Gamma)+2cr.
\]
The trace at $O$ gives
\[
 N(H_\Gamma-1)=1+c-c(r+S)+A m .
\]
Eliminating $H_\Gamma$ yields
\[
 (N+c+c/A)(S-2m)
 =N+1+c+(1-2c/A)(m-r)+(1-c)r>0 .
\]
Thus $2m<S$. Since $m>r$, the quadratic identity at
$t=m$ has a negative left side and a positive right side.

\paragraph{Four real roots.}
If $I=1$, then $\langle t\rangle_\Gamma=1$ gives $C_z>0$ by
\eqref{one:chordsgn} with $m=0$. Thus \eqref{one:spectral} gives
$Nu\le c(z-u)$, although $N\ge2c-1>c$ and $z<2u$.

Suppose $I=0$. Since $H_\Gamma<u$, we have $T(u)<0$. The product
bound $K(u)T(u)\le0$ gives $K(u)\ge0$, so $m\le u$.
By \eqref{one:kappa2}, \eqref{one:chordsgn} applies on $\gamma$
with this $m$, excluding $1$ and all exterior roots as values
of $m$. This leaves three intervals to consider.
If $m<-a$, then $C_{-a}>0$, whereas
$C_{-a}=A m+ca-(c-1)uz<0$.
If $1<m<u$, then $C_{-a}>0$ and $C_z,C_u<0$.
Thus $u<v<q$, and $C_u=\beta+(c-1)az-cu<0$ gives
\[
 A<\beta<cu<cq=c+q\le A .
\]
Finally, if $-a<m<1$, then $C_{-a}<0<C_z$.
Lemma~\ref{one:chords} gives $q<v<u$, $z<qv$ and
$A(u-m)<c(u+a)$. Consequently
\[
 (M+c)u<\beta+ca=cuz/v+[c-(c-1)v]a<cqu\le(M+c)u,
\]
which finishes this case.

\subsection{One transverse direction and the first homogeneous equation}

From now on $j=1$. Let $\kappa$ be the slope of the transverse
direction and $\kappa'$ the other finite slope. Normalize $F$
so that $F_n=x^M(y-\kappa x)$. Put $R=-\alpha\kappa'$ and
$N=M-1-c$. Then $A=M+c$ and
\[
 K_x=cR,\qquad T_x=-(c-1)\kappa .
\]
It follows that $\beta=cR-(c-1)\kappa$, $h=-cR\kappa$ and $T_y=-N$.
Here $N>0$ by Lemma~\ref{one:double}, and
$A/c\ge e-i+1\ge q$. Since $h<0$, $R$ and $\kappa$ have the
same sign. By \eqref{eq:kfocus}, either $K(t)$ or $T(t)$
vanishes at $1$. Denote the other root of the corresponding
numerator by $m$, so that
\begin{equation}\label{one:second}
 \begin{array}{lll}
 I=0:& K(t)=A(t-1)(t-m)/t,& Am=cR,\\
 I=1:& T(t)=-N(t-1)(t-m)/t,& Nm=(c-1)\kappa .
 \end{array}
\end{equation}
Thus $m$ has the sign of $\kappa$. By \eqref{one:mean} the sign
rule \eqref{one:chordsgn} applies with this $m$, using $\gamma$
if $I=0$ and $\Gamma$ if $I=1$.

The next lemma connects the sign of $m$ to the numerator $i$ of
$\alpha=i/e$. We translate a line of slope $\kappa$ until its
normal velocity is constant. If $\kappa>0$ and $i\ge2$, the first
homogeneous equation and integration on $\gamma$ determine the
sign of that constant. This forces all four roots of $W$ to be
real, so the chord inequalities of Lemma~\ref{one:chords} apply.

\begin{lemma}\label{one:layers}
\resultbookmark{2}{Lemma \thetheorem. Positive transverse slope}
If $\kappa>0$, then $i=1$.
\end{lemma}
\begin{proof}
Suppose $\kappa>0$ and $i\ge2$. Then $C_0=c(\kappa+R)>0$. Taking
$C_0\nu=-d_1\kappa-j_1$ and $Y=y-\kappa x-\nu$, we obtain
\[
 \dot x=x(\kappa x+Y+\nu)-1,\qquad
 \dot Y=Y(C_0x+cY+v_0)+q_0,
\]
where $v_0=d_1+2c\nu$ and $q_0=c\nu^2+d_1\nu+l_1+\kappa$.
Indeed, the choice of $\nu$ cancels the linear term in $x$ in
the second component. Denote by $K_0$ the value of $K$ at the
origin in the original coordinates $(x,y)$. Then
\[
 K=(M\kappa+C_0)x+(M+c)Y+K_0+(M+c)\nu .
\]
On $xY\ne0$ this gives
\begin{equation}\label{one:logunits}
 K-M\mathcal{X}\log|x|-\mathcal{X}\log|Y|
     = K_0-d_1-c\nu+M/x-q_0/Y .
\end{equation}
We first show that the constant term on the right vanishes.
Write $\Phi=F/(x^MY)=1+\sum_{d\ge1}G_d$, where $G_d$ is
homogeneous of degree $-d$ in $(x,Y)$. By the product rule,
\[
 \mathcal{X}\Phi=\big(K_0-d_1-c\nu+M/x-q_0/Y\big)\Phi .
\]
Comparing terms of degree zero gives $\mathcal{X}_2G_1=K_0-d_1-c\nu$
in the new coordinates. Each monomial of $G_1$ comes from
$x^{M-a}Y^a$ with $0\le a\le M$, and
\[
 \mathcal{X}_2(x^{-a}Y^{a-1})
 =\big((a-1)C_0-a\kappa\big)x^{1-a}Y^{a-1}
  +c(\alpha a-1)x^{-a}Y^a .
\]
If a positive index occurs in $G_1$, take the largest such $a$.
Only the second term above contributes to $x^{-a}Y^a$. Its
coefficient cannot vanish, since $i a=e$ is impossible for
$i\ge2$ coprime to $e$. Thus $\mathcal{X}_2G_1$ can be constant only if
$G_1$ is a multiple of $1/Y$. Since $\mathcal{X}_2(1/Y)$ contains
$-C_0x/Y$, this multiple must be zero. Hence
\[
                       K_0=d_1+c\nu .
\]

We next determine the sign of $q_0$. At $O$ the off-diagonal
entries of the linearization in $(x,Y)$ are $1$ and $C_0Y(O)$.
The eigenvalues are nonreal, so the product of these entries is
negative and $Y(O)<0$. On $Y=0$ the normal velocity is the
nonzero constant $q_0$, since an invariant line is excluded.
Thus $Y=0$ misses $\mathcal B$, which lies in $Y<0$, $x>0$.
Taking the mean of \eqref{one:logunits} on $\gamma$ and using
\eqref{one:mean} yields
\[
       0=M\langle 1/x\rangle_\gamma-q_0\langle 1/Y\rangle_\gamma .
\]
Here $x,Y$ never vanish near the disk, so the two logarithmic
derivatives have zero mean. The signs of $x$ and $Y$ force $q_0<0$.
The calculation uses $\langle K\rangle_\gamma=0$ in both cases.
In particular, when $\gamma=\Gamma$ we never divide by $F$ on the orbit.

On $P=0$, $Y(t)=t-\kappa/t-\nu$ increases strictly on each half-axis.
Its zeros $t_-<0<t_+$ satisfy $t_+>1$ since $Y(1)<0$, and
$W(t_\pm)=t_\pm^2 q_0<0$. As $W'(1)>0$ and $W$ is positive at both
ends of the real axis, there is a root in each of $(-\infty,t_-)$,
$(1,t_+)$ and $(t_+,\infty)$. Together with $1$ these exhaust the
quartic, so all roots are simple and
\[
                   -a<t_-<0<1<u<t_+<z .
\]
This rules out a nonreal pair under our assumptions. To exclude
the four real roots as well, use the notation of
Lemma~\ref{one:chords}, so $\kappa=av$ and $R=uz/v$.
Since $t_-t_+=-av$ and $-a<t_-$, we have $v<t_+<z$, so $C_u>0$.
Monotonicity on the negative half-axis gives $Y(-a)<Y(t_-)=0$,
or $\nu>v-a$. With $d_1=-c(1-a+u+z)$ this yields
\[
 K(u)=Au+cR/u+d_1+c\nu
     >Mu+c(v+z/v-1-z)>0
\]
by $v+z/v\ge2\sqrt z>2$, $M\ge2c$ (Lemma~\ref{one:double}) and
$z<2u$ by \eqref{one:bounds}. As in the proof of
Lemma~\ref{one:chords}, $K(u)T(u)$ is either $0$ or $J(u)<0$
at this simple saddle. Thus $T(u)\le0$.

For $I=0$ we have $K(u)>0$ and hence $m<u$ by \eqref{one:second}.
For $I=1$ we use $T(u)\le0$ to get $m\le u$, with equality
excluded by \eqref{one:chordsgn}. Thus $0<m<u$ in both cases.
Since $C_u>0$, the same sign rule gives $m<1$, hence
$C_{-a}<0<C_z$ and $q<v<u$.

Both values of $I$ now lead to contradictions. If $I=0$, then
$K_0=-A-cR$ gives
\[
 Y(-a)=v-a-\nu=M/c+(u-v)(z-v)/v>0 .
\]
This contradicts $Y(-a)<0$. If $I=1$, then $c\nu=-N(1+m)$, so
$a>v+N(1+m)/c>Nm/c=av/q$, impossible since $v>q$.
\end{proof}

\subsection{One transverse direction and four real roots}\label{one:single}

By \eqref{one:second} and \eqref{one:chordsgn},
$m\notin\{0,1,-a,u,z\}$. We split the argument according to the
sign of $m$, which is also the sign of $\kappa$. We will use
\[
                  C_{-a}=c(a+R)(a-\alpha\kappa)/a .
\]

Suppose first that $m<0$. Then $C_z>0$. For $I=1$ we obtain
$N(u-m)\le c(z-u)$ by \eqref{one:spectral}, impossible since
$N>c$ and $z<2u$. For $I=0$, the inequality $m<-a$ would give
$R=Am/c<-a$ and $C_{-a}<0$, contrary to \eqref{one:chordsgn}.
Thus $-a<m<0$, so $C_{-a}<0$ by the sign rule and again $R<-a$
by the identity above. But \eqref{one:spectral} gives
$A(u-m)<c(u+a)$, or $Mu<c(R+a)<0$.

Now suppose $m>0$. Since $\kappa>0$, Lemmas~\ref{one:layers}
and~\ref{one:double} give $i=1$, $c\le2$, $q=e\ge2$ and
$M/c\ge3+I$.
Here $\kappa=av$ and $R=uz/v$. If $m<1$, then
$C_{-a}<0<C_z$, hence $u>v>q\ge2$ and $u-m>u/2$.
For $I=0$, \eqref{one:spectral} gives $A(u-m)<c(u+a)<2cu$,
contrary to $A\ge4c$. For $I=1$ it gives $N(u-m)\le c(z-u)<cu$,
contrary to $N>2c$.

Finally, let $m>1$, so $C_{-a}>0$ and $v<q$.
For $I=0$, $R=Am/c\ge qm>q>v$, so $uz=Rv>v^2$ and $z>v$.
Thus $C_u>0$ and \eqref{one:chordsgn} forces $m>u$.
Now $R\ge qm>qu>z$, giving $v<u$ and $C_z>0$. The sign rule
then gives $m>z$, contrary to $A(m-u)\le c(z-u)$ from
\eqref{one:spectral}.

For $I=1$, $v<q$ gives $a>av/q=Nm/c>2m$. As
$a<(c-1)u$ and $c\le2$, we have $u>2m/(c-1)>q>v$.
Thus $C_z>0$ again gives $m>z$, whereas $2m<a<u$.
This also covers $u=z$.

\section{One transverse direction and two nonreal equilibria}\label{sec:last}

It remains to consider \eqref{one:form} with $j=1$ and a conjugate
pair of nonreal roots of $W$. Recall that $n=M+1$ and
$F_n=x^M(y-\kappa x)$. Write $d=M-1$, so $A=M+c$ and $N=d-c$.
We have $L=k(e-i)\ge2$ and $M/c=L+\eta/c\ge2+I$ by
\eqref{one:degree} and Lemma~\ref{one:double}. Thus $N>0$.
The exterior real equilibrium $E$ is a node by Lemma~\ref{one:node}.
We prove that $\kappa>0$ in the coordinates of Section~\ref{sec:one},
so Lemma~\ref{one:layers} gives $i=1$. A lower bound on the smaller
weight at $E$ then forces its multiplicity on the curve to equal
the projection degree $L+1$. The divisibility in \eqref{eq:weighted}
leaves one sequence of degrees, excluded using the nonreal pair.

\subsection{The node and the conjugate pair}

Throughout this section $u,v$ denote the local weights $u_E,v_E$
of \eqref{one:weights}, so $u=h_E+f/\sigma$ and $v=\sigma u$.
Let $J(E)$ be the determinant of the linearization at $E$.
By Lemma~\ref{one:node},
\begin{equation}\label{last:weights}
 K(E)T(E)=-\Delta J(E),\qquad \Delta=uv-u-v=\frac{Md}{c}.
\end{equation}
The slow and fast eigenvalues are $K(E)/v$ and $K(E)/u$,
respectively. By \eqref{one:exterior},
\begin{equation}\label{last:lines}
 \tau\le L+1,\qquad \tau+2+2I\le M+1.
\end{equation}

For the calculations at the node, we normalize $E$ to $(1,1)$.
In the coordinates of Section~\ref{sec:one}, let $r<0$ be the
ordinate of $E$ and $m_0$ the second root in \eqref{one:second}.
Set $w=1/r$. With $s$ denoting time, the change
$(\tilde x,\tilde y,\tilde s)=(rx,y/r,rs)$ gives $E=(1,1)$
and $O=(1/w,w)$. We have $\tilde t=wt$,
$\widetilde W(wt)=w^4W(t)$ and
$\widetilde K(wt)=wK(t)$, with the same scaling for $T$.
Thus zero time averages are preserved. The linearizations are conjugate up to the factor
$w$, so $\widetilde\chi_{wt}(w\lambda)=w^2\chi_t(\lambda)$ at
corresponding equilibria. Since $w<0$, the new second root $m=wm_0$ has the
opposite sign to $m_0$, whereas slopes retain their signs under
multiplication by $w^2$. Drop the tildes and write $w=-a<0$.
We have
\[
 W(t)=c(t-1)(t-w)G(t),\qquad G(t)=t^2-St+B,
\]
where $G(t)>0$ on $\R$ and $cwB=h<0$. Put $Z=1+a$. In these coordinates the
characteristic polynomial identity in the proof of
Lemma~\ref{one:node} becomes
\begin{equation}\label{last:spectrum}
 \chi_1(Z)=-w\chi_w(-Z)>0.
\end{equation}
To treat the two values of $I$ together, set $(H,b)=(K,A)$ if
$I=0$ and $(H,b)=(T,-N)$ if $I=1$. Since $H(O)=0$ and
$K_xT_x=(c-1)h\ne0$, the roots of $tH(t)$ are $w$ and
$m\ne0$. Thus $H(t)=b(t-w)(t-m)/t$. Comparing the coefficients
of $1/t$ and using $K_xT_x=(c-1)h$ gives
\[
 H_x=bwm,\qquad \beta-H_x=\frac{c(c-1)B}{bm}.
\]
The mean of $H(t)$ vanishes on $\gamma$ if $I=0$ and on $\Gamma$
if $I=1$. The chord through the nonreal pair gives
\begin{equation}\label{last:chord}
 \operatorname{sgn}[\beta-(c-1)B-cw]
   =\operatorname{sgn}[(1-m)(w-m)]\ne0.
\end{equation}
Indeed, in the scale with $O=(1,1)$, the unpaired root is $1/w$,
the second root is $m/w$, the coefficient of $xy$ in $Q$ is
$\beta/w^2$ and the product of the conjugate roots is $B/w^2$.
Thus both sign arguments in \eqref{one:chordsgn} equal the
respective arguments above divided by $w^2$.

We now extract two identities from the conjugate pair. Put
$\delta=S-2m$ and $C_m=Md-c(c-1)+c(c-1)/m$. We claim that
\begin{align}
 (b-c)(b-1)\delta&=b(b-c)w+(b-2c)m+c(1-b+c),\label{last:linear}\\
 C_mG(m)&=c(1-m)\delta .\label{last:quad}
\end{align}
At the roots of $G$, smoothness gives $tK(t)T(t)=W'(t)$.
Here $K(t)T(t)$ is the product of $H(t)$ and
$(\divergence\mathcal{X})(1/t,t)-H(t)$.
Cancelling $t-w$ and replacing $1/t$ by $(S-t)/B$, we find that
the polynomial
\[
 \begin{aligned}
 b(t-m)\bigg[&(1+2c-b)t+b(w+m)-c(1+w+S)\\
             &+\frac{c(c-1)}{bm}(S-t)\bigg]-c(t-1)(2t-S)
 \end{aligned}
\]
vanishes at both roots. Its coefficient of $t^2$ is $-C_m$.
Adding $C_mG(t)$ gives a polynomial of degree at most one with
two distinct zeros, so it vanishes identically, even if $C_m=0$.
Comparing linear terms and evaluating at $m$ gives
\eqref{last:linear} and \eqref{last:quad}.

We show that $m<0$. Suppose $m>0$. Since $M\ge2c$,
$C_m>Md-c(c-1)\ge3c^2-c>2c$. By \eqref{last:quad},
\[
 [(C_m-c)m+c]S=(C_m-2c)m^2+2cm+C_mB>0.
\]
The coefficient of $S$ is positive, so $S>0$. To apply
Proposition~\ref{prop:compare}, temporarily reverse both axes and
time. Retain the notation $t,K$ for the new coordinate and
cofactor. The disk now lies in $x>0$, $O$ has ordinate $a>0$, and
the quartic becomes $W_+(t)=c(t-a)(t+1)G(-t)$. Set $U=t^c-a^c$,
$V=-ct^c(y-t)$ and $\Psi=x^{-A}F$. These changes are analytic
near the disk. As in
Section~\ref{sec:one}, $g=ct^{c-2}W_+(t)$ has the sign of $U$
and $dg/dU=W_+'(a)/a>0$ at the origin.
Choose $\rho=(1+2c)/A<1$ to eliminate the term proportional to $t$
from $L_\rho(t)$. By Lemma~\ref{lem:area} this restriction
does not vanish identically, since $xy=1$ is not a line.
Dividing by $g$ gives an affine numerator over $t-a$ times
a positive weight proportional to
\[
 \frac{t^{1-c}}{(1+t)G(-t)}.
\]
Since $S>0$, this weight has strictly negative logarithmic
derivative on $t>0$, contrary to Proposition~\ref{prop:compare}.

Returning to the coordinates with $E=(1,1)$, we conclude that
$m=-p<0$. Thus $K_x=Aap$ if $I=0$ and $T_x=-Nap$ if $I=1$.
In the original coordinates of Section~\ref{sec:one},
$m_0=m/w>0$. Hence $\kappa>0$ by \eqref{one:second},
and Lemma~\ref{one:layers} gives
\begin{equation}\label{last:irange}
                  i=1,\qquad 1<c\le2 .
\end{equation}

\subsection{Comparison of the weights with the projection degree}

We first show that both eigenvalues at $E$ exceed $Z$. By
\eqref{last:spectrum}, it suffices to prove this for the fast
eigenvalue. If $I=0$, then $K(E)=AZ(1+p)$ and $u\le L+1<A$,
so $\lambda_f=K(E)/u>Z$. If $I=1$, then $T(E)=-NZ(1+p)$
and \eqref{last:weights} gives
\begin{equation}\label{last:spectrumI}
   (\lambda_s,\lambda_f)=\frac{NZ(1+p)}{\Delta}(u,v).
\end{equation}
In this case $u\le\tau\le M-3<N+1$ by \eqref{last:lines} and
\eqref{last:irange}. Thus $Nv\ge(u-1)v=\Delta+u$,
so again $\lambda_f>Z$. In both cases $\lambda_s>Z$ gives
\begin{equation}\label{last:slow}
 \begin{cases}
 A(1+p)>v & \text{if } I=0,\\
 Nu(1+p)>\Delta & \text{if } I=1.
 \end{cases}
\end{equation}
We will combine these bounds with the following two forms of
\eqref{last:linear}. For $I=0$, we have
\begin{equation}\label{last:Izero}
 M(A-1)\delta=-AMa-(M-c)p-cd<0.
\end{equation}
For $I=1$, we have $T_x=-Nap$ and $K_x=c(c-1)B/(Np)$. Hence
\[
 \beta-(c-1)B-cw=(c-Np)\left(a+\frac{(c-1)B}{Np}\right).
\]
The sign rule \eqref{last:chord} gives
$\operatorname{sgn}(c-Np)=\operatorname{sgn}(p-a)\ne0$.
Putting $b=-N$ in \eqref{last:linear} gives
\begin{equation}\label{last:Ione}
 d(N+1)\delta=cM+(d+c)p-Nd a .
\end{equation}

The next lemma gives the lower bound on $u$ needed to determine $\tau$.

\begin{lemma}\label{last:large}
\resultbookmark{2}{Lemma \thetheorem. A lower bound for the weight}
We have $u>M/c$.
\end{lemma}
\begin{proof}
Suppose $u\le M/c$. By \eqref{last:weights}, $u>1$ and
$(u-1)(v-1)=\Delta+1$. The expression for $v$ decreases with
$u$, so
\[
 v=1+\frac{\Delta+1}{u-1}\ge\frac{M^2}{M-c}>\frac{M}{c}.
\]
If $I=0$, \eqref{last:slow} gives $p>c^2/(M^2-c^2)$ and hence
$C_m=Md-c(c-1)(1+1/p)>M(M/c-1)>0$. Now \eqref{last:quad}
forces $\delta>0$, contrary to \eqref{last:Izero}.

Let $I=1$. We will obtain an affine lower bound and a concave
quadratic upper bound for $\delta$ in terms of $Z$.
Since $u\le M/c$, \eqref{last:slow} gives $N(1+p)>d$,
so $Np>c$. By the sign rule preceding \eqref{last:Ione}, $a>p$.
Thus $Z>1+p>Z_0$, where $Z_0=d/N$. We claim that
\[
 \delta>\frac{2c}{N(N+1)}-(Z-Z_0).
\]
Indeed, evaluate the affine expression for $\delta$ in \eqref{last:Ione}
at $p=a=c/N$ and use its positive slope in $p$ and its slope
$-N/(N+1)>-1$ in $a$.

For the upper bound, since $1/p<N/c$, we have
$C_m>Md-(c-1)(c+N)=d(N+2)>2c$. Thus $\delta>0$ by
\eqref{last:quad}, and expanding $G$ at $m=-p$ gives
\[
 G(1)=(1+p)^2-(1+p)(1-c/C_m)\delta.
\]
Put $\mu=M/c$. Substituting $u+v=uv-\Delta$ gives
$0\le(\mu-u)(v-\mu)=(\mu-1)uv-\mu(\Delta+\mu)$, hence
$uv\ge M^3/[c(M-c)]$. The eigenvalues in \eqref{last:spectrumI}
have product $J(E)=cZG(1)$. Using $1+p<Z$ and $1-c/C_m>1/2$,
we obtain
\[
 \frac{MN^2}{d^2(N+1)}
 \le\frac{N^2uv}{c\Delta^2}=\frac{G(1)}{Z(1+p)^2}
 <\frac1Z-\frac{\delta}{2Z^2}.
\]
It follows that $\delta<\phi(Z)$, where
\[
 \phi(Z)=2Z\left(1-\frac{MN^2}{d^2(N+1)}Z\right).
\]
But $\phi(Z_0)=2c/[N(N+1)]$ and
$\phi'(Z_0)=-2+4c/[d(N+1)]<-1$, since
$d(N+1)\ge(3c-1)2c>4c$. Thus for $Z>Z_0$ the tangent to
$\phi$ at $Z_0$ lies below the affine lower bound for $\delta$.
Concavity places $\phi$ below this tangent, a contradiction.
\end{proof}

\subsection{Divisibility at the node}

By Lemma~\ref{last:large}, $L\le M/c<u\le\tau\le L+1$, so
$\tau=L+1$. Recall that $i=1$. From \eqref{one:degree} and
\eqref{one:time} we obtain
\[
 L=k(e-1)\ge3+I,\qquad M=L+k+\eta.
\]
Consequently $\Delta=(M-1+\eta)L$, since $\eta$ is either zero or one.

If a sheet is tangent to the fast direction, then $f=1$, $h_E=L$,
$u=L+1/\sigma$, $v=\sigma L+1$ and $(L-1)v=\Delta$. Hence
\[
 \sigma(L-1)=M-2+\eta+1/L
\]
is not an integer. By \eqref{eq:weighted}, $\sigma L$ and
thus $v$ must be integers. If $\eta=1$, then $u>M/c=L+1/c$
would give $\sigma<c$, whereas the displayed identity gives
$\sigma(L-1)=cL+1/L$. Thus $\eta=0$.
Now $(L-1)v=\Delta=(M-1)L$ implies $L-1\mid M-1$ and hence
$L-1\mid k$. This is impossible since $k\mid L$ and $L\ge3$.

We are left with $f=0$. Now $h_E=u=L+1$ and
$v=M+\eta+1/L$ is not an integer. Thus $\sigma L=Lv/(L+1)$
is an integer by \eqref{eq:weighted}.
Modulo $L+1$ the integer $Lv=L(M+\eta)+1$ is congruent to
$2-k-2\eta$, so $L+1\mid k+2\eta-2$. Since $1\le k\le L$,
the only possible multiple is zero. This forces $k=2$ and $\eta=0$.
Now $\tau+2+2I\le M+1$ gives $I=0$.

\paragraph{Excluding the remaining sequence.}
With $k=2$ and $\eta=0$ we have $M=2e$, $L=M-2$ and
$d=M-1\ge5$. Thus $c=(d+1)/(d-1)$ and $u=d$. Substituting
$v=d^2/(d-1)$ gives $A^2/(cuv)=(d+1)/d$.

Write $Y_*=1+(d+1)a$. By \eqref{last:Izero},
\[
 \varepsilon:=-\delta=\frac{dY_*+(d-2)p}{d^2+1}>0.
\]
Then \eqref{last:quad} gives $C_m<0$. We will bound $s_*=-C_m/c$
from above using the negative discriminant of $G$ and from below
using two expressions for $\varepsilon$. With $B_0=d(d-1)^2-2$,
the definition of $C_m$ gives
\[
 p=\frac2{B_0+(d-1)s_*}.
\]
By \eqref{last:quad} we have $G(m)=(1+p)\varepsilon/s_*$,
and $G'(m)=\varepsilon$ by definition. Expanding at $m=-p$
and using $J(E)=K(E)^2/(uv)$ gives
\[
 G(1)=(1+p)^2+(1+p)(1+1/s_*)\varepsilon
        =\frac{d+1}{d}Z(1+p)^2.
\]
Thus $(s_*+1)\varepsilon=s_*(1+p)Y_*/d$.
Since $G$ is monic with no real roots, $\varepsilon^2<4G(m)$,
so $\varepsilon<4(1+p)/s_*$. It follows that
\[
 1<Y_*<\frac{4d(s_*+1)}{s_*^2}.
\]
Thus $s_*^2<4d(s_*+1)$ and $s_*<2d+\sqrt{4d^2+4d}<4d+1$.
Equating the expressions for $\varepsilon$ obtained from
\eqref{last:Izero} and from the determinant gives
\[
 \big[(1+(d^2+1)p)s_*-d^2\big]Y_*=d(d-2)p(s_*+1) .
\]
The bracket is positive. Applying the upper bound for $Y_*$ yields
\[
 (d-2)p s_*^2<4\big[(1+(d^2+1)p)s_*-d^2\big].
\]
Subtract the left side from the right and multiply by the
positive factor $[B_0+(d-1)s_*]/(2d)$. Substituting
for $p$ gives $s_*^2+2(d+1)s_*-2dB_0$. Thus
\[
 2dB_0<s_*^2+2(d+1)s_*<(4d+1)(6d+3).
\]
For $d\ge5$, however,
\[
 \begin{aligned}
 2dB_0-(4d+1)(6d+3)
     &=2d^2[(d-1)^2-12]-22d-3\\
     &\ge8d^2-22d-3>0 .
 \end{aligned}
\]
This excludes the remaining sequence.

\begin{proof}[Conclusion of the proof of Theorem~\ref{thm:main}]
\pdfbookmark[1]{Conclusion of the proof of Theorem A}{main.conclusion}
In Case~A, Proposition~\ref{prop:disjoint} leaves two nested disks,
in either order. In Case~B, $\Gamma=\gamma$ bounds a single disk.
In each configuration Sections~\ref{sec:base} and~\ref{sec:remaining}
exclude base points at infinity and leave three simple real
directions. Their nonzero residues sum to one, and
Section~\ref{sec:two} excludes two or more positive residues.

With one positive residue, each remaining direction contributes
at most one intersection at infinity, so $j\in\{0,1,2\}$.
Since $O$ is simple and real, the four finite equilibria, counted
with multiplicity, are either all real or include one conjugate
pair. Section~\ref{sec:one} excludes all cases except $j=1$ with
a conjugate pair, settled in Section~\ref{sec:last}. The sole
degree reduction, in Lemma~\ref{one:descent}, preserves isolation
in both cases, disjointness of $\gamma$ from the new carrier in
Case~A, and the unit transverse multiplier of $\Gamma$ in Case~B.

Returning to $t$ as the time variable, we conclude that
$\int_\Lambda K\,dt\ne0$ on every limit cycle $\Lambda$.
By \eqref{eq:Kperiod} and the multiplier formula, each such cycle
lies on $F=0$ and is hyperbolic.
\end{proof}

\section*{Acknowledgements}

The first author is partially supported by the China Scholarship Council
(No. 202506230080) and the National Natural Science Foundation of China
(No. 12271355). The second author is partially supported by the Agencia
Estatal de Investigaci\'{o}n of Spain grant \mbox{PID2025-168432NB-I00}.

\section*{Use of generative AI}
OpenAI Codex assisted in developing and checking parts of the proofs, drafting
and revising the manuscript, and writing symbolic verification scripts.


\begin{thebibliography}{99}
\bibitem{Bamon} R. Bam\'on, \href{https://www.numdam.org/item/PMIHES_1986__64__111_0/}{Quadratic vector fields in the plane have a finite number of limit cycles}, \emph{Publ. Math. IH\'ES} \textbf{64} (1986), 111--142.
\bibitem{BV} L. Barreira and C. Valls, Cofactor rank and algebraic limit cycles of planar polynomial vector fields, \href{https://arxiv.org/abs/2612.19172v1}{arXiv:2612.19172v1} (2026).
\bibitem{CCL} C. Cao and J. Llibre, Nested algebraic limit cycles on distinct irreducible curves in quadratic systems, \href{https://arxiv.org/abs/2611.40184v1}{arXiv:2611.40184v1} (2026).
\bibitem{CLT} C. Cao, J. Llibre and Y. Tang, Limit cycles on a single irreducible invariant algebraic curve of a quadratic system, \href{https://arxiv.org/abs/2612.19338v1}{arXiv:2612.19338v1} (2026).
\bibitem{CGS} J. Chavarriga, I. A. Garc\'ia and J. Sorolla, \href{https://doi.org/10.1016/j.jde.2006.01.009}{Non-nested configuration of algebraic limit cycles in quadratic systems}, \emph{J. Differential Equations} \textbf{225} (2006), 513--527.
\bibitem{CGG} J. Chavarriga, H. Giacomini and M. Grau, \href{https://doi.org/10.1016/j.bulsci.2004.09.002}{Necessary conditions for the existence of invariant algebraic curves for planar polynomial systems}, \emph{Bull. Sci. Math.} \textbf{129} (2005), 99--126.
\bibitem{CGL} J. Chavarriga, H. Giacomini and J. Llibre, \href{https://doi.org/10.1006/jmaa.2001.7476}{Uniqueness of algebraic limit cycles for quadratic systems}, \emph{J. Math. Anal. Appl.} \textbf{261} (2001), 85--99.
\bibitem{CLS} J. Chavarriga, J. Llibre and J. Sorolla, \href{https://doi.org/10.1016/j.jde.2004.01.003}{Algebraic limit cycles of degree 4 for quadratic systems}, \emph{J. Differential Equations} \textbf{200} (2004), 206--244.
\bibitem{CW} L. S. Chen and M. S. Wang, \href{https://actamath.cjoe.ac.cn/Jwk_sxxb_cn/EN/10.12386/A1979sxxb0069}{The relative position and number of limit cycles of the quadratic differential system}, \emph{Acta Math. Sinica} \textbf{22} (1979), 751--758 (in Chinese).
\bibitem{ChLS} C. Christopher, J. Llibre and G. \'{S}wirszcz, \href{https://doi.org/10.1016/j.jmaa.2004.08.042}{Invariant algebraic curves of large degree for quadratic system}, \emph{J. Math. Anal. Appl.} \textbf{303} (2005), 450--461.
\bibitem{CFL} B. Coll, A. Ferragut and J. Llibre, \href{https://doi.org/10.1016/j.na.2010.04.004}{Polynomial inverse integrating factors for quadratic differential systems}, \emph{Nonlinear Anal.} \textbf{73} (2010), 881--914.
\bibitem{CollLlibre} B. Coll and J. Llibre, Limit cycles for a quadratic system with an invariant straight line and some evolution of phase portraits, in \emph{Qualitative Theory of Differential Equations} (Szeged, 1988), Colloq. Math. Soc. J\'anos Bolyai \textbf{53}, North-Holland, Amsterdam, 1990, 111--123.
\bibitem{Coppel} W. A. Coppel, \href{https://doi.org/10.1007/978-3-322-96657-5_3}{Some quadratic systems with at most one limit cycle}, in \emph{Dynamics Reported}, Vol.~\textbf{2}, Wiley, Chichester, and Teubner, Stuttgart, 1989, 61--88.
\bibitem{GGG} I. A. Garc\'ia, H. Giacomini and M. Grau, \href{https://doi.org/10.1090/S0002-9947-10-05014-2}{The inverse integrating factor and the Poincar\'e map}, \emph{Trans. Amer. Math. Soc.} \textbf{362} (2010), 3591--3612. Preprint \href{https://arxiv.org/abs/0710.3238v1}{arXiv:0710.3238v1}.
\bibitem{Gasull} A. Gasull, \href{https://doi.org/10.1007/s40324-021-00244-3}{Some open problems in low dimensional dynamical systems}, \emph{SeMA J.} \textbf{78} (2021), 233--269. Preprint \href{https://arxiv.org/abs/2012.02524v1}{arXiv:2012.02524v1}.
\bibitem{GG} A. Gasull and H. Giacomini, \href{https://doi.org/10.1007/s12346-023-00746-7}{Number of limit cycles for planar systems with invariant algebraic curves}, \emph{Qual. Theory Dyn. Syst.} \textbf{22} (2023), article 44.
\bibitem{GGr} H. Giacomini and M. Grau, \href{https://doi.org/10.1016/j.jde.2005.02.010}{On the stability of limit cycles for planar differential systems}, \emph{J. Differential Equations} \textbf{213} (2005), 368--388. Preprint \href{https://arxiv.org/abs/math/0505027v1}{arXiv:math/0505027v1}.
\bibitem{LS} J. Llibre and G. \'{S}wirszcz, \href{https://doi.org/10.1016/j.jde.2006.03.013}{Relationships between limit cycles and algebraic invariant curves for quadratic systems}, \emph{J. Differential Equations} \textbf{229} (2006), 529--537.
\bibitem{LV17} J. Llibre and C. Valls, \href{https://doi.org/10.1007/s10711-017-0244-y}{On the uniqueness of algebraic limit cycles for quadratic polynomial differential systems with two pairs of equilibrium points at infinity}, \emph{Geom. Dedicata} \textbf{191} (2017), 37--52.
\bibitem{LV18} J. Llibre and C. Valls, \href{https://doi.org/10.3934/dcdsb.2018070}{Algebraic limit cycles for quadratic polynomial differential systems}, \emph{Discrete Contin. Dyn. Syst. Ser. B} \textbf{23} (2018), 2475--2485.
\bibitem{LZ} J. Llibre and X. Zhang, \href{https://doi.org/10.1016/j.exmath.2020.03.001}{A survey on algebraic and explicit non-algebraic limit cycles in planar differential systems}, \emph{Expo. Math.} \textbf{39} (2021), 48--61.
\bibitem{Shi} S. Shi, \href{https://doi.org/10.1360/ya1980-23-2-153}{A concrete example of the existence of four limit cycles for plane quadratic systems}, \emph{Sci. Sinica} \textbf{23} (1980), 153--158.
\bibitem{Sorolla} J. Sorolla Bardaj\'i, \href{https://ddd.uab.cat/pub/tesis/2005/hdl_10803_3089/jsb1de1.pdf}{On the algebraic limit cycles of quadratic systems}, Ph.D. thesis, Universitat Aut\`onoma de Barcelona, Bellaterra, 2004.
\bibitem{Walcher} S. Walcher, \href{https://doi.org/10.1006/jdeq.2000.3801}{On the Poincar\'e problem}, \emph{J. Differential Equations} \textbf{166} (2000), 51--78.
\bibitem{ZK} A. Zegeling and R. E. Kooij, \href{https://doi.org/10.1017/S0004972700016026}{Uniqueness of limit cycles in polynomial systems with algebraic invariants}, \emph{Bull. Austral. Math. Soc.} \textbf{49} (1994), 7--20.
\bibitem{ZW} Y. Zhou and C. Wang, \href{https://mail.ijpam.eu/contents/2003-6-4/1/1.pdf}{The uniqueness of limit cycles for a quadratic system with an invariant straight line}, \emph{Int. J. Pure Appl. Math.} \textbf{6} (2003), 369--393.
\end{thebibliography}
\end{document}